\documentclass[a4paper, 11pt]{amsart}

\usepackage[T1]{fontenc}
\usepackage{amsmath,amsthm,amssymb}
\usepackage{mathrsfs,dsfont}
\usepackage{enumitem}
\usepackage[noadjust]{cite}
\usepackage{xcolor,ulem}
\usepackage[driverfallback=dvipdfm]{hyperref}

\makeatletter
\renewcommand{\section}{\@startsection{section}{1}%
  \z@{.7\linespacing\@plus\linespacing}{.5\linespacing}%
  {\normalfont\bfseries\scshape\centering}}
\makeatother

\numberwithin{equation}{section}

\setlist[enumerate,1]{leftmargin=30pt,label=(\alph*),ref=\alph*}

\theoremstyle{plain}
	\newtheorem{thm}{Theorem}[section]
	\newtheorem{cor}[thm]{Corollary}
	\newtheorem{lem}[thm]{Lemma}
	\newtheorem{prop}[thm]{Proposition}
	
	\newtheorem*{que}{Question}

\theoremstyle{definition}

\theoremstyle{remark}
	\newtheorem{rem}[thm]{Remark}
	\newtheorem{exa}[thm]{Example}

	\newcommand{\R}{\mathbb{R}}
	\newcommand{\C}{\mathbb{C}}
	\renewcommand{\H}{\mathbb{H}}
	\newcommand{\F}{\mathbb{F}}
	\newcommand{\D}{\mathbb{D}}
	\newcommand{\DD}{\overline{\D}}
	\newcommand{\T}{\mathbb{T}}

	\newcommand{\A}{\mathcal{A}}
	\newcommand{\Dif}{\mathcal{D}}
	\newcommand{\E}{\mathcal{E}}
	
	\newcommand{\J}{\mathcal{J}}
	\newcommand{\M}{\mathcal{M}}
	\newcommand{\N}{\mathcal{N}}
	\renewcommand{\P}{\mathcal{P}}
	\newcommand{\X}{\mathcal{X}}
	\newcommand{\Y}{\mathcal{Y}}

	\renewcommand{\a}{\alpha}
	\renewcommand{\b}{\beta}
	
	\renewcommand{\d}{\delta}
	\newcommand{\e}{\varepsilon}
	\newcommand{\z}{\zeta}
	\newcommand{\lam}{\lambda}

	\newcommand{\cc}{\overline}
	\newcommand{\id}{\mathrm{id}}
	\newcommand{\1}{\mathds{1}}
	\newcommand{\sa}{\mathrm{sa}}

	\newcommand{\set}[1]{\left\{#1\right\}}

	\newcommand{\sn}[1]{\|#1\|_\infty}
	
	\newcommand{\ip}[1]{\langle#1\rangle}

	\newcommand{\cspan}[1]{\operatorname{span}_\C \, #1}
	\newcommand{\ccspan}[1]{\cc{\operatorname{span}}_\C \, #1}
	\newcommand{\eb}[1]{\partial^\ast #1}
	\newcommand{\ebR}[1]{\partial^\ast_\R #1}

	\newcommand{\B}[1]{\mathscr{B}(#1)}
	\newcommand{\BR}[1]{\mathscr{B}_\R(#1)}
	\newcommand{\Isom}[1]{\operatorname{Isom}(#1)}
	\newcommand{\IsomR}[1]{\operatorname{Isom}_\R(#1)}
	\newcommand{\IsomC}[1]{\operatorname{Isom}_\C(#1)}
	\newcommand{\Herm}[1]{\operatorname{Herm}(#1)}
	\newcommand{\sHerm}[1]{\operatorname{sk-Herm}(#1)}
	\newcommand{\Mult}[1]{\operatorname{Mult}(#1)}
	\DeclareMathOperator{\Cun}{Cun}

	\newcommand{\Hol}{\operatorname{Hol}(\D)}
	\DeclareMathOperator{\Lip}{Lip}
	\DeclareMathOperator{\AC}{AC}
	\DeclareMathOperator{\Ch}{Ch}
	\DeclareMathOperator{\dist}{dist}

	\let\Re\relax
	\DeclareMathOperator{\Re}{Re}
	\let\Im\relax
	\DeclareMathOperator{\Im}{Im}

\title[Decomposition and Dichotomy for Real-Linear Isometries]{Decomposition and Dichotomy for Surjective Real-Linear Isometries between Complex Banach Spaces}

\author[Y. Enami]{Yuta Enami}
\address[Y. Enami]
{Graduate School of Science and Technology, Niigata University, Niigata 950-2181 Japan}
\email[Y. Enami]{f21j008j@mail.cc.niigata-u.ac.jp}


\begin{document}

\begin{abstract}
We study when the complex-linear and conjugate-linear parts of a surjective real-linear isometry between complex Banach spaces can be separated by a projection on the range space. 
We show that every surjective real-linear isometry onto a non-zero complex Banach space $\mathcal{X}$ admits such a projection if and only if there is no non-zero conjugate-linear skew-Hermitian operator on $\mathcal{X}$. 
In this case, the projection is Hermitian and uniquely determined by the isometry. 
When the Hermitian operators on $\mathcal{X}$ are precisely the real scalar multiples of the identity, we show that every such isometry is either complex-linear or conjugate-linear if and only if $\mathcal{X}$ admits no isometric quaternionic structure. 
We also characterize when all such isometries can be represented in terms of Hermitian projections, surjective complex-linear isometries and a given isometric conjugation on $\mathcal{X}$. 
As applications, we recover known representation theorems for uniformly closed function algebras and unital $C^\ast$-algebras and describe the surjective real-linear isometries on several spaces of differentiable, Lipschitz, absolutely continuous and holomorphic functions. 
\end{abstract}

\maketitle


\section{Introduction}\label{Sec1}

To what extent does a distance-preserving map between normed spaces preserve their linear structure? 
In 1932, Mazur and Ulam~\cite{MazUla} proved that every surjective isometry between real normed spaces is affine. 
Consequently, if $T$ is a surjective isometry between complex normed spaces, then the map $x \mapsto T(x) - T(0)$ is real-linear. 
Thus, up to translation, the study of surjective isometries reduces to that of surjective real-linear isometries. 

The metric structure of the unit sphere provides further motivation for studying surjective real-linear isometries between complex Banach spaces. 
In 1987, Tingley~\cite{Tin} asked whether every surjective isometry $\Delta \colon S_{\Y} \to S_{\X}$ between the unit spheres of two real Banach spaces $\Y$ and $\X$ extends to a surjective real-linear isometry $T \colon \Y \to \X$ of the entire spaces. 
A positive solution in full generality was announced in \textit{A positive solution to Tingley's problem}~\cite{OpenAITin}. 
Granting this result, the classification of surjective isometries between the unit spheres of complex Banach spaces reduces to that of surjective real-linear isometries between the underlying spaces. 

One classical starting point for the problem of determining the form of isometries is the work of Banach and Stone on spaces of continuous functions. 
In 1932, Banach~\cite{Ban} proved that two compact metric spaces $K$ and $L$ are homeomorphic if and only if their spaces of real-valued continuous functions $C_{\R}(K)$ and $C_{\R}(L)$ are isometric with respect to the metrics induced by the supremum norm. 
In his proof, Banach used the Mazur--Ulam theorem to reduce the problem to the real-linear case. 
It follows from the remark after the theorem that every surjective isometry can be expressed as a weighted composition operator followed by a translation. 
In 1937, Stone~\cite{Sto} extended this result to arbitrary compact Hausdorff spaces. 
Today, the Banach--Stone theorem is often stated under a linearity assumption in the following form. 
Let $\F = \R$ or $\C$, and let $K, L$ be compact Hausdorff spaces. 
For every surjective $\F$-linear isometry $T \colon C_{\F}(K) \to C_{\F}(L)$, there exist a continuous function $u \colon L \to \F$ satisfying $|u| = 1$ on $L$ and a homeomorphism $\tau \colon L \to K$ such that 
\begin{align*}
(T f)(s) = u(s) f(\tau(s)) 
\end{align*}
for every $f \in C_{\F}(K)$ and $s \in L$. 

For surjective complex-linear isometries, a number of representation theorems make use of the algebraic or analytic structure of the spaces involved. 
Kadison~\cite{Kad} showed that every surjective complex-linear isometry between unital $C^\ast$-algebras is a Jordan $\ast$-isomorphism followed by left multiplication by a unitary element. 
For spaces of holomorphic functions, de Leeuw, Rudin and Wermer~\cite{DeLRudWer} studied the isometries of $H^1(\D)$ and $H^\infty(\D)$, and Forelli~\cite{For} obtained a representation theorem for $H^p(\D)$. 
Here, $\D$ denotes the open unit disk. 
In particular, when $1 \le p < \infty$ and $p \ne 2$, every surjective complex-linear isometry of $H^p(\D)$ is a weighted composition operator induced by an analytic automorphism of the unit disk. 
Kolaski~\cite{Kol} determined the surjective complex-linear isometries of weighted Bergman spaces. 
The surjective complex-linear isometries of various other function spaces have also been determined (see, for example, \cite{HorJam, JarPat, Kos, Kos1, Kos2, MatWat, Nag, NovObe, RaoRoy, Roy}). 
For a comprehensive account of the theory of isometries on Banach spaces, see the monographs of Fleming and Jamison \cite{FleJam1, FleJam2}. 

Another approach to determining isometries is to study one-parameter groups of isometries. 
A bounded complex-linear operator $H$ on a complex Banach space is called Hermitian if $e^{i t H}$ is an isometry for every $t \in \R$. 
Conjugation by a surjective complex-linear isometry $U$ preserves Hermitian operators, so a description of these operators can be used to determine the form of $U$ by examining the map $H \mapsto U H U^{-1}$. 
An early example of this approach can be found in Lumer's work on isometries of Orlicz spaces~\cite{Lum}. 
Berkson and Porta~\cite{BerPor} studied Hermitian operators and one-parameter groups of isometries on Hardy spaces. 
Berkson~\cite{Ber} investigated the relation between Hermitian projections and orthogonality, while Partington~\cite{Par} and Fleming and Jamison~\cite{FleJam} studied Hermitian operators on absolute direct sums and the structure of isometries of direct sums, respectively. 

We now return to surjective real-linear isometries between complex Banach spaces. 
Here, a further question arises: how does such an isometry interact with scalar multiplication by the imaginary unit $i$? 
Several representation theorems separate the complex-linear and conjugate-linear components by decomposing the range into complementary subspaces. 
This phenomenon appears in the work of Ellis~\cite{Ell} on function spaces containing the constant function $1$ and in Miura's theorem for isometries between function algebras~\cite{Miu}. 
By Miura's theorem, for every surjective real-linear isometry $T$ from a uniformly closed function algebra $\A$ onto another such algebra $\mathcal{B}$, there exist a continuous unimodular function $u \colon \Ch(\mathcal{B}) \to \C$, a homeomorphism $\tau \colon \Ch(\mathcal{B}) \to \Ch(\A)$ and a clopen subset $\Omega$ of $\Ch(\mathcal{B})$ such that 
\begin{align*}
(T f)(y) =
\begin{cases}
u(y) f(\tau(y)) & (y \in \Omega), \\
u(y) \cc{f(\tau(y))} & (y \in \Ch(\mathcal{B}) \setminus \Omega) 
\end{cases}
\end{align*}
for every $f \in \A$. 
Here, $\Ch(\A)$ and $\Ch(\mathcal{B})$ denote the Choquet boundaries of $\A$ and $\mathcal{B}$, respectively. 
Hatori and Miura~\cite{HatMiu} extended this representation to the Shilov boundaries. 
For unital $C^\ast$-algebras, the representation theorem of Hatori and Watanabe~\cite[Proposition~2.1]{HatWat} likewise shows that a central projection $p$ in the range algebra determines two summands: the component of the isometry in one summand is complex-linear, and its component in the other is conjugate-linear. 
The surjective real-linear isometries of various other complex function spaces have also been determined (see, for example, \cite{AraDub, HatOi, HirMiu, Hos, KawKosMiu, KosMiuTakTak, MiuNiw1, MiuNiw2, MiuNiw3}). 
A common feature of the representations described above is that the complex-linear and conjugate-linear parts of the isometry are separated by a projection on the range space. 

Motivated by these results, we ask the following three questions. 
\begin{que}
Let $\X$ be a non-zero complex Banach space. 
In each of the following questions, $\Y$ ranges over all complex Banach spaces and $T \colon \Y \to \X$ over all surjective real-linear isometries. 

\begin{enumerate}[label=(\roman*),ref=\roman*]
\item\label{EnQuestion1} 
Under what conditions on $\X$ does every such $T$ admit a real-linear projection $P$ on $\X$ such that $P T$ is complex-linear and $(I - P) T$ is conjugate-linear? 

\item\label{EnQuestion2} 
Under what conditions on $\X$ is every such $T$ either complex-linear or conjugate-linear? 

\item\label{EnQuestion3} 
Suppose that $\X$ admits an isometric conjugation $C$, that is, a surjective conjugate-linear isometry $C$ on $\X$ with $C^2 = I$. 
Under what conditions on $\X$ and $C$ can every such $T$ be represented in the form  
\begin{align*}
T = P U + (I - P) C U, 
\end{align*}
where $P$ is a Hermitian projection on $\X$ and $U \colon \Y \to \X$ is a surjective complex-linear isometry? 
\end{enumerate}
\end{que}

Our approach to these questions is based on the observation that every surjective real-linear isometry $T \colon \Y \to \X$ transports the canonical complex structure of $\Y$ to a complex structure on the underlying real Banach space of $\X$ that is compatible with its norm. 
More precisely, multiplication by $i$ on $\Y$ is transported to the operator $J = T (i I_{\Y}) T^{-1}$ on $\X$. 
Conversely, every complex structure compatible with the norm of $\X$ arises in this way as $\Y$ and $T$ vary. 
For a given $T$, a projection $P$ as in Question~\eqref{EnQuestion1} exists if and only if $J$ commutes with $i I_{\X}$. 
In this case, $J$ acts as multiplication by $i$ on $P \X$ and by $- i$ on $(I - P) \X$.
Thus, Question~\eqref{EnQuestion1} reduces to determining when every complex structure compatible with the norm of $\X$ commutes with its canonical complex structure. 
To analyze these complex structures, we make use of skew-Hermitian operators. 
A bounded real-linear operator $K$ is said to be skew-Hermitian if $e^{t K}$ is an isometry for every $t \in \R$. 
Such operators on real Banach spaces were studied in detail by Rosenthal~\cite{RosKalSaa, Ros}. 
In fact, the complex structures compatible with the given norm are precisely the skew-Hermitian operators $J$ satisfying $J^2 = - I$. 
Such an operator $J$ commutes with $i I_{\X}$ if and only if its conjugate-linear part vanishes, and this part is itself skew-Hermitian. 

Our first main result, Theorem~\ref{ThmMain}, gives a complete answer to Question~\eqref{EnQuestion1}. 
We show that $\X$ has this decomposition property if and only if there is no non-zero conjugate-linear skew-Hermitian operator on $\X$. 
Moreover, whenever such a projection $P$ exists, it is uniquely determined by $T$ and is automatically Hermitian. 
We also characterize this decomposition property in terms of isometric complex structures and the operator norm topology on the real-linear isometry group. 
For an individual surjective real-linear isometry, we obtain geometric criteria for the existence of such a projection in terms of orthogonality, supporting hyperplanes and the geometry of the closed unit ball. 

A complete answer to Question~\eqref{EnQuestion2} follows almost immediately from Theorem~\ref{ThmMain} (see Corollary~\ref{CorMain}). 
Of particular interest for our applications, however, are complex Banach spaces on which the only Hermitian operators are real scalar multiples of the identity. 
For such spaces, every non-zero conjugate-linear skew-Hermitian operator can be normalized to obtain a conjugate-linear skew-Hermitian operator $K$ satisfying $K^2 = - I$. 
The operators $i I$, $K$ and $i K$ then satisfy the defining relations for the imaginary quaternion units, and thus give a quaternionic structure compatible with the norm of $\X$. 
Our second main result, Theorem~\ref{ThmDichotomy}, shows that the existence of such an isometric quaternionic structure is precisely the obstruction to the dichotomy in Question~\eqref{EnQuestion2} for such spaces. 

We now turn to Question~\eqref{EnQuestion3}. 
Let $C$ be an isometric conjugation on $\X$. 
Every representation as in Question~\eqref{EnQuestion3} gives a decomposition as in Question~\eqref{EnQuestion1}, and hence the decomposition property in Question~\eqref{EnQuestion1} is necessary. 
However, it is not sufficient in general (see Remark~\ref{RemProjectionCst}). 
Our third main result, Theorem~\ref{ThmDecomposition}, shows that every such $T$ admits the desired representation if and only if $\X$ has this decomposition property and $P + (I - P) C$ is a surjective isometry for every Hermitian projection $P$ on $\X$. 
Moreover, under these conditions, both $P$ and $U$ are uniquely determined by $T$. 

Finally, we present several applications of our main results. 
We give alternative proofs of the representation theorems of Miura for uniformly closed function algebras and of Hatori and Watanabe for unital $C^\ast$-algebras. 
Combining our main results with known descriptions of surjective complex-linear isometries, we determine the general form of surjective real-linear isometries on $C^1[0, 1]$, $\Lip[0, 1]$ and $\AC[0, 1]$ equipped with various norms. 
We also apply our results to several spaces of holomorphic functions on the open unit disk, including the Hardy, Bergman and Novinger--Oberlin spaces. 
These examples also illustrate how the choice of norm affects the decomposition of surjective real-linear isometries, even on the same underlying vector space.


\subsection{Notation and Main Results}\label{Subsec1-1}

Let $\X$ and $\Y$ be non-zero complex Banach spaces. 
We write $\X_\R$ for the underlying real Banach space of $\X$, and denote the closed unit ball and the unit sphere of $\X$ by $B_\X$ and $S_\X$, respectively. 
The identity operator on $\X$ is denoted by $I_\X$, or simply by $I$ when the underlying space is clear. 
We also write $\T = \set{\lam \in \C \colon |\lam| = 1}$ for the unit circle. 

An \textit{isometry} from $\X$ to $\Y$ is a map $T \colon \X \to \Y$ satisfying $\|T x - T y\| = \|x - y\|$ for all $x, y \in \X$. 
Neither linearity nor surjectivity is assumed in this definition. 
We denote by $\Isom{\X, \Y}$ the set of all surjective isometries from $\X$ onto $\Y$, and by $\IsomR{\X, \Y}$ and $\IsomC{\X, \Y}$ its subsets consisting of real-linear and complex-linear isometries, respectively. 
When $\Y = \X$, we abbreviate these sets to $\Isom{\X}$, $\IsomR{\X}$ and $\IsomC{\X}$, respectively. 
These are groups under composition. 

We denote by $\B{\X, \Y}$ and $\BR{\X, \Y}$ the spaces of all bounded complex-linear and real-linear operators from $\X$ to $\Y$, respectively, equipped with the operator norm. 
With scalar multiplication defined by $(\lam T)x = \lam(Tx)$, both are complex Banach spaces, and $\B{\X, \Y}$ is a closed complex subspace of $\BR{\X, \Y}$. 
We write $\B{\X} = \B{\X, \X}$ and $\BR{\X} = \BR{\X, \X}$. 
For real Banach spaces, we use the same notation $\BR{\cdot, \cdot}$ and $\IsomR{\cdot, \cdot}$ for bounded real-linear operators and surjective real-linear isometries, respectively. 
The complex dual of $\X$ is denoted by $\X^\ast = \B{\X, \C}$, whereas $(\X_\R)^\ast$ denotes the real dual $\BR{\X, \R}$ of $\X_\R$. 
We denote by $\eb{\X}$ the set of all extreme points of the closed unit ball of $\X^\ast$. 

A bounded complex-linear operator $H \in \B{\X}$ is said to be a \textit{Hermitian operator} if 
\begin{align*}
e^{i t H} \in \IsomC{\X} \qquad (\forall t \in \R). 
\end{align*}
For every $t \in \R$, the operator $e^{i t H}$ is complex-linear and has inverse $e^{- i t H}$. 
Thus, to verify that $H$ is Hermitian, it suffices to show that $e^{i t H}$ is an isometry for every $t \in \R$. 
The set of all Hermitian operators on $\X$ will be denoted by $\Herm{\X}$. 
Every real scalar multiple of the identity operator $I$ on $\X$ is a Hermitian operator. 
We call such operators \textit{trivial Hermitian operators}. 

Similarly, a bounded real-linear operator $S \in \BR{\X}$ is said to be a \textit{skew-Hermitian operator} if 
\begin{align*}
e^{t S} \in \IsomR{\X} \qquad (\forall t \in \R).
\end{align*}
We denote the set of all skew-Hermitian operators on $\X$ by $\sHerm{\X}$. 
As in the complex-linear case, to verify that $S \in \BR{\X}$ is skew-Hermitian, it suffices to show that $e^{t S}$ is an isometry for every $t \in \R$. 
We emphasize that, in this paper, Hermitian operators are required to be complex-linear, whereas skew-Hermitian operators are only required to be real-linear. 
In particular, a skew-Hermitian operator may be conjugate-linear. 
For a detailed study of skew-Hermitian operators, we refer the reader to Rosenthal \cite{Ros}. 

In this paper, a \textit{projection} on $\X$ means a bounded real-linear operator $P$ satisfying $P^2 = P$. 
Note that $I - P$ is also a projection and that both $P \X$ and $(I - P) \X$ are closed real subspaces of $\X$. 
If $P$ is complex-linear, then both subspaces are complex subspaces.
Moreover, $\X$ admits the topological direct sum decomposition 
\begin{align*}
\X = P \X \oplus (I - P) \X. 
\end{align*}
A projection $P$ on $\X$ is called a \textit{Hermitian projection} if $P \in \Herm{\X}$. 

We are now ready to state our first main result, which answers Question~\eqref{EnQuestion1} by characterizing the decomposition property in terms of conjugate-linear skew-Hermitian operators. 

\begin{thm}\label{ThmMain}
Let $\X$ be a non-zero complex Banach space. 
Then the following assertions are equivalent: 

\begin{enumerate}
\item\label{EnThmMain1} 
For every complex Banach space $\Y$ and every $T \in \IsomR{\Y, \X}$, there exists a real-linear projection $P$ on $\X$ such that $P T$ is complex-linear and $(I - P) T$ is conjugate-linear. 

\item\label{EnThmMain2} 
For every $T \in \IsomR{\X}$, there exists a real-linear projection $P$ on $\X$ such that $P T$ is complex-linear and $(I - P) T$ is conjugate-linear. 

\item\label{EnThmMain3} 
There is no non-zero conjugate-linear skew-Hermitian operator on $\X$. 
\end{enumerate}

If these equivalent conditions hold, then the projection $P$ in \eqref{EnThmMain1} is uniquely determined by $T$ and is Hermitian, and $Q = T^{-1} P T$ is a Hermitian projection on $\Y$. 
Moreover, the restrictions 
\begin{align*}
T|_{Q \Y} \colon Q \Y \to P \X \quad \text{and} \quad 
T|_{(I - Q) \Y} \colon (I - Q) \Y \to (I - P) \X 
\end{align*}
are surjective complex-linear and conjugate-linear isometries, respectively. 
\end{thm}

The equivalence of \eqref{EnThmMain1} and \eqref{EnThmMain2} shows that the decomposition property for all surjective real-linear isometries onto $\X$ is already determined by those from $\X$ onto itself. 
Note that if $P \ne 0, I$, neither $P T$ nor $(I - P) T$ is an isometry on $\Y$, since both have non-trivial kernels. 
Their restrictions to $Q \Y$ and $(I - Q) \Y$, respectively, are nevertheless isometries. 

As a consequence of Theorem~\ref{ThmMain}, we obtain a complete answer to Question~\eqref{EnQuestion2}.

\begin{cor}\label{CorMain}
Let $\X$ be a non-zero complex Banach space. 
Then the following assertions are equivalent: 
\begin{enumerate}
\item\label{EnCorMain1}
For every complex Banach space $\Y$, every $T \in \IsomR{\Y, \X}$ is either complex-linear or conjugate-linear. 

\item\label{EnCorMain2}
There is no non-zero conjugate-linear skew-Hermitian operator on $\X$, and the only Hermitian projections on $\X$ are $0$ and $I$. 
\end{enumerate}
\end{cor}

In contrast to Theorem~\ref{ThmMain}, it is not sufficient to consider only the case $\Y = \X$ in \eqref{EnCorMain1} of Corollary~\ref{CorMain} (see Remark~\ref{RemProjectionCst}). 
We also note that the equivalent conditions in Theorem~\ref{ThmMain} can fail even for a two-dimensional complex Hilbert space. 
Indeed, let $\H$ be the skew field of quaternions, regarded as a complex Banach space with respect to left multiplication by complex numbers and the absolute value. 
Then left multiplication by the quaternion unit $j$ is a non-zero conjugate-linear skew-Hermitian operator on $\H$ (see Example~\ref{ExaHilbert}). 

We now consider the case where $\Herm{\X} = \R I$. 
In this case, the only Hermitian projections on $\X$ are $0$ and $I$. 
Moreover, as the above example suggests, the absence of non-zero conjugate-linear skew-Hermitian operators admits a natural geometric interpretation in terms of quaternionic structures. 
We call a bounded conjugate-linear skew-Hermitian operator $K \colon \X \to \X$ satisfying $K^2 = - I$ an \textit{isometric quaternionic structure} on $\X$. 
With this terminology, our second main result can be stated as follows. 

\begin{thm}\label{ThmDichotomy}
Let $\X$ be a non-zero complex Banach space with $\Herm{\X} = \R I$. 
Then the following assertions are equivalent: 
\begin{enumerate}
\item\label{EnThmDichotomy1} 
For every complex Banach space $\Y$, every $T \in \IsomR{\Y, \X}$ is either complex-linear or conjugate-linear. 

\item\label{EnThmDichotomy2} 
Every $T \in \IsomR{\X}$ is either complex-linear or conjugate-linear. 

\item\label{EnThmDichotomy3} 
There is no isometric quaternionic structure on $\X$. 
\end{enumerate}
\end{thm}

Condition~\eqref{EnThmDichotomy3} is not automatically satisfied, even under the assumption $\Herm{\X} = \R I$. 
Indeed, Example~\ref{ExaQuaternionicNorm} shows that $\X = \H^2$, equipped with a suitable norm, satisfies $\Herm{\X} = \R I$, but admits an isometric quaternionic structure. 

We now turn to Question~\eqref{EnQuestion3}. 
A surjective conjugate-linear isometry $C \colon \X \to \X$ satisfying
\begin{align*}
C^2 = I
\end{align*}
is called an \textit{isometric conjugation} on $\X$. 
The following theorem answers Question~\eqref{EnQuestion3} by characterizing those pairs $(\X, C)$ for which every surjective real-linear isometry onto $\X$ admits a representation of the desired form. 

\begin{thm}\label{ThmDecomposition}
Let $\X$ be a non-zero complex Banach space, and let $C$ be an isometric conjugation on $\X$. 
Then the following assertions are equivalent: 
\begin{enumerate}
\item\label{EnThmDecomposition1} 
For every complex Banach space $\Y$ and every $T \in \IsomR{\Y, \X}$, there exist a Hermitian projection $P$ on $\X$ and $U \in \IsomC{\Y, \X}$ such that 
\begin{align*}
T = P U + (I - P) C U. 
\end{align*}

\item\label{EnThmDecomposition2} 
There is no non-zero conjugate-linear skew-Hermitian operator on $\X$, and 
\begin{align*}
P + (I - P) C \in \IsomR{\X} 
\end{align*}
for every Hermitian projection $P$ on $\X$. 
\end{enumerate}
Moreover, if these equivalent conditions hold, then $C$ commutes with every Hermitian projection on $\X$, and the operators $P$ and $U$ in \eqref{EnThmDecomposition1} are uniquely determined by $T$. 
\end{thm}

As in Corollary~\ref{CorMain}, it is not sufficient to consider only the case $\Y = \X$ in \eqref{EnThmDecomposition1} (see Remark~\ref{RemProjectionCst}). 
If, for some fixed $p \ne 2$, every Hermitian projection on $\X$ is an $\ell^p$-projection, then the isometry condition in \eqref{EnThmDecomposition2} can be replaced by the simpler condition that $C P = P C$ for every Hermitian projection $P$ on $\X$ (see Section~\ref{SecProofMainCorollaries} for the definition and details). 

In Section~\ref{SecProofMainTheorems}, we prove Theorems~\ref{ThmMain}, \ref{ThmDichotomy} and~\ref{ThmDecomposition}, together with Corollary~\ref{CorMain}, by studying the isometric complex structures on the underlying real Banach space. 
In Section~\ref{SecGeometricCharacterization}, we characterize the decomposition property in terms of the operator norm topology on the group of surjective real-linear isometries. 
We then give criteria, in terms of orthogonality, supporting hyperplanes and the geometry of the unit ball, for an individual isometry to admit such a decomposition. 
In Section~\ref{ApplicationsUniformAlgebras}, we apply the main results to derive known representation theorems for uniformly closed function algebras and unital $C^\ast$-algebras. 
In Section~\ref{SecProofMainCorollaries}, we study decompositions by $\ell^p$-projections using Cunningham $p$-algebras and centralizers. 
The final two sections apply our main results to concrete function spaces. 
Section~\ref{SecApplicationsDiff} considers some function spaces on the unit interval $[0, 1]$ under several norms, while Section~\ref{SecApplicationsHol} treats Hardy, Bergman and Novinger--Oberlin spaces on the unit disk.


\section{Proofs of the Main Theorems}\label{SecProofMainTheorems}

The definition of a skew-Hermitian operator given in the preceding section applies equally well to real Banach spaces. 
Let $\E$ be a real or complex Banach space. 
An operator $S \in \BR{\E}$ is called a \textit{skew-Hermitian operator} on $\E$ if 
\begin{align*}
e^{t S} \in \IsomR{\E} 
\end{align*}
for every $t \in \R$. 
The set of all skew-Hermitian operators will be denoted by $\sHerm{\E}$. 
We begin by recalling some basic properties of skew-Hermitian operators from Rosenthal \cite{Ros} (see also \cite[Section~1]{RosKalSaa} or \cite[Section~9.4]{FleJam2}). 

\begin{lem}[{Rosenthal \cite[Proposition~1.2]{Ros}}]\label{LemSkewHermitian}
For every Banach space $\E$, the set $\sHerm{\E}$ is a closed real subspace of $\BR{\E}$. 
Moreover, it is closed under commutators, that is, $[S_1, S_2] = S_1 S_2 - S_2 S_1 \in \sHerm{\E}$ whenever $S_1, S_2 \in \sHerm{\E}$. 
Furthermore, if $\E'$ is another Banach space, $T \in \IsomR{\E, \E'}$ and $S \in \sHerm{\E}$, then $T S T^{-1} \in \sHerm{\E'}$. 
\end{lem}

\begin{proof}
By \cite[Theorem~1.1 and Proposition~1.2]{Ros}, the set $\sHerm{\E}$ is a closed real vector subspace of $\BR{\E}$ and is closed under commutators. 
Let $T \in \IsomR{\E, \E'}$. 
For every $S \in \sHerm{\E}$ and $t \in \R$, we have $e^{t T S T^{-1}} = T e^{t S} T^{-1} \in \IsomR{\E'}$. 
\end{proof}

We record the following elementary observation about skew-Hermitian operators for repeated use below. 

\begin{lem}\label{LemSkewHermitianSquare}
Let $\E$ be a real or complex Banach space and let $K \in \sHerm{\E}$. 
If $K^2 = a I$ for some $a \ge 0$, then $K = 0$. 
\end{lem}

\begin{proof}
Since $K^{2 n + 1} = a^n K$ for every non-negative integer $n$, we have 
\begin{align*}
\frac{1}{2} (e^{t K} - e^{- t K}) 
= \sum_{n = 0}^\infty \frac{t^{2 n + 1} K^{2 n + 1}}{(2 n + 1)!} 
= \left( \sum_{n = 0}^\infty \frac{a^n t^{2 n + 1}}{(2 n + 1)!} \right) K 
\end{align*}
for every $t \in \R$. 
Since $a \ge 0$ and $K$ is skew-Hermitian, we obtain 
\begin{align*}
t \|K\| 
\le \left(\sum_{n = 0}^\infty \frac{a^n t^{2 n + 1}}{(2 n + 1)!} \right) \|K\| 
= \frac{1}{2} \|e^{t K} - e^{- t K}\| 
\le 1 
\end{align*}
for every $t > 0$. 
Letting $t \to \infty$, we conclude that $K = 0$. 
\end{proof}

An \textit{isometric complex structure} on a real Banach space $\E$ is a skew-Hermitian operator $J \in \sHerm{\E}$ such that $J^2 = - I$. 
Let $\J(\E)$ denote the set of all isometric complex structures on $\E$, equipped with the operator norm metric. 
The next lemma is the operator-valued analogue of Euler's formula. 

\begin{lem}\label{LemEulerFormula}
Let $\E$ be a real Banach space, and let $J \in \J(\E)$. 
Then 
\begin{align*}
e^{t J} = (\cos t) I + (\sin t) J 
\end{align*}
for every $t \in \R$. 
In particular, $J$ itself is a surjective real-linear isometry on $\E$. 
\end{lem}

\begin{proof}
By $J^2 = - I$, we have 
\begin{align*}
e^{t J} 
= \sum_{k = 0}^\infty \frac{1}{k!} (t J)^k 
= \sum_{k = 0}^\infty \frac{(-1)^k t^{2 k}}{(2 k)!} I + \sum_{k = 0}^\infty \frac{(-1)^k t^{2 k + 1}}{(2 k + 1)!} J 
= (\cos t) I + (\sin t) J. 
\end{align*}
Since $J = e^{\frac{\pi}{2} J}$, the operator $J$ is a surjective real-linear isometry, as desired. 
\end{proof}

If $\E$ admits an isometric complex structure $J$, then complex scalar multiplication on $\E$ can be defined by 
\begin{align}\label{EqActionComplex}
(a + i b) \cdot_J x = a x + b J x 
\end{align}
for every $a, b \in \R$ and every $x \in \E$. 
Moreover, Lemma~\ref{LemEulerFormula} shows that 
\begin{align*}
\|(a + i b) \cdot_J x\| = \sqrt{a^2 + b^2} \|x\| 
\end{align*}
for every $a, b \in \R$ and every $x \in \E$. 
Thus, this complex scalar multiplication is compatible with the norm, and $\E$ becomes a complex Banach space under this scalar multiplication. 

For a complex vector space $\X$, we denote by $\Theta_\X$ the operator defined by $\Theta_\X = i I$ and call it the \textit{canonical complex structure} of $\X$. 
If $\X$ is a complex Banach space, then $\Theta_\X \in \J(\X_\R)$, since $\Theta_\X^2 = - I$ and $e^{t \Theta_\X} = e^{i t} I$ is an isometry for every $t \in \R$.  
The following lemma gives the familiar characterization of complex-linear and conjugate-linear maps in terms of their interaction with the canonical complex structures. 
Since it is straightforward to verify, we omit its proof. 

\begin{lem}\label{LemComplexStructure}
Let $\X$ and $\Y$ be complex vector spaces, and let $T \colon \Y \to \X$ be a real-linear map. 
Then $T$ is complex-linear if and only if $T \Theta_\Y = \Theta_\X T$, and $T$ is conjugate-linear if and only if $T \Theta_\Y = - \Theta_\X T$. 
\end{lem}

The following elementary observation plays a fundamental role in our approach. 
It allows us to reformulate questions about surjective real-linear isometries onto $\X$ in terms of isometric complex structures on $\X_\R$. 

\begin{lem}\label{LemRealizationComplexStructure}
Let $\X$ be a complex Banach space and let $J \in \BR{\X}$. 
Then $J \in \J(\X_\R)$ if and only if there exist a complex Banach space $\Y$ and $T \in \IsomR{\Y, \X}$ such that 
\begin{align*}
J = T \Theta_\Y T^{-1}. 
\end{align*}
\end{lem}

\begin{proof}
Suppose that $J \in \J(\X_\R)$. 
Equip $\X_\R$ with the complex scalar multiplication $\cdot_J$ defined by \eqref{EqActionComplex}, and denote the resulting complex Banach space by $\Y$. 
Then $\Theta_\Y = J$, and the identity map $T \colon \Y \to \X$ is a surjective real-linear isometry satisfying $J = T \Theta_\Y T^{-1}$. 

Conversely, suppose that $J = T \Theta_\Y T^{-1}$ for some complex Banach space $\Y$ and some $T \in \IsomR{\Y, \X}$. 
Since $\Theta_\Y \in \J(\Y_\R)$, it follows from Lemma~\ref{LemSkewHermitian} that $J$ is skew-Hermitian. 
Moreover, $J^2 = T \Theta_\Y^2 T^{-1} = - I$. 
Thus, we conclude that $J \in \J(\X_\R)$. 
\end{proof}

The following lemma gives the canonical decomposition of a bounded real-linear map into its complex-linear and conjugate-linear parts. 

\begin{lem}\label{LemDecomp}
Let $\X$ and $\Y$ be complex Banach spaces, and let $A \in \BR{\Y, \X}$. 
Then $A$ admits a unique decomposition $A = A_+ + A_-$, where $A_+$ is bounded and complex-linear and $A_-$ is bounded and conjugate-linear. 
These operators are given by 
\begin{align}\label{EqLemDecomp}
A_+ = \frac{1}{2} (A - \Theta_\X A \Theta_\Y) \quad \text{and} \quad 
A_- = \frac{1}{2} (A + \Theta_\X A \Theta_\Y), 
\end{align}
and satisfy $\|A_+\|, \|A_-\| \le \|A\|$. 
Furthermore, if $\Y = \X$, then $A \in \sHerm{\X}$ if and only if $A_+, A_- \in \sHerm{\X}$. 
\end{lem}

\begin{proof}
For $A \in \BR{\Y, \X}$, define $A_+$ and $A_-$ by \eqref{EqLemDecomp}. 
Then $A = A_+ + A_-$ and $\|A_+\|, \|A_-\| \le \|A\|$. 
Since $\Theta_\X^2 = - I$ and $\Theta_\Y^2 = - I$, we have 
\begin{align*}
A_+ \Theta_\Y 
= \frac{1}{2} (A \Theta_\Y + \Theta_\X A) 
= \Theta_\X A_+, 
\quad \text{and} \quad 
A_- \Theta_\Y 
= \frac{1}{2} (A \Theta_\Y - \Theta_\X A) 
= - \Theta_\X A_-. 
\end{align*}
By Lemma~\ref{LemComplexStructure}, $A_+$ is complex-linear and $A_-$ is conjugate-linear. 

To prove uniqueness, suppose that $A = S + K$, where $S$ is bounded and complex-linear and $K$ is bounded and conjugate-linear. 
Then $A_+ - S = K - A_-$ is both complex-linear and conjugate-linear, and hence is zero. 
Thus, $S = A_+$ and $K = A_-$. 

Finally, suppose that $\Y = \X$, and write $\Theta = \Theta_\X$. 
By Lemma~\ref{LemSkewHermitian}, $\sHerm{\X}$ is a real vector space invariant under conjugation by surjective real-linear isometries. 
Since $\Theta$ is such an isometry and $\Theta^{-1} = - \Theta$, for every $A \in \sHerm{\X}$ we have 
\begin{align*}
- \Theta A \Theta = \Theta A \Theta^{-1} \in \sHerm{\X}. 
\end{align*}
The formulas \eqref{EqLemDecomp} show that both $A_+$ and $A_-$ are real-linear combinations of $A$ and $- \Theta A \Theta$, which shows that $A_+, A_- \in \sHerm{\X}$. 
Conversely, if $A_+, A_- \in \sHerm{\X}$, then their sum $A = A_+ + A_-$ also belongs to $\sHerm{\X}$. 
This completes the proof. 
\end{proof}

Given a complex Banach space $\X$, its underlying real Banach space $\X_\R$ has the canonical complex structure $\Theta_\X$ of $\X$. 
What other isometric complex structures can exist on $\X_\R$? 
We begin by characterizing isometric complex structures in terms of Hermitian and skew-Hermitian operators. 

\begin{prop}\label{PropComplexStructureRepresentation}
Let $\X$ be a complex Banach space. 
Then
\begin{align*}
\J(\X_\R)
=
\set{
\Theta_\X H + K : 
\begin{array}{l}
H \in \Herm{\X}, \\
K \in \sHerm{\X} \text{ is conjugate-linear}, \\
H^2 - K^2 = I, \quad H K = K H 
\end{array}
}. 
\end{align*}
For each $J \in \J(\X_\R)$, the operators $H$ and $K$ in this representation are uniquely determined by
\begin{align}\label{EqPropComplexStructureRepresentation}
H = - \frac{\Theta_\X J + J \Theta_\X}{2} 
\quad \text{and} \quad 
K = \frac{J + \Theta_\X J \Theta_\X}{2}. 
\end{align}
\end{prop}

\begin{proof}
Let $J \in \J(\X_\R)$. 
We set $H = - \Theta_\X J_+$ and $K = J_-$, where $J_+$ and $J_-$ are the complex-linear and conjugate-linear parts of $J$ given by \eqref{EqLemDecomp}, respectively. 
Then we have $J = J_+ + J_- = \Theta_\X H + K$, and the formulas in \eqref{EqPropComplexStructureRepresentation} follow directly from \eqref{EqLemDecomp}. 
Since $J \in \sHerm{\X}$, it follows from Lemma~\ref{LemDecomp} that $J_+, J_- \in \sHerm{\X}$. 
Hence, $K = J_-$ is a conjugate-linear skew-Hermitian operator. 
Moreover, $H$ is complex-linear, and since $e^{i t H} = e^{t J_+} \in \IsomR{\X}$ for every $t \in \R$, we conclude that $H \in \Herm{\X}$. 

Since $H$ is complex-linear and $K$ is conjugate-linear, Lemma~\ref{LemComplexStructure} implies that 
\begin{align*}
- I 
= J^2 
= (\Theta_\X H + K)^2 
= - H^2 + K^2 + \Theta_\X (H K - K H). 
\end{align*}
Here, $- H^2 + K^2$ is complex-linear, whereas $\Theta_\X (H K - K H)$ is conjugate-linear. 
The uniqueness of the complex-linear and conjugate-linear decomposition therefore gives $H^2 - K^2 = I$ and $H K = K H$. 
Finally, the uniqueness of $H$ and $K$ follows from Lemma~\ref{LemDecomp}, since $\Theta_\X H$ and $K$ are the complex-linear and conjugate-linear parts of $J$, respectively. 

Conversely, assume that $H \in \Herm{\X}$ and that $K \in \sHerm{\X}$ is conjugate-linear, with $H^2 - K^2 = I$ and $H K = K H$. 
Since $\Theta_\X H$ and $K$ are skew-Hermitian, Lemma~\ref{LemSkewHermitian} shows that $J = \Theta_\X H + K$ is skew-Hermitian. 
The preceding calculation gives $J^2 = - I$, and hence $J \in \J(\X_\R)$. 
The proof is complete. 
\end{proof}

Next, we characterize the absence of non-zero conjugate-linear skew-Hermitian operators in terms of complex structures. 
To this end, we establish the following simple lemma. 

\begin{lem}\label{LemCommutingComplexStructure}
Let $\X$ be a complex Banach space. 
For $J \in \J(\X_\R)$, the following conditions are equivalent: 
\begin{enumerate}
\item\label{EnLemCommutingComplexStructure1} 
$J \Theta_\X = \Theta_\X J$. 

\item\label{EnLemCommutingComplexStructure2} 
There exists a Hermitian projection $P$ on $\X$ such that $J = \Theta_\X (2 P - I)$. 
\end{enumerate}
When these conditions hold, $P$ is uniquely determined by 
\begin{align*}
P = \frac{1}{2} (I - \Theta_\X J). 
\end{align*}
\end{lem}

\begin{proof}
Assume that $J \Theta_\X = \Theta_\X J$. 
Then $J$ is complex-linear by Lemma~\ref{LemComplexStructure}. 
By Proposition~\ref{PropComplexStructureRepresentation}, we can write $J = \Theta_\X H + K$, where $H \in \Herm{\X}$ and $K \in \sHerm{\X}$ is conjugate-linear with $H^2 - K^2 = I$ and $H K = K H$. 
Since $J$ and $H$ are complex-linear, so is $K$, and hence $K = 0$. 
Thus, we obtain $J = \Theta_\X H$ and $H^2 = I$. 
Set $P = \frac{1}{2} (I + H) = \frac{1}{2} (I - \Theta_\X J)$. 
Then we see that $P^2 = P$ and that $e^{i t P} = e^{\frac{i t}{2}} e^{\frac{i t}{2} H}$ is a surjective isometry for every $t \in \R$. 
Thus, $P$ is a Hermitian projection and $J = \Theta_\X (2 P - I)$. 

Conversely, assume that $J = \Theta_\X (2 P - I)$ for a Hermitian projection $P$ on $\X$. 
Since $P$ is complex-linear, it commutes with $\Theta_\X$ by Lemma~\ref{LemComplexStructure}, and thus $J \Theta_\X = \Theta_\X J$. 
Finally, the identity $J = \Theta_\X (2 P - I)$ gives
\begin{align*}
P = \frac{1}{2} (I - \Theta_\X J), 
\end{align*}
which proves the uniqueness of $P$. 
\end{proof}

The next proposition states that the absence of non-zero conjugate-linear skew-Hermitian operators is equivalent to the canonical complex structure $\Theta_\X$ being an isolated point of the set of isometric complex structures in the operator norm metric. 
Under this condition, every isometric complex structure on $\X_\R$ can be written as $\Theta_\X (2 P - I)$ for some Hermitian projection $P$. 
Here, $2 P - I$ is a reflection that acts as the identity on $P \X$ and as multiplication by $-1$ on $(I - P) \X$. 
Thus, $\Theta_\X (2 P - I)$ agrees with the original complex structure $\Theta_\X$ on $P \X$ and with its negative $- \Theta_\X$ on $(I - P) \X$. 
In other words, when there are no non-zero conjugate-linear skew-Hermitian operators, every isometric complex structure is obtained by retaining the original complex structure on one summand of a decomposition induced by a Hermitian projection and replacing it with its conjugate on the other. 

\begin{prop}\label{PropIsolatedComplexStructure}
Let $\X$ be a non-zero complex Banach space. 
Then the following conditions are equivalent: 
\begin{enumerate}
\item\label{EnPropIsolatedComplexStructure1} 
There is no non-zero conjugate-linear skew-Hermitian operator on $\X$. 

\item\label{EnPropIsolatedComplexStructure2} 
Every $J \in \J(\X_\R)$ commutes with $\Theta_\X$. 

\item\label{EnPropIsolatedComplexStructure3} 
For every $J \in \J(\X_\R)$, there exists a Hermitian projection $P$ on $\X$ such that $J = \Theta_\X (2 P - I)$. 

\item\label{EnPropIsolatedComplexStructure4} 
$\|J - \Theta_\X\| = 2$ for every $J \in \J(\X_\R) \setminus \set{\Theta_\X}$. 

\item\label{EnPropIsolatedComplexStructure5} 
$\Theta_\X$ is an isolated point of $\J(\X_\R)$ in the operator norm metric. 
\end{enumerate}
If these equivalent conditions hold, then 
\begin{align}\label{EqPropIsolatedComplexStructure}
\J(\X_\R) = \set{\Theta_\X (2 P - I) : P \text{ is a Hermitian projection on } \X}. 
\end{align}
\end{prop}

\begin{proof}
The implication \eqref{EnPropIsolatedComplexStructure2} $\Rightarrow$ \eqref{EnPropIsolatedComplexStructure3} follows from Lemma~\ref{LemCommutingComplexStructure}, and \eqref{EnPropIsolatedComplexStructure4} $\Rightarrow$ \eqref{EnPropIsolatedComplexStructure5} is immediate. 
We prove the remaining implications and \eqref{EqPropIsolatedComplexStructure}. 

\medskip
\eqref{EnPropIsolatedComplexStructure1} $\Rightarrow$ \eqref{EnPropIsolatedComplexStructure2}. 
Let $J \in \J(\X_\R)$. 
By Proposition~\ref{PropComplexStructureRepresentation}, we can write $J = \Theta_\X H + K$, where $H \in \Herm{\X}$ and $K$ is conjugate-linear and skew-Hermitian. 
The assumption gives $K = 0$, which proves that $J = \Theta_\X H$ commutes with $\Theta_\X$. 

\medskip
\eqref{EnPropIsolatedComplexStructure3} $\Rightarrow$ \eqref{EnPropIsolatedComplexStructure4}. 
Let $J \in \J(\X_\R) \setminus \set{\Theta_\X}$. 
By the assumption, $J = \Theta_\X (2 P - I)$ for some Hermitian projection $P$ on $\X$. 
Since $J \ne \Theta_\X$, the projection $I - P$ is non-zero and has norm at least $1$. 
As $\Theta_\X$ is a surjective isometry, we obtain  
\begin{align*}
\|J - \Theta_\X\| 
= 2 \|\Theta_\X (I - P)\| 
= 2 \|I - P\| 
\ge 2. 
\end{align*}
On the other hand, Lemma~\ref{LemEulerFormula} gives $\|J\| = \|\Theta_\X\| = 1$, and hence $\|J - \Theta_\X\| \le 2$. 
Thus, we obtain $\|J - \Theta_\X\| = 2$. 

\medskip
\eqref{EnPropIsolatedComplexStructure5} $\Rightarrow$ \eqref{EnPropIsolatedComplexStructure1}. 
Let $K \in \sHerm{\X}$ be conjugate-linear, and define 
\begin{align*}
J_t = e^{t K} \Theta_\X e^{- t K} 
\end{align*}
for every $t \in \R$. 
By Lemma~\ref{LemSkewHermitian}, $J_t$ is skew-Hermitian, and $J_t^2 = - I$. 
Thus, $J_t \in \J(\X_\R)$ for every $t \in \R$. 
Moreover, $J_t \to \Theta_\X$ in operator norm as $t \to 0$. 
Since $\Theta_\X$ is isolated in $\J(\X_\R)$, we have $J_t = \Theta_\X$, that is, 
\begin{align*}
e^{t K} \Theta_\X = \Theta_\X e^{t K} 
\end{align*}
for all $t$ sufficiently close to $0$. 
By the differentiation formula for the exponential map (see \cite[Theorem~11.12]{Cha}), the operator norm derivative of $t \mapsto e^{t K}$ at $t = 0$ is $K$. 
Differentiating the preceding identity at $t = 0$, we obtain $K \Theta_\X = \Theta_\X K$, which proves that $K$ is complex-linear. 
Since $K$ is also conjugate-linear, we conclude that $K = 0$. 

\medskip
Finally, we show \eqref{EqPropIsolatedComplexStructure} under these equivalent conditions. 
Condition~\eqref{EnPropIsolatedComplexStructure3} gives one inclusion. 
Conversely, if $P$ is a Hermitian projection on $\X$, then $J = \Theta_\X (2 P - I)$ satisfies $J^2 = - I$ and $e^{t J} = e^{- i t} e^{2 i t P}$ for every $t \in \R$. 
Thus, $J \in \J(\X_\R)$, which proves the reverse inclusion. 
The proof is complete. 
\end{proof}

We now turn to the decomposition of surjective real-linear isometries into complex-linear and conjugate-linear parts. 
The next lemma shows that a real-linear projection separating the complex-linear and conjugate-linear parts of a surjective isometry is automatically Hermitian. 

\begin{lem}\label{LemRealProjectionHermitian}
Let $\X$ and $\Y$ be complex Banach spaces, and let $T \in \IsomR{\Y, \X}$. 
If $P \colon \X \to \X$ is a real-linear projection such that $P T$ is complex-linear and $(I - P) T$ is conjugate-linear, then $P$ is a Hermitian projection. 
\end{lem}

\begin{proof}
The surjectivity of $T$ implies that $P \X = P T \Y$ and $(I - P) \X = (I - P) T \Y$. 
Since $P T$ is complex-linear and $(I - P) T$ is conjugate-linear, we see that $P \X$ and $(I - P) \X$ are complex subspaces of $\X$. 
Let $x \in \X$. 
Then $x$ is uniquely written as $x = u + v$ with $u \in P \X$ and $v \in (I - P) \X$. 
Since $i u \in P \X$ and $i v \in (I - P) \X$, we have 
\begin{align*}
P(i x) 
= P(i u + i v) 
= i u 
= i P x, 
\end{align*}
which proves that $P$ is complex-linear. 

To prove that $P \in \Herm{\X}$, fix $t \in \R$ arbitrarily. 
Let $x \in \X$, and set $y = T^{-1} x$. 
The complex-linearity of $P T$ and the conjugate-linearity of $(I - P) T$ give 
\begin{align*}
T(e^\frac{i t}{2} y) 
& = P T (e^\frac{i t}{2} y) + (I - P) T (e^\frac{i t}{2} y) 
= e^\frac{i t}{2} P T y + e^{- \frac{i t}{2}} (I - P) T y \\
& = e^\frac{i t}{2} P x + e^{- \frac{i t}{2}} (I - P) x. 
\end{align*}
Since $T$ is an isometry, we have $\|T(e^\frac{i t}{2} y)\| = \|e^\frac{i t}{2} y\| = \|y\| = \|T y\| = \|x\|$. 
It follows that 
\begin{align*}
\|e^\frac{i t}{2} P x + e^{- \frac{i t}{2}} (I - P) x\| 
= \|T(e^\frac{i t}{2} y)\| 
= \|x\|, 
\end{align*}
which implies that $\|(e^{i t} P + (I - P)) x\| = \|x\|$. 
Since $P^2 = P$, we see that 
\begin{align*}
e^{i t P} 
= I + \sum_{k = 1}^\infty \frac{(i t P)^k}{k !} 
= I + \left(\sum_{k = 1}^\infty \frac{(i t)^k}{k !}\right) P 
= I + (e^{i t} - 1) P 
= e^{i t} P + (I - P). 
\end{align*}
Thus, we obtain $\|e^{i t P} x\| = \|x\|$ for every $x \in \X$ and $t \in \R$. 
Consequently, $P$ is a Hermitian projection. 
\end{proof}

We are now ready to prove Theorem~\ref{ThmMain}. 
The key observation is that every $T \in \IsomR{\Y, \X}$ transports the canonical complex structure of $\Y$ to an isometric complex structure $T \Theta_\Y T^{-1}$ on $\X_\R$, and that the existence of the desired projection forces this structure to commute with $\Theta_\X$. 

\begin{proof}[{\bf Proof of Theorem~\ref{ThmMain}}]
\eqref{EnThmMain1} $\Rightarrow$ \eqref{EnThmMain2}. 
This is immediate by taking $\Y = \X$. 

\eqref{EnThmMain2} $\Rightarrow$ \eqref{EnThmMain3}. 
Assume \eqref{EnThmMain2}, and let $K$ be a conjugate-linear skew-Hermitian operator on $\X$. 
For every $t \in \R$, we set 
\begin{align*}
T_t = e^{t K} \in \IsomR{\X} \quad \text{and} \quad 
J_t = T_t \Theta_\X T_t^{-1}. 
\end{align*}
We show that $J_t$ commutes with $\Theta_\X$ for every $t \in \R$. 
Fix $t \in \R$ arbitrarily. 
By the assumption \eqref{EnThmMain2}, there exists a real-linear projection $P$ on $\X$ such that $P T_t$ is complex-linear and $(I - P) T_t$ is conjugate-linear. 
Lemma~\ref{LemRealProjectionHermitian} shows that $P$ is a Hermitian projection. 
By Lemma~\ref{LemComplexStructure}, we have 
\begin{align*}
P T_t \Theta_\X = \Theta_\X P T_t \quad \text{and} \quad 
(I - P) T_t \Theta_\X = - \Theta_\X (I - P) T_t. 
\end{align*}
Adding these identities gives $T_t \Theta_\X = \Theta_\X (2 P - I) T_t$. 
Hence $J_t = \Theta_\X (2 P - I)$. 
Since $P$ is complex-linear, $J_t$ commutes with $\Theta_\X$, as desired. 

Differentiating the identity $J_t \Theta_\X = \Theta_\X J_t$ at $t = 0$, we obtain 
\begin{align*}
(K \Theta_\X - \Theta_\X K) \Theta_\X 
= \Theta_\X (K \Theta_\X - \Theta_\X K). 
\end{align*}
Since $K \Theta_\X = - \Theta_\X K$ and $\Theta_\X^2 = - I$, the left-hand side equals $- 2 K$, whereas the right-hand side equals $2 K$. 
Therefore, we conclude that $K = 0$. 

\medskip
\eqref{EnThmMain3} $\Rightarrow$ \eqref{EnThmMain1}. 
Assume that there is no non-zero conjugate-linear skew-Hermitian operator on $\X$. 
Let $\Y$ be a complex Banach space, and let $T \in \IsomR{\Y, \X}$. 
Set $J = T \Theta_\Y T^{-1}$. 
By Lemma~\ref{LemRealizationComplexStructure}, we have $J \in \J(\X_\R)$. 
Proposition~\ref{PropIsolatedComplexStructure} gives a Hermitian projection $P$ on $\X$ such that $J = \Theta_\X (2 P - I)$. 
In particular, $P J = \Theta_\X P$ and $(I - P) J = - \Theta_\X (I - P)$. 
By the definition of $J$, we have $T \Theta_\Y = J T$, and hence 
\begin{align*}
P T \Theta_\Y = P J T = \Theta_\X P T \quad \text{and} \quad 
(I - P) T \Theta_\Y = (I - P) J T = - \Theta_\X (I - P) T. 
\end{align*}
By Lemma~\ref{LemComplexStructure}, $P T$ is complex-linear and $(I - P) T$ is conjugate-linear. 
This establishes \eqref{EnThmMain1}. 

\medskip
It remains to prove the additional assertions. 
Let $\Y$ be a complex Banach space and $T \in \IsomR{\Y, \X}$. 
Suppose that $P$ is a real-linear projection on $\X$ such that $P T$ is complex-linear and $(I - P) T$ is conjugate-linear. 
By Lemma~\ref{LemComplexStructure}, we have $P T \Theta_\Y = \Theta_\X P T$ and $(I - P) T \Theta_\Y = - \Theta_\X (I - P) T$. Adding these identities, we obtain $T \Theta_\Y = \Theta_\X (2 P - I) T$. 
Consequently, we obtain 
\begin{align*}
P = \frac{1}{2} (I - \Theta_\X T \Theta_\Y T^{-1}), 
\end{align*}
which proves the uniqueness of $P$. 

Set $Q = T^{-1} P T$. 
Then $Q$ is a real-linear projection, and $T Q = P T$ and $T (I - Q) = (I - P) T$. 
Moreover, 
\begin{align*}
Q \Y = \ker ((I - P) T) \quad \text{and} \quad (I - Q) \Y = \ker (P T). 
\end{align*}
Both kernels are complex subspaces, since $(I - P) T$ is conjugate-linear and $P T$ is complex-linear. 
Thus, we have $Q(i y) = Q(i Q y + i (I - Q) y) = i Q y$ for every $y \in \Y$, which proves that $Q$ is complex-linear. 
Since $P T$ and $Q$ are complex-linear and $T Q = P T$, we have 
\begin{align*}
T \Theta_\Y Q 
= T Q \Theta_\Y 
= P T \Theta_\Y 
= \Theta_\X P T. 
\end{align*}
Hence, we obtain $i Q = T^{-1} (i P) T$. 
Recalling that $P$ is a Hermitian projection by Lemma~\ref{LemRealProjectionHermitian}, we see that 
\begin{align*}
e^{i t Q} = T^{-1} e^{i t P} T \in \IsomR{\Y} 
\end{align*}
for every $t \in \R$, which proves that $Q$ is a Hermitian projection. 

The map $T$ agrees with $P T$ on $Q \Y$, whereas it agrees with $(I - P) T$ on $(I - Q) \Y$. 
Thus, the restrictions $T|_{Q \Y}$ and $T|_{(I - Q) \Y}$ are complex-linear and conjugate-linear, respectively. 
The identities $T Q = P T$ and $T (I - Q) = (I - P) T$, together with the surjectivity of $T$, give 
\begin{align*}
T(Q \Y) = P \X \quad \text{and} \quad T((I - Q) \Y) = (I - P) \X. 
\end{align*}
Since $T$ is an isometry, these restrictions are surjective isometries onto the respective subspaces. 
The proof is complete. 
\end{proof}

Theorem~\ref{ThmMain}, combined with Lemma~\ref{LemRealizationComplexStructure}, also yields a characterization of the dichotomy in Question~\eqref{EnQuestion2}. 
Indeed, this dichotomy is equivalent to the condition that $\J(\X_\R) = \set{\Theta_\X, - \Theta_\X}$. 

\begin{proof}[{\bf Proof of Corollary~\ref{CorMain}}]
The implication \eqref{EnCorMain2} $\Rightarrow$ \eqref{EnCorMain1} follows immediately from Theorem~\ref{ThmMain}. 

Conversely, assume \eqref{EnCorMain1}. 
If $T \in \IsomR{\Y, \X}$ is complex-linear or conjugate-linear, then the desired decomposition is obtained by taking $P = I$ or $P = 0$, respectively. 
Thus, by Theorem~\ref{ThmMain}, there is no non-zero conjugate-linear skew-Hermitian operator on $\X$. 
By Lemma~\ref{LemRealizationComplexStructure}, every $J \in \J(\X_\R)$ can be written as $J = T \Theta_\Y T^{-1}$ for some complex Banach space $\Y$ and some $T \in \IsomR{\Y, \X}$. 
Hence, assumption \eqref{EnCorMain1} implies that $\J(\X_\R) = \set{\Theta_\X, - \Theta_\X}$. 
It follows from \eqref{EqPropIsolatedComplexStructure} that the only Hermitian projections on $\X$ are $0$ and $I$. 
This establishes \eqref{EnCorMain2}. 
\end{proof}

The following example shows that even a two-dimensional Hilbert space can fail to have the decomposition property, and that quaternionic multiplication provides the obstruction. 

\begin{exa}\label{ExaHilbert}
Let $\H$ be the skew field of quaternions with the standard units $i, j, k$, and regard $\C = \R + \R i$ as a subfield of $\H$. 
Recall that the imaginary units $i, j, k$ satisfy $i^2 = j^2 = k^2 = i j k = - 1$. 
We consider $\H$ as a complex Banach space, where the scalar multiplication is left multiplication by complex numbers and the norm is the absolute value $|\cdot|$ on $\H$. 
Define $K \colon \H \to \H$ to be left multiplication by the second imaginary unit $j$, that is, $K q = j q$ for every $q \in \H$. 
Since $j \lam = \cc{\lam} j$ for every $\lam \in \C$, the operator $K$ is conjugate-linear, and $j^2 = - 1$ gives $K^2 = - I$. 
Moreover, we have 
\begin{align*}
e^{t K} q = (\cos t + (\sin t) j) q 
\end{align*}
for every $q \in \H$ and $t \in \R$. 
Since $|\cos t + (\sin t) j| = 1$ and the absolute value on $\H$ is multiplicative, $e^{t K}$ is an isometry. 
Thus, $K$ is a non-zero conjugate-linear skew-Hermitian operator on $\H$, and by Theorem~\ref{ThmMain}, $\H$ does not have the decomposition property in \eqref{EnThmMain1} of that theorem. 

An isometry for which the decomposition fails can be given explicitly. 
Taking $t = \frac{\pi}{4}$, we obtain the surjective real-linear isometry 
\begin{align*}
T = e^{\frac{\pi}{4} K} = \frac{1}{\sqrt{2}} (I + K), 
\end{align*}
which is left multiplication by the unimodular quaternion $\frac{1}{\sqrt{2}} (1 + j)$. 
Suppose that there exists a real-linear projection $P$ on $\H$ such that $P T$ is complex-linear and $(I - P) T$ is conjugate-linear. 
Then the uniqueness part of Lemma~\ref{LemDecomp} gives 
\begin{align*}
P T = \frac{1}{\sqrt{2}} I \quad \text{and} \quad 
(I - P) T = \frac{1}{\sqrt{2}} K. 
\end{align*}
The first identity implies that $P$ is surjective, and hence $P = I$. 
Then the second identity gives $K = 0$, which is a contradiction. 
\end{exa}

The operator $K$ in Example~\ref{ExaHilbert} is the prototype of an isometric quaternionic structure. 
Recall that an \textit{isometric quaternionic structure} on a complex Banach space $\X$ is a bounded conjugate-linear skew-Hermitian operator $K \colon \X \to \X$ satisfying $K^2 = - I$. 
This terminology can be understood in the same way as that of an isometric complex structure. 
Write $J = \Theta_\X$. 
Since $K$ is conjugate-linear, we have $J K = - K J$. 
Thus, writing $L = J K = \frac{1}{2}[J, K]$, we see that $L \in \sHerm{\X}$ and 
\begin{align*}
J^2 = K^2 = L^2 = J K L = - I. 
\end{align*}
These are precisely the relations satisfied by the imaginary quaternion units. 
We can define left quaternionic scalar multiplication on $\X$ by 
\begin{align*}
(a + b i + c j + d k) \cdot_K x 
= a x + b J x + c K x + d L x 
\end{align*}
for every $a, b, c, d \in \R$ and $x \in \X$. 
This extends the original complex scalar multiplication. 
Moreover, this quaternionic scalar multiplication is compatible with the norm. 
Indeed, if $r = \sqrt{b^2 + c^2 + d^2} > 0$, then the operator $A = (b^2 + c^2 + d^2)^{- \frac{1}{2}} (b J + c K + d L)$ is skew-Hermitian and satisfies $A^2 = - I$. 
Choose $\theta \in \R$ such that $\cos \theta = a / \sqrt{a^2 + r^2}$ and $\sin \theta = r / \sqrt{a^2 + r^2}$. 
Then Lemma~\ref{LemEulerFormula} gives $a I + b J + c K + d L = \sqrt{a^2 + r^2} e^{\theta A}$, and hence 
\begin{align*}
\|(a + b i + c j + d k) \cdot_K x\| 
= \sqrt{a^2 + b^2 + c^2 + d^2} \|x\|. 
\end{align*}
The same equality is immediate when $r = 0$. 
Thus, $\X$ becomes a left quaternionic Banach space under this scalar multiplication, and every unimodular quaternion acts as a surjective real-linear isometry. 
Conversely, if the complex scalar multiplication on $\X$ extends to a left quaternionic scalar multiplication compatible with the norm, then 
\begin{align*}
K x = j x \qquad (x \in \X) 
\end{align*}
defines an isometric quaternionic structure on $\X$. 

We now relate isometric quaternionic structures to conjugate-linear skew-Hermitian operators. 
The key observation is that the negative square of every conjugate-linear skew-Hermitian operator is Hermitian. 
Under the hypothesis $\Herm{\X} = \R I$ of Theorem~\ref{ThmDichotomy}, this forces its square to be a real scalar multiple of the identity. 

\begin{lem}\label{LemConjLinearSkewHermitian}
Let $\X$ be a non-zero complex Banach space. 
If $K \colon \X \to \X$ is a conjugate-linear skew-Hermitian operator, then $- K^2 \in \Herm{\X}$. 
\end{lem}

\begin{proof}
Let $K \in \sHerm{\X}$ be conjugate-linear. 
By Lemma~\ref{LemComplexStructure}, we have 
\begin{align*}
[\Theta_\X, K] 
= \Theta_\X K - K \Theta_\X 
= 2 \Theta_\X K. 
\end{align*}
Since $\Theta_\X, K \in \sHerm{\X}$, it follows from Lemma~\ref{LemSkewHermitian} that $\Theta_\X K = \frac{1}{2} [\Theta_\X, K] \in \sHerm{\X}$. 
Similarly, we have 
\begin{align*}
[K, \Theta_\X K] 
= K \Theta_\X K - \Theta_\X K^2 
= - 2 \Theta_\X K^2. 
\end{align*}
Since $K, \Theta_\X K \in \sHerm{\X}$, Lemma~\ref{LemSkewHermitian} again gives $- \Theta_\X K^2 = \frac{1}{2} [K, \Theta_\X K] \in \sHerm{\X}$. 
Thus, we obtain $e^{- i t K^2} = e^{- t \Theta_\X K^2} \in \IsomR{\X}$ for every $t \in \R$. 
Since $- K^2$ is complex-linear, we conclude that $- K^2 \in \Herm{\X}$, as desired. 
\end{proof}

We next prove Theorem~\ref{ThmDichotomy}. 
The main step is to show that, when $\Herm{\X} = \R I$, every non-zero conjugate-linear skew-Hermitian operator can be normalized to an isometric quaternionic structure. 
The conclusion will then follow from Corollary~\ref{CorMain}. 

\begin{proof}[{\bf Proof of Theorem~\ref{ThmDichotomy}}]
Let $\X$ be a non-zero complex Banach space with $\Herm{\X} = \R I$. 

\eqref{EnThmDichotomy1} $\Rightarrow$ \eqref{EnThmDichotomy2}. 
This is immediate by taking $\Y = \X$. 

\medskip
\eqref{EnThmDichotomy2} $\Rightarrow$ \eqref{EnThmDichotomy3}. 
We prove the contrapositive. 
Let $K$ be an isometric quaternionic structure on $\X$. 
By Lemma~\ref{LemEulerFormula}, we have $e^{t K} = (\cos t) I + (\sin t) K \in \IsomR{\X}$ for every $t \in \R$. 
Taking $t = \frac{\pi}{4}$, we obtain 
\begin{align*}
T = e^{\frac{\pi}{4} K} = \frac{1}{\sqrt{2}} (I + K) \in \IsomR{\X}. 
\end{align*}
By Lemma~\ref{LemDecomp}, the complex-linear and conjugate-linear parts of $T$ are $\frac{1}{\sqrt{2}} I$ and $\frac{1}{\sqrt{2}} K$, respectively. 
Since both parts are non-zero, $T$ is neither complex-linear nor conjugate-linear. 
Thus, we conclude that \eqref{EnThmDichotomy2} fails. 

\medskip
\eqref{EnThmDichotomy3} $\Rightarrow$ \eqref{EnThmDichotomy1}. 
Assume \eqref{EnThmDichotomy3}. 
We first show that there is no non-zero conjugate-linear skew-Hermitian operator on $\X$. 
Suppose, to the contrary, that $K$ is such an operator. 
By Lemma~\ref{LemConjLinearSkewHermitian} and the assumption $\Herm{\X} = \R I$, there exists $a \in \R$ such that $K^2 = - a I$. 
Since $K \ne 0$, Lemma~\ref{LemSkewHermitianSquare} implies that $a > 0$. 
Therefore, $a^{- \frac{1}{2}} K$ is an isometric quaternionic structure on $\X$, which contradicts \eqref{EnThmDichotomy3}. 

Moreover, the assumption $\Herm{\X} = \R I$ implies that the only Hermitian projections on $\X$ are $0$ and $I$. 
Therefore, \eqref{EnThmDichotomy1} follows from Corollary~\ref{CorMain}. 
\end{proof}

The following example shows that there exists a complex Banach space $\X$ with $\Herm{\X} = \R I$ that admits an isometric quaternionic structure. 
Thus, condition~\eqref{EnThmDichotomy3} in Theorem~\ref{ThmDichotomy} is not automatically satisfied. 

\begin{exa}\label{ExaQuaternionicNorm}
Let $Q_8 = \set{\pm 1, \pm i, \pm j, \pm k} \subset \H$, and let $\X = \H^2$ be equipped with the complex scalar multiplication $\lam (x, y) = (\lam x, \lam y)$ and the norm 
\begin{align*}
\|(x, y)\| = \max_{q \in Q_8} |x + y q| 
\end{align*}
for every $(x, y) \in \H^2$. 
This is indeed a norm, since $x + y = x - y = 0$ implies $x = y = 0$. 
For $a \in \H$, let $L_a \colon \X \to \X$ denote the left multiplication $L_a (x, y) = (a x, a y)$. 
If $|a| = 1$, then $|a x + a y q| = |x + y q|$ for every $q \in Q_8$, and hence $L_a$ is an isometry. 
In particular, $K = L_j$ is conjugate-linear and satisfies $K^2 = - I$. 
Moreover, since $K^n = L_{j^n}$ for every non-negative integer $n$, we have $e^{t K} = L_{e^{t j}} \in \IsomR{\X}$ for every $t \in \R$, where we have used the fact that $|e^{t j}| = 1$. 
Thus, $K$ is an isometric quaternionic structure on $\X$. 

We show that $\Herm{\X} = \R I$. 
Let $H \in \Herm{\X}$ and set $U_t = e^{i t H}$ for $t \in \R$. 
For each $q \in Q_8$, let $f_q(x, y) = |x + y q|^2$, and let 
\begin{align*}
E_q = \set{(x, y) \in \X \colon f_q(x, y) > f_r(x, y) \quad (\forall r \in Q_8 \setminus \set{q})}. 
\end{align*}
Then $E_q$ is open, and it is non-empty since $(1, \cc{q}) \in E_q$. 
Moreover, $\|(x, y)\|^2 = f_q(x, y)$ for every $(x, y) \in E_q$. 
Since $U_t \to I$ as $t \to 0$ and $Q_8$ is finite, there exists $\d > 0$ such that $\|U_t - I\| < 1$ and $E_q \cap U_t^{-1}(E_q) \ne \emptyset$ for every $q \in Q_8$ and $|t| < \d$. 

Fix $t \in \R$ with $|t| < \d$. 
For each $q \in Q_8$, we have 
\begin{align*}
f_q(U_t(x, y)) 
= \|U_t(x, y)\|^2 
= \|(x, y)\|^2 
= f_q(x, y) 
\end{align*}
on the non-empty open set $E_q \cap U_t^{-1}(E_q)$. 
Since $f_q \circ U_t$ and $f_q$ are real quadratic forms, they coincide on $\X$. 
For $(x, y) \in \X$, write $U_t(x, y) = (u, v)$. 
Using the identity $f_q(x, y) - f_{-q}(x, y) = 4 \Re[\cc{x} y q]$, we obtain 
\begin{align*}
\Re[\cc{u} v q] 
= \frac{1}{4} (f_q(U_t(x, y)) - f_{-q}(U_t(x, y)))
= \frac{1}{4} (f_q(x, y) - f_{-q}(x, y)) 
= \Re[\cc{x} y q] 
\end{align*}
for every $q \in Q_8$. 
Taking $q = 1, i, j, k$, we conclude that 
\begin{align}\label{EqExaQuaternionicNorm}
\cc{u} v = \cc{x} y. 
\end{align}
In particular, $U_t$ preserves the union of the two coordinate subspaces $\H \times \set{0}$ and $\set{0} \times \H$. 
We claim that each of them is invariant under $U_t$. 
Suppose that $U_t(x, 0) = (0, v)$ for some $x \in \H \setminus \set{0}$. 
Then 
\begin{align*}
\|U_t(x, 0) - (x, 0)\| 
= \|(-x, v)\| 
\ge \max \set{|-x + v|, |-x - v|} 
\ge |x| 
= \|(x, 0)\|, 
\end{align*}
where the second inequality follows from $2 |x| = |(-x + v) + (-x - v)| \le |-x + v| + |-x - v|$. 
This contradicts $\|U_t - I\| < 1$. 
Hence, $\H \times \set{0}$ is invariant under $U_t$, and the same argument applies to $\set{0} \times \H$. 

Consequently, there exist complex-linear maps $A_t, B_t \colon \H \to \H$ such that $U_t(x, y) = (A_t x, B_t y)$. 
By \eqref{EqExaQuaternionicNorm}, we have 
\begin{align*}
\cc{A_t x} \, B_t y = \cc{x} y 
\end{align*}
for every $x, y \in \H$. 
Set $a(t) = A_t 1$. 
Since $U_t$ is an isometry, we have $|a(t)| = 1$. 
Taking $x = 1$ and then $y = 1$ in the above identity, we obtain $B_t y = a(t) y$ and $A_t x = a(t) x$, respectively. 
Thus, $U_t = L_{a(t)}$. 
The complex-linearity of $U_t$ implies that $a(t) i = i a(t)$, and hence $a(t) \in \T$. 

Therefore, $e^{i t H} = a(t) I$ with $a(t) \in \T$ for every $|t| < \d$. 
Differentiating at $t = 0$, we obtain $i H = a'(0) I$. 
Since $a(0) = 1$ and $|a(t)| = 1$ for every $|t| < \d$, the derivative $a'(0)$ is purely imaginary, and hence $H \in \R I$. 
This proves that $\Herm{\X} = \R I$. 
\end{exa}

We now turn to the proof of Theorem~\ref{ThmDecomposition}. 
If an isometric conjugation $C$ on $\X$ commutes with a Hermitian projection $P$ on $\X$, then the operator $P + (I - P) C$ acts as the identity on $P \X$ and as $C$ on $(I - P) \X$. 
The following lemma shows that this commutation relation follows from the assumption that $P + (I - P) C$ is a surjective isometry. 

\begin{lem}\label{LemConjugationCommute}
Let $\X$ be a complex Banach space, let $P$ be a Hermitian projection on $\X$, and let $C$ be an isometric conjugation on $\X$. 
If $P + (I - P) C \in \IsomR{\X}$, then $C P = P C$. 
\end{lem}

\begin{proof}
Set $\Phi_P = P + (I - P) C$. 
Since $C^2 = I$, we have $\Phi_P C = (I - P) + P C$. 
Since $\Phi_P, C \in \IsomR{\X}$, we also have $\Phi_P C \in \IsomR{\X}$. 
Since $P \Phi_P = P$ and $(I - P) \Phi_P C = I - P$, we have 
\begin{align*}
P \Phi_P^{-1} = P \qquad \text{and} \qquad 
(I - P) (\Phi_P C)^{-1} = I - P. 
\end{align*}
Using $C \Theta_\X = - \Theta_\X C$, we obtain 
\begin{gather*}
\Phi_P \Theta_\X P \Phi_P^{-1} - \Theta_\X P 
= - \Theta_\X (I - P) C P, \\
(\Phi_P C) \Theta_\X (I - P) (\Phi_P C)^{-1} - \Theta_\X (I - P) 
= - \Theta_\X P C (I - P). 
\end{gather*}
Since $P$ and $I - P$ are Hermitian, both $\Theta_\X P$ and $\Theta_\X (I - P)$ are skew-Hermitian. 
It follows from Lemma~\ref{LemSkewHermitian} and the preceding identities that $\Theta_\X (I - P) C P$ and $\Theta_\X P C (I - P)$ are skew-Hermitian. 
Moreover, we have 
\begin{align*}
(\Theta_\X (I - P) C P)^2 = (\Theta_\X P C (I - P))^2 = 0. 
\end{align*}
Thus, Lemma~\ref{LemSkewHermitianSquare} yields $(I - P) C P = P C (I - P) = 0$. 
Consequently, we obtain $C P = P C P = P C$, as desired. 
\end{proof}

The key to proving the implication \eqref{EnThmDecomposition1} $\Rightarrow$ \eqref{EnThmDecomposition2} in Theorem~\ref{ThmDecomposition} is that the domain $\Y$ in \eqref{EnThmDecomposition1} is allowed to vary. 
Indeed, Lemma~\ref{LemRealizationComplexStructure} allows us to realize every Hermitian projection on $\X$ as the projection arising in the decomposition of some surjective real-linear isometry onto $\X$. 
For the converse, we combine Theorem~\ref{ThmMain} with Lemma~\ref{LemConjugationCommute} to construct a surjective complex-linear isometry by applying $C$ to the conjugate-linear part of $T$. 

\begin{proof}[{\bf Proof of Theorem~\ref{ThmDecomposition}}]
\eqref{EnThmDecomposition1} $\Rightarrow$ \eqref{EnThmDecomposition2}. 
Assume \eqref{EnThmDecomposition1}. 
Let $\Y$ be a complex Banach space and let $T \in \IsomR{\Y, \X}$. 
Then there exist a Hermitian projection $P$ on $\X$ and $U \in \IsomC{\Y, \X}$ such that 
\begin{align*}
T = P U + (I - P) C U. 
\end{align*}
Since $P T = P U$ is complex-linear and $(I - P) T = (I - P) C U$ is conjugate-linear, and since $\Y$ and $T$ were arbitrary, \eqref{EnThmMain1} of Theorem~\ref{ThmMain} holds. 
Hence there is no non-zero conjugate-linear skew-Hermitian operator on $\X$. 

Now let $P$ be an arbitrary Hermitian projection on $\X$. 
By Proposition~\ref{PropIsolatedComplexStructure}, the operator $J = \Theta_\X (2 P - I)$ belongs to $\J(\X_\R)$. 
By Lemma~\ref{LemRealizationComplexStructure}, there exist a complex Banach space $\Y$ and $T \in \IsomR{\Y, \X}$ such that 
\begin{align*}
J = T \Theta_\Y T^{-1}. 
\end{align*}
Since $P J = \Theta_\X P$ and $(I - P) J = - \Theta_\X (I - P)$, it follows that $P T$ is complex-linear and $(I - P) T$ is conjugate-linear. 
By \eqref{EnThmDecomposition1}, there exist a Hermitian projection $Q$ on $\X$ and $U \in \IsomC{\Y, \X}$ such that $T = Q U + (I - Q) C U$. 
Then $Q T = Q U$ is complex-linear and $(I - Q) T = (I - Q) C U$ is conjugate-linear. 
Thus, both $P$ and $Q$ separate the complex-linear and conjugate-linear parts of $T$. 
By the uniqueness of the projection in Theorem~\ref{ThmMain}, we obtain $P = Q$. 
Consequently, we obtain $P + (I - P) C = T U^{-1} \in \IsomR{\X}$. 
This proves \eqref{EnThmDecomposition2}. 

\medskip
\eqref{EnThmDecomposition2} $\Rightarrow$ \eqref{EnThmDecomposition1}. 
Conversely, assume \eqref{EnThmDecomposition2}. 
Let $\Y$ be a complex Banach space and let $T \in \IsomR{\Y, \X}$. 
By Theorem~\ref{ThmMain}, there exists a unique Hermitian projection $P$ on $\X$ such that $P T$ is complex-linear and $(I - P) T$ is conjugate-linear. 
Set 
\begin{align*}
\Phi_P = P + (I - P) C \qquad \text{and} \qquad U = \Phi_P T. 
\end{align*}
By \eqref{EnThmDecomposition2}, we have $\Phi_P \in \IsomR{\X}$, and hence $U \in \IsomR{\Y, \X}$. 
It follows from Lemma~\ref{LemConjugationCommute} that $C P = P C$. 
Consequently, we have $U = P T + C (I - P) T$. 
Since $PT$ is complex-linear and $(I - P) T$ is conjugate-linear, we see that $U$ is complex-linear. 
Thus, $U \in \IsomC{\Y, \X}$. 
Since $C^2 = I$ and $C P = P C$, we have $\Phi_P^2 = I$. 
Therefore, we obtain 
\begin{align*}
T = \Phi_P U = P U + (I - P) C U. 
\end{align*}
This proves \eqref{EnThmDecomposition1}. 

\medskip
It remains to verify the additional assertions. 
As observed above, \eqref{EnThmDecomposition2} and Lemma~\ref{LemConjugationCommute} imply that $C$ commutes with every Hermitian projection on $\X$. 

Suppose that $T = P U + (I - P) C U$ is a representation as in \eqref{EnThmDecomposition1}. 
Since $P T = P U$ is complex-linear and $(I - P) T = (I - P) C U$ is conjugate-linear, Theorem~\ref{ThmMain} shows that $P$ is uniquely determined by $T$. 
Moreover, since $\Phi_P^2 = I$, we have 
\begin{align*}
U = \Phi_P T = (P + (I - P) C) T. 
\end{align*}
Thus, $U$ is also uniquely determined by $T$. 
This completes the proof. 
\end{proof}

\begin{rem}\label{RemDecomposition}
Suppose that the equivalent conditions of Theorem~\ref{ThmDecomposition} hold. 
Let $T \in \IsomR{\X}$, and let $P$ be the Hermitian projection in the representation $T = P U + (I - P) C U$. 
Then there exists $V \in \IsomC{\X}$ such that 
\begin{align}\label{EqRemDecomposition}
T = P V + (I - P) V C. 
\end{align}
Indeed, $Q = T^{-1} P T$ is a Hermitian projection by Theorem~\ref{ThmMain}. 
As in the preceding proof, $\Phi_Q = Q + (I - Q) C$ is a surjective real-linear isometry and $\Phi_Q^2 = I$. 
Set $V = T \Phi_Q$. 
Since $T Q = P T$, we have 
\begin{align*}
V = P T + (I - P) T C. 
\end{align*}
Both summands are complex-linear, so $V \in \IsomC{\X}$. 
Now $P V = P T$ and $(I - P) V C = (I - P) T$, which proves \eqref{EqRemDecomposition}. 
\end{rem}


\section{Geometric Characterizations of the Decomposition Property}\label{SecGeometricCharacterization}

In this section, we study the decomposition property from two geometric perspectives. 
We first characterize those complex Banach spaces $\X$ for which every surjective real-linear isometry onto $\X$ admits the desired decomposition in terms of the operator norm topology on the real-linear isometry group. 
Under the equivalent conditions of Theorem~\ref{ThmDecomposition}, we also show that this group acts transitively by conjugation on $\J(\X_\R)$. 
We then consider an individual surjective real-linear isometry and characterize its decomposability in terms of the ranges of its complex-linear and conjugate-linear parts, orthogonality and the geometry of the closed unit ball. 

We begin by examining the relation between this decomposition property and the topological group structure of $\IsomR{\X}$. 
For simplicity, set $G_\R = \IsomR{\X}$ and $G_\C = \IsomC{\X}$, and let $G_0$ denote the connected component of $G_\R$ containing the identity operator $I$. 

\begin{prop}\label{PropLocalRigidity}
Let $\X$ be a non-zero complex Banach space. 
Then the following assertions are equivalent: 
\begin{enumerate}
\item\label{EnPropLocalRigidity1} 
There is no non-zero conjugate-linear skew-Hermitian operator on $\X$. 

\item\label{EnPropLocalRigidity2} 
Every $T \in G_\R$ with $\|T - I\| < 1$ is complex-linear. 

\item\label{EnPropLocalRigidity3} 
$G_\C$ is an open subgroup of $G_\R$. 

\item\label{EnPropLocalRigidity4} 
$G_0$ is contained in $G_\C$. 

\item\label{EnPropLocalRigidity5} 
$\T I$ is contained in the center of $G_0$. 
\end{enumerate}
\end{prop}

\begin{proof}
\eqref{EnPropLocalRigidity1} $\Rightarrow$ \eqref{EnPropLocalRigidity2}. 
Assume \eqref{EnPropLocalRigidity1}, and let $T \in G_\R$ satisfy $\|T - I\| < 1$. 
By Theorem~\ref{ThmMain}, there exists a Hermitian projection $P$ on $\X$ such that $P T$ is complex-linear and $(I - P) T$ is conjugate-linear. 
The uniqueness part of Lemma~\ref{LemDecomp} gives 
\begin{align*}
P T = \frac{1}{2} (T - \Theta_\X T \Theta_\X), 
\end{align*}
where $\Theta_\X$ stands for the canonical complex structure of $\X$. 
Consequently, we obtain 
\begin{align*}
\|P T - I\|
= \left\| \frac{1}{2} ((T - I) - \Theta_\X (T - I) \Theta_\X) \right\|
\le \|T - I\| < 1. 
\end{align*}
The Neumann series therefore shows that $P T$ is invertible. 
In particular, $\X = P T \X \subset P \X$, so $P = I$. 
Thus $T$ is complex-linear. 

\medskip
\eqref{EnPropLocalRigidity2} $\Rightarrow$ \eqref{EnPropLocalRigidity3}. 
Assume \eqref{EnPropLocalRigidity2}. 
Then the open neighborhood $O = \set{T \in G_\R \colon \|T - I\| < 1 }$ of $I$ is contained in $G_\C$. 
Since $G_\C$ is a subgroup of $G_\R$, we have 
\begin{align*}
G_\C = \bigcup_{U \in G_\C} U O. 
\end{align*}
Each $U O$ is open in $G_\R$, and hence $G_\C$ is open in $G_\R$. 

\medskip
\eqref{EnPropLocalRigidity3} $\Rightarrow$ \eqref{EnPropLocalRigidity4}. 
Assume \eqref{EnPropLocalRigidity3}. 
An open subgroup of a topological group is also closed. 
Since $G_0$ is connected and contains $I \in G_\C$, it follows that $G_0 \subset G_\C$. 

\medskip
\eqref{EnPropLocalRigidity4} $\Rightarrow$ \eqref{EnPropLocalRigidity5}. 
Assume \eqref{EnPropLocalRigidity4}. 
The group $\T I = \set{\lam I \colon \lam \in \T}$ is connected and contains $I$, and hence $\T I \subset G_0$. 
Moreover, every element of $G_0$ is complex-linear and thus commutes with every element of $\T I$. 
Thus $\T I$ is contained in the center of $G_0$. 

\medskip
\eqref{EnPropLocalRigidity5} $\Rightarrow$ \eqref{EnPropLocalRigidity1}. 
Assume \eqref{EnPropLocalRigidity5}, and let $K$ be a conjugate-linear skew-Hermitian operator on $\X$. 
The map $t \mapsto e^{t K}$ is an operator norm continuous path in $G_\R$ passing through $I$, and hence $e^{t K} \in G_0$ for every $t \in \R$. 
Since the canonical complex structure $\Theta_\X$ belongs to the center of $G_0$ by \eqref{EnPropLocalRigidity5}, we have 
\begin{align*}
e^{t K} \Theta_\X = \Theta_\X e^{t K} 
\end{align*}
for every $t \in \R$. 
Differentiating at $t = 0$ gives $K \Theta_\X = \Theta_\X K$, that is, $K$ is complex-linear by Lemma~\ref{LemComplexStructure}. 
On the other hand, the conjugate-linearity of $K$ now forces $K = 0$, which establishes \eqref{EnPropLocalRigidity1}. 
The proof is complete. 
\end{proof}

By Lemma~\ref{LemRealizationComplexStructure}, every isometric complex structure on $\X_\R$ can be obtained by transporting the canonical complex structure of some complex Banach space $\Y$ via a surjective real-linear isometry from $\Y$ onto $\X$. 
The following proposition shows that, under the equivalent conditions of Theorem~\ref{ThmDecomposition}, we can always take $\Y = \X$. 
For $S \in G_\R$, we denote by $[S]$ the left coset $S G_\C$ of $G_\C$ in $G_\R$.

\begin{prop}\label{PropTransitiveComplexStructure}
Let $\X$ be a non-zero complex Banach space, and let $C$ be an isometric conjugation on $\X$. 
Assume that the equivalent conditions of Theorem~\ref{ThmDecomposition} hold. 
Then the conjugation action of $G_\R$ on $\J(\X_\R)$ is transitive, that is, $\J(\X_\R) = \set{S \Theta_\X S^{-1} \colon S \in G_\R}$. 
Moreover, $\|J_1 - J_2\| = 2$ for any two distinct $J_1, J_2 \in \J(\X_\R)$. 
Consequently, the map 
\begin{align*}
G_\R / G_\C \to \J(\X_\R), \qquad [S] \mapsto S \Theta_\X S^{-1} 
\end{align*}
is a homeomorphism when $G_\R / G_\C$ is equipped with the quotient topology and $\J(\X_\R)$ with the operator norm topology. 
\end{prop}

\begin{proof}
Let $J \in \J(\X_\R)$.
By Proposition~\ref{PropIsolatedComplexStructure}, there exists a Hermitian projection $P$ on $\X$ such that $J = \Theta_\X (2 P - I)$. 
Set $\Phi_P = P + (I - P) C$. 
By Theorem~\ref{ThmDecomposition}, we have $\Phi_P \in G_\R$. 
Since $P$ is complex-linear and $C$ is conjugate-linear, we obtain 
\begin{align*}
\Phi_P \Theta_\X 
= \Theta_\X P - \Theta_\X (I - P) C 
= \Theta_\X (2 P - I) \Phi_P 
= J \Phi_P. 
\end{align*}
Thus, $J = \Phi_P \Theta_\X \Phi_P^{-1}$, which proves the transitivity of the action. 

Now let $J_1, J_2 \in \J(\X_\R)$ be distinct. 
By the transitivity just established, there exists $S \in G_\R$ such that $J_1 = S \Theta_\X S^{-1}$. 
Since $S^{-1} J_2 S \in \J(\X_\R)$ and $S^{-1} J_2 S \ne \Theta_\X$, it follows from \eqref{EnPropIsolatedComplexStructure4} of Proposition~\ref{PropIsolatedComplexStructure} that 
\begin{align*}
\|J_1 - J_2\| 
= \|\Theta_\X - S^{-1} J_2 S\| 
= 2. 
\end{align*}

Finally, by Lemma~\ref{LemComplexStructure}, the stabilizer of $\Theta_\X$ under the action $(S, J) \mapsto S J S^{-1}$ of $G_\R$ on $\J(\X_\R)$ is precisely $G_\C$. 
Since the action is transitive, the orbit--stabilizer theorem yields a bijection 
\begin{align*}
G_\R / G_\C \to \J(\X_\R), \qquad [S] \mapsto S \Theta_\X S^{-1}. 
\end{align*}
By Proposition~\ref{PropLocalRigidity}, $G_\C$ is an open subgroup of $G_\R$, so $G_\R / G_\C$ is discrete. 
Since $\J(\X_\R)$ is also discrete by the preceding argument, this bijection is a homeomorphism. 
\end{proof}

We now turn to the decomposition of an individual surjective real-linear isometry $T \colon \Y \to \X$. 
By Lemma~\ref{LemDecomp}, $T$ has a unique decomposition $T = T_+ + T_-$ into its complex-linear and conjugate-linear parts. 
The next proposition characterizes when these parts can be written as $T_+ = P T$ and $T_- = (I - P) T$ for a projection $P$ on $\X$. 
It relates this property to the ranges and kernels of $T_+$ and $T_-$. 

\begin{prop}\label{PropProjectionCharacterization}
Let $\X$ and $\Y$ be complex Banach spaces, let $T \in \IsomR{\Y, \X}$ and let $T_+$ and $T_-$ be its complex-linear and conjugate-linear parts, respectively. 
Then the following assertions are equivalent: 
\begin{enumerate}
\item\label{EnPropProjection1} 
There exists a real-linear projection $P$ on $\X$ such that $T_+ = P T$ and $T_- = (I - P) T$. 

\item\label{EnPropProjection2}
$T_+ \Y  \cap T_- \Y  = \{0\}$. 

\item\label{EnPropProjection3}
$\Y = \ker T_- \oplus \ker T_+$. 
\end{enumerate}
If these equivalent assertions hold, then $P$ is a Hermitian projection uniquely determined by $P = T_+ T^{-1}$. 
\end{prop}

\begin{proof}
\eqref{EnPropProjection1} $\Rightarrow$ \eqref{EnPropProjection2}. 
Let $P$ be a real-linear projection such that $T_+ = P T$ and $T_- = (I - P) T$. 
Since $T$ is surjective, we have $T_+ \Y = P \X$ and $T_- \Y = (I - P) \X$. 
Since $P$ is a projection, these subspaces have trivial intersection. 

\medskip
\eqref{EnPropProjection2} $\Rightarrow$ \eqref{EnPropProjection3}. 
Since $T = T_+ + T_-$ is surjective, \eqref{EnPropProjection2} gives $\X = T_+ \Y \oplus T_- \Y$. 
By uniqueness of the decomposition $T y = T_+ y + T_- y$, we have $T y \in T_+ \Y$ if and only if $T_- y = 0$, and similarly $T y \in T_- \Y$ if and only if $T_+ y = 0$. 
Thus, $T_+ \Y = T(\ker T_-)$ and $T_- \Y = T(\ker T_+)$. 
In particular, both ranges are closed, since $T$ is a homeomorphism. 
Applying $T^{-1}$ to the direct sum $\X = T_+ \Y \oplus T_- \Y$ gives $\Y = \ker T_- \oplus \ker T_+$. 

\medskip
\eqref{EnPropProjection3} $\Rightarrow$ \eqref{EnPropProjection1}. 
Set $Q = T^{-1} T_+$. 
Then $Q$ is a bounded real-linear operator on $\Y$. 
For every $y \in \Y$, the assumption gives a unique decomposition $y = u + v$, where $u \in \ker T_-$ and $v \in \ker T_+$. 
Since $T_+ y = T_+ u = T u$, we have $Q y = T^{-1} T u = u$. 
Thus, $Q$ is a projection with range $\ker T_-$ and kernel $\ker T_+$. 
Set $P = T Q T^{-1}$. 
Then $P$ is a bounded real-linear projection on $\X$, and $P T = T Q = T_+$. 
Consequently, $(I - P) T = T_-$, as required. 

\medskip
If these equivalent assertions hold, then $P$ is a Hermitian projection by Lemma~\ref{LemRealProjectionHermitian}. 
Moreover, it is uniquely determined by $P = T_+ T^{-1}$ since $P T = T_+$. 
\end{proof}

We next characterize the decomposition of $T$ in terms of orthogonality of the ranges $T_+ \Y$ and $T_- \Y$. 
We first recall five conditions on pairs of subspaces and the corresponding properties of projections. 

Let $\M$ and $\N$ be complex subspaces of $\X$. 
We use the following terminology: 
\begin{itemize}
\item 
$\M$ and $\N$ are \textit{bicircularly orthogonal} if $\|\lam u + \mu v\| = \|u + v\|$ for every $\lam, \mu \in \T$, $u \in \M$ and $v \in \N$; 

\item 
$\M$ and $\N$ are \textit{Roberts orthogonal} if $\|u + \lam v\| = \|u - \lam v\|$ for every $\lam \in \C$, $u \in \M$ and $v \in \N$; 

\item 
$\M$ and $\N$ are \textit{isosceles orthogonal} if $\|u + v\| = \|u - v\|$ for every $u \in \M$ and $v \in \N$; 

\item 
$\M$ and $\N$ are \textit{mutually Birkhoff--James orthogonal} if $\|u\| \le \|u + \lam v\|$ and $\|v\| \le \|v + \lam u\|$ for every $\lam \in \C$, $u \in \M$ and $v \in \N$; 

\item 
$\M$ is \textit{Birkhoff--James orthogonal} to $\N$ if $\|u\| \le \|u + \lam v\|$ for every $\lam \in \C$, $u \in \M$ and $v \in \N$. 
\end{itemize}
Note that, since $\N$ is a complex subspace of $\X$, Roberts orthogonality and isosceles orthogonality are equivalent for $\M$ and $\N$. 
On the other hand, Birkhoff--James orthogonality is not necessarily symmetric, even for complex subspaces. 
Thus, it is necessary to distinguish Birkhoff--James orthogonality from mutual Birkhoff--James orthogonality. 
These notions of orthogonality are related as follows: 
\begin{align*}
\text{bicircular} \ \Rightarrow \ 
\text{Roberts} \ \Leftrightarrow \ 
\text{isosceles} \ \Rightarrow \ 
\text{mutually Birkhoff--James} \ \Rightarrow \ 
\text{Birkhoff--James}. 
\end{align*} 

These notions of orthogonality are closely related to properties of projections. 
Let $P$ be a complex-linear projection on $\X$. 
We recall the following terminology: 
\begin{itemize}
\item 
$P$ is \textit{bicircular} if $\lam P + \mu (I - P)$ is an isometry for every $\lam, \mu \in \T$; 

\item 
$P$ is \textit{symmetric} if $2 P - I$ is an isometry; 

\item 
$P$ is \textit{bicontractive} if $\|P\| \le 1$ and $\|I - P\| \le 1$; 

\item 
$P$ is \textit{contractive} if $\|P\| \le 1$. 
\end{itemize}
Jamison \cite[Lemma~2.1]{Jam} showed that Hermitian projections coincide with bicircular projections. 
These properties of $P$ satisfy 
\begin{align*}
\text{Hermitian} \ \Longleftrightarrow \ 
\text{bicircular} \ \Longrightarrow \ 
\text{symmetric} \ \Longrightarrow \ 
\text{bicontractive} \ \Longrightarrow \ 
\text{contractive}. 
\end{align*}
The implication from symmetry to bicontractivity follows from the identities 
\begin{align*}
P = \frac{1}{2} (I + (2 P - I)) \quad \text{and} \quad I - P = \frac{1}{2} (I - (2 P - I)). 
\end{align*}

Put $\M = P \X$ and $\N = (I - P) \X$. 
Then $P$ is bicircular if and only if $\M$ and $\N$ are bicircularly orthogonal. 
Moreover, $P$ is symmetric if and only if $\M$ and $\N$ are Roberts orthogonal, or equivalently, isosceles orthogonal (see \cite[p.~110]{IliLiuWon}). 
Finally, $P$ is contractive if and only if $\M$ is Birkhoff--James orthogonal to $\N$. 
Indeed, this follows from $\|P(u + v)\| = \|u\|$ for $u \in \M$ and $v \in \N$ (see also \cite{Spa}). 
Applying the same observation to $I - P$, we see that $P$ is bicontractive if and only if $\M$ and $\N$ are mutually Birkhoff--James orthogonal. 
These correspondences are summarized in Table~\ref{TabOrthogonality}. 

\begin{table}[htbp]
\centering
\caption{Properties of $P$ and orthogonality of $P \X$ and $(I - P) \X$}\label{TabOrthogonality}
\begin{tabular}{lcl}
\hline
Property of $P$ & & Orthogonality of $P \X$ and $(I - P) \X$ \\
\hline
Hermitian / bicircular & $\Longleftrightarrow$ & Bicircularly orthogonal \\
Symmetric & $\Longleftrightarrow$ & Roberts orthogonal / isosceles orthogonal \\
Bicontractive & $\Longleftrightarrow$ & Mutually Birkhoff--James orthogonal \\
Contractive & $\Longleftrightarrow$ & Birkhoff--James orthogonal \\
\hline
\end{tabular}
\end{table}

For the ranges $T_+ \Y$ and $T_- \Y$ of the complex-linear and conjugate-linear parts of a surjective real-linear isometry $T$, all the preceding notions of orthogonality are equivalent. 
As the next proposition shows, each of them characterizes the existence of a projection $P$ on $\X$ such that $T_+ = P T$ and $T_- = (I - P) T$. 

\begin{prop}\label{PropProjectionOrthogonality}
Let $\X$ and $\Y$ be complex Banach spaces, let $T \in \IsomR{\Y, \X}$, and set $\M_T = T_+ \Y$ and $\N_T = T_- \Y$. 
Then the following assertions are equivalent: 
\begin{enumerate}
\item\label{EnPropProjectionOrthogonality1} 
There exists a real-linear projection $P$ on $\X$ such that $T_+ = P T$ and $T_- = (I - P) T$. 

\item\label{EnPropProjectionOrthogonality2} 
$\M_T$ and $\N_T$ are bicircularly orthogonal. 

\item\label{EnPropProjectionOrthogonality3} 
$\M_T$ and $\N_T$ are Roberts orthogonal. 

\item\label{EnPropProjectionOrthogonality4} 
$\M_T$ and $\N_T$ are isosceles orthogonal. 

\item\label{EnPropProjectionOrthogonality5} 
$\M_T$ and $\N_T$ are mutually Birkhoff--James orthogonal. 

\item\label{EnPropProjectionOrthogonality6} 
$\M_T$ is Birkhoff--James orthogonal to $\N_T$. 
\end{enumerate}
\end{prop}

\begin{proof}
Assume \eqref{EnPropProjectionOrthogonality1}. 
By Lemma~\ref{LemRealProjectionHermitian}, $P$ is a Hermitian projection, and hence is bicircular. 
Since $T$ is surjective, we have $\M_T = P \X$ and $\N_T = (I - P) \X$. 
The preceding observations therefore imply \eqref{EnPropProjectionOrthogonality2}--\eqref{EnPropProjectionOrthogonality6}. 

Conversely, suppose that one of \eqref{EnPropProjectionOrthogonality2}--\eqref{EnPropProjectionOrthogonality6} holds, and let $w \in \M_T \cap \N_T$. 
Each of \eqref{EnPropProjectionOrthogonality2}, \eqref{EnPropProjectionOrthogonality3} and \eqref{EnPropProjectionOrthogonality4} gives $\|2 w\| = \|w - w\| = 0$, whereas either \eqref{EnPropProjectionOrthogonality5} or \eqref{EnPropProjectionOrthogonality6} gives $\|w\| \le \|w - w\| = 0$. 
Thus, we obtain $\M_T \cap \N_T = \{0\}$. 
Proposition~\ref{PropProjectionCharacterization} now yields \eqref{EnPropProjectionOrthogonality1}. 
\end{proof}

The Birkhoff--James orthogonality in Proposition~\ref{PropProjectionOrthogonality} admits a geometric description in terms of distance and supporting hyperplanes. 
Recall that $B_\X$ and $S_\X$ are the closed unit ball and the unit sphere of $\X$, respectively. 
For $x \in \X$ and a non-empty subset $E$ of $\X$, put $\dist(x, E) = \inf_{v \in E} \|x - v\|$. 
Given $u \in S_\X$, a \textit{supporting real hyperplane} of $B_\X$ at $u$ is an affine hyperplane of the form $\set{x \in \X \colon \xi(x) = 1}$, where $\xi \in (\X_\R)^\ast$ satisfies $\|\xi\| = \xi(u) = 1$. 
The next proposition characterizes the decomposition of $T$ by the position of $u + \N_T$ relative to $B_\X$ as $u$ ranges over $\M_T \cap S_\X$.

\begin{prop}\label{PropProjectionSupportingHyperplane}
Let $\X$ and $\Y$ be complex Banach spaces, let $T \in \IsomR{\Y, \X}$, and let $\M_T = T_+ \Y$ and $\N_T = T_- \Y$. 
Then the following assertions are equivalent: 
\begin{enumerate}
\item\label{EnPropProjectionSupportingHyperplane1} 
There exists a real-linear projection $P$ on $\X$ such that $T_+ = P T$ and $T_- = (I - P) T$. 

\item\label{EnPropProjectionSupportingHyperplane2} 
$\|u\| = \dist(u, \N_T)$ for every $u \in \M_T$.

\item\label{EnPropProjectionSupportingHyperplane3} 
For every $u \in \M_T \cap S_\X$, the affine subspace $u + \N_T$ is disjoint from the open unit ball of $\X$. 

\item\label{EnPropProjectionSupportingHyperplane4} 
For every $u \in \M_T \cap S_\X$, there exists a supporting real hyperplane of $B_\X$ at $u$ containing $u + \N_T$. 
Equivalently, for each $u \in \M_T \cap S_\X$, there exists $\xi \in (\X_\R)^\ast$ such that $\|\xi\| = \xi(u) = 1$ and $\xi|_{\N_T} = 0$. 
\end{enumerate}
\end{prop}

\begin{proof}
\eqref{EnPropProjectionSupportingHyperplane1} $\Rightarrow$ \eqref{EnPropProjectionSupportingHyperplane2}. 
By Proposition~\ref{PropProjectionOrthogonality}, $\M_T$ is Birkhoff--James orthogonal to $\N_T$. 
Thus, $\|u\| \le \|u - v\|$ for every $u \in \M_T$ and $v \in \N_T$. 
Taking the infimum over $v \in \N_T$ gives $\|u\| \le \dist(u, \N_T)$. 
The reverse inequality follows by taking $v = 0$. 
This proves \eqref{EnPropProjectionSupportingHyperplane2}. 

\medskip
\eqref{EnPropProjectionSupportingHyperplane2} $\Rightarrow$ \eqref{EnPropProjectionSupportingHyperplane3}. 
Assume that \eqref{EnPropProjectionSupportingHyperplane2} holds, and let $u \in \M_T \cap S_\X$. 
For every $v \in \N_T$, we have $- v \in \N_T$, and hence $\|u + v\| \ge \dist(u, \N_T) = \|u\| = 1$ by \eqref{EnPropProjectionSupportingHyperplane2}. 
Thus $u + \N_T$ is disjoint from the open unit ball of $\X$, proving \eqref{EnPropProjectionSupportingHyperplane3}. 

\medskip
\eqref{EnPropProjectionSupportingHyperplane3} $\Rightarrow$ \eqref{EnPropProjectionSupportingHyperplane4}. 
Assume \eqref{EnPropProjectionSupportingHyperplane3}, and fix $u \in \M_T \cap S_\X$. 
Applying the Hahn--Banach separation theorem to the open unit ball and the affine subspace $u + \N_T$, we obtain a non-zero continuous real-linear functional $\eta$ such that 
\begin{align*}
\sup_{\|x\| < 1} \eta(x) \le \eta(u + v) 
\end{align*}
for every $v \in \N_T$. 
The supremum on the left is $\|\eta\|$. 
Taking $v = 0$ and using $\|u\| = 1$, we obtain $\|\eta\| \le \eta(u) \le \|\eta\| \|u\| = \|\eta\|$, and hence $\eta(u) = \|\eta\|$. 
For each $v \in \N_T$, replacing $v$ by $t v$ with $t \in \R$ gives $\eta(u) \le \eta(u + t v) = \eta(u) + t \eta(v)$ for every $t \in \R$, which implies that $\eta(v) = 0$. 
Thus, the functional $\xi = \|\eta\|^{-1} \eta$ satisfies $\|\xi\| = \xi(u) = 1$ and $\xi|_{\N_T} = 0$. 
Consequently, $\set{x \in \X \colon \xi(x) = 1}$ is a supporting real hyperplane of $B_\X$ at $u$ containing $u + \N_T$. 
This proves \eqref{EnPropProjectionSupportingHyperplane4}. 

\medskip
\eqref{EnPropProjectionSupportingHyperplane4} $\Rightarrow$ \eqref{EnPropProjectionSupportingHyperplane1}. 
Finally, assume \eqref{EnPropProjectionSupportingHyperplane4}. 
If $\M_T \cap \N_T$ contained a unit vector $u$, then we would have $0 = u + (-u) \in u + \N_T$, and hence $0$ would belong to a supporting real hyperplane of $B_\X$ at $u$. 
This is impossible. 
Thus, we obtain $\M_T \cap \N_T = \set{0}$. 
By Proposition~\ref{PropProjectionCharacterization}, we conclude that \eqref{EnPropProjectionSupportingHyperplane1} holds. 
\end{proof}

Proposition~\ref{PropProjectionSupportingHyperplane} characterizes the decomposition of $T$ in terms of the distance from each point of $\M_T$ to $\N_T$. 
We now consider the distance between the unit spheres of these two subspaces. 
When $\M_T$ and $\N_T$ are both non-zero, we denote the distance between their unit spheres by 
\begin{align*}
d_T = \inf \set{\|u - v\| \colon u \in \M_T \cap S_\X, v \in \N_T \cap S_\X}. 
\end{align*}
The following corollary shows that if the two unit spheres are disjoint, then they are at least one unit apart. 

\begin{cor}\label{CorProjectionDistanceGap}
Let $\X$ and $\Y$ be complex Banach spaces, let $T \in \IsomR{\Y, \X}$, and let $\M_T = T_+ \Y$ and $\N_T = T_- \Y$. 
Assume that both $\M_T$ and $\N_T$ are non-zero. 
Then $d_T \in \set{0} \cup [1, 2]$. 
Moreover, $d_T \ne 0$ if and only if there exists a Hermitian projection $P$ on $\X$ such that $T_+ = P T$ and $T_- = (I - P) T$. 
\end{cor}

\begin{proof}
If $\M_T \cap \N_T \ne \{0\}$, then the two unit spheres have a common point, so $d_T = 0$. 
If $\M_T \cap \N_T = \{0\}$, then Propositions~\ref{PropProjectionCharacterization} and~\ref{PropProjectionSupportingHyperplane} give $\dist(u, \N_T) = 1$ for every $u \in \M_T \cap S_\X$. 
Thus $1 \le \|u - v\| \le 2$ for every $u \in \M_T \cap S_\X$ and $v \in \N_T \cap S_\X$, and hence $1 \le d_T \le 2$. 
It follows that $d_T \in \set{0} \cup [1, 2]$ and that $d_T \ne 0$ if and only if $\M_T \cap \N_T = \{0\}$. 
By Proposition~\ref{PropProjectionCharacterization}, the latter condition is equivalent to the existence of a Hermitian projection $P$ on $\X$ satisfying $T_+ = P T$ and $T_- = (I - P) T$. 
\end{proof}

We next characterize the existence of a projection that separates $T_+$ and $T_-$ in terms of the geometry of the closed unit ball $B_\X$. 
For $u \in \M_T$ and $v \in \N_T$, put 
\begin{align*}
D(u, v) = \set{(z, w) \in \C^2 \colon z u + w v \in B_\X}. 
\end{align*}
When $u$ and $v$ are linearly independent, $D(u, v)$ describes the section of $B_\X$ by $\cspan{\set{u, v}}$ in the coordinates determined by $u$ and $v$. 
A set $D \subset \C^2$ is called a \textit{Reinhardt set} if $(\lam z, \mu w) \in D$ for every $(z, w) \in D$ and every $\lam, \mu \in \T$. 

We also consider the effect of rotating one component of a point $x = u + v$ on the unit sphere. 
The curve $t \mapsto e^{it} u + v$ passes through $x$ at $t = 0$ with velocity $i u$.
Recall that the supporting real hyperplanes of $B_\X$ at $x \in S_\X$ are precisely the sets $\set{y \in \X \colon \xi(y) = 1}$ with $\xi \in (\X_\R)^\ast$ and $\|\xi\| = \xi(x) = 1$. 
Thus, $i u$ is parallel to every supporting real hyperplane at $x$ if and only if $\xi(i u) = 0$ for every such $\xi$. 

\begin{prop}\label{PropProjectionBallGeometry}
Let $\X$ and $\Y$ be complex Banach spaces, let $T \in \IsomR{\Y, \X}$, and let $\M_T = T_+ \Y$ and $\N_T = T_- \Y$. 
Then the following assertions are equivalent: 

\begin{enumerate}
\item\label{EnPropProjectionBallGeometry1} 
There exists a real-linear projection $P$ on $\X$ such that $T_+ = P T$ and $T_- = (I - P) T$. 

\item\label{EnPropProjectionBallGeometry2} 
The set $D(u, v)$ is a Reinhardt set for every $u \in \M_T$ and $v \in \N_T$. 

\item\label{EnPropProjectionBallGeometry3} 
For every $u \in \M_T$ and $v \in \N_T$ with $u + v \in S_\X$, the vector $i u$ is parallel to every supporting real hyperplane of $B_\X$ at $u + v$. 
Equivalently, if $u \in \M_T$, $v \in \N_T$ and $u + v \in S_\X$, then $\xi(i u) = 0$ for every $\xi \in (\X_\R)^\ast$ satisfying $\|\xi\| = \xi(u + v) = 1$. 
\end{enumerate}
\end{prop}

\begin{proof}
\eqref{EnPropProjectionBallGeometry1} $\Rightarrow$ \eqref{EnPropProjectionBallGeometry2}. 
Assume that there exists a real-linear projection $P$ on $\X$ such that $T_+ = P T$ and $T_- = (I - P) T$. 
By Proposition~\ref{PropProjectionCharacterization}, $P$ is Hermitian, $\M_T = P \X$ and $\N_T = (I - P) \X$. 
Fix $u \in \M_T$ and $v \in \N_T$. 
Applying \eqref{EnPropProjectionOrthogonality2} of Proposition~\ref{PropProjectionOrthogonality} to $z u$ and $w v$, we obtain 
\begin{align*}
\|\lam z u + \mu w v\| = \|z u + w v\| 
\end{align*}
for every $z,w \in \C$ and $\lam, \mu \in \T$. 
Hence $D(u, v)$ is a Reinhardt set. 

\medskip
\eqref{EnPropProjectionBallGeometry2} $\Rightarrow$ \eqref{EnPropProjectionBallGeometry3}. 
Assume \eqref{EnPropProjectionBallGeometry2}. 
Let $u \in \M_T$ and $v \in \N_T$ satisfy $u + v \in S_\X$, and let $\xi \in (\X_\R)^\ast$ satisfy $\|\xi\| = \xi(u + v) = 1$. 
Since $(1, 1) \in D(u, v)$, \eqref{EnPropProjectionBallGeometry2} gives $(e^{it}, 1) \in D(u, v)$ for every $t \in \R$. 
Thus, $\xi(e^{i t} u + v) \le 1$ for every $t \in \R$, with equality at $t = 0$. 
Differentiating at this maximum gives $\xi(i u) = 0$, as required. 

\medskip
\eqref{EnPropProjectionBallGeometry3} $\Rightarrow$ \eqref{EnPropProjectionBallGeometry1}. 
Assume \eqref{EnPropProjectionBallGeometry3}. 
To prove that $\M_T \cap \N_T = \set{0}$, suppose that $\M_T \cap \N_T$ contains a unit vector $x$. 
Since both ranges are complex subspaces, we may take $u = - i x \in \M_T$ and $v = (1 + i) x \in \N_T$. 
Then $u + v = x$ and $i u = x$. 
By the Hahn--Banach theorem, there exists $\xi \in (\X_\R)^\ast$ such that $\|\xi\| = \xi(x) = 1$. 
Condition~\eqref{EnPropProjectionBallGeometry3} gives $\xi(i u) = 0$, whereas $i u = x$ gives $\xi(i u) = 1$. 
Thus, we obtain $\M_T \cap \N_T = \{0\}$, and Proposition~\ref{PropProjectionCharacterization} yields \eqref{EnPropProjectionBallGeometry1}. 
\end{proof}

The preceding results show that the existence of a projection separating the two parts of an individual isometry is already determined by the triviality of the intersection of their ranges. 
Once this algebraic condition holds, the two ranges automatically satisfy all the geometric conditions considered above. 
We next apply the characterization in Proposition~\ref{PropLocalRigidity} and Theorem~\ref{ThmMain} to recover representation theorems for two classes of Banach algebras.


\section{Applications to Function Algebras and Unital $C^\ast$-Algebras}\label{ApplicationsUniformAlgebras}

We now return to the representation theorems that motivated Question~\eqref{EnQuestion1}. 
In this section, we show how Theorem~\ref{ThmMain} gives alternative proofs of Miura's theorem for uniformly closed function algebras and the theorem of Hatori and Watanabe for unital $C^\ast$-algebras. 
In both cases, the essential step is to identify the Hermitian projection arising from Theorem~\ref{ThmMain} in terms of the structure of the underlying algebra.


\subsection{Uniformly Closed Function Algebras}

In this subsection, we give an alternative proof of Miura's theorem for surjective real-linear isometries between function algebras on locally compact Hausdorff spaces. 
The main step is to verify condition~\eqref{EnPropLocalRigidity2} of Proposition~\ref{PropLocalRigidity} by using the geometry of the extreme points of the real dual ball. 

Throughout this subsection, we assume that all locally compact Hausdorff spaces are non-empty. 
Let $X$ be such a space, and let $C_0(X)$ be the commutative $C^\ast$-algebra of all continuous functions on $X$ vanishing at infinity, with the supremum norm $\sn{f} = \sup_{x \in X} |f(x)|$. 
A complex subalgebra $\A$ of $C_0(X)$ is called a \textit{uniformly closed function algebra} if it is uniformly closed and \textit{strongly separates} the points of $X$ in the following sense. 
For all distinct $x, y \in X$, there exists $f \in \A$ such that $f(x) \ne f(y)$, and for each $z \in X$, there exists $g \in \A$ such that $g(z) \ne 0$. 
We equip $\A$ with the supremum norm. 

Let $\A$ be a uniformly closed function algebra on a locally compact Hausdorff space $X$. 
For each $x \in X$, let $\d_x \colon \A \to \C$ be the evaluation functional defined by $\d_x(f) = f(x)$ for every $f \in \A$. 
The Choquet boundary $\Ch(\A)$ of $\A$ is defined to be the set of all $x \in X$ for which $\d_x$ is an extreme point of the unit ball of the dual space of $\A$, that is, $\d_x \in \eb{\A}$. 
Miura's result is stated as follows. 

\begin{thm}[{\cite[Theorem~1.1]{Miu}}]\label{ThmIsomUCFA}
Let $X$ and $Y$ be locally compact Hausdorff spaces, and let $\A$ and $\mathcal{B}$ be uniformly closed function algebras on $X$ and $Y$, respectively. 
If $T \colon \A \to \mathcal{B}$ is a surjective real-linear isometry, then there exist a continuous function $u \colon \Ch(\mathcal{B}) \to \T$, a homeomorphism $\tau \colon \Ch(\mathcal{B}) \to \Ch(\A)$ and a clopen subset $\Omega$ of $\Ch(\mathcal{B})$ such that 
\begin{align}\label{EqThmIsomUCFA}
(T f)(y) 
= 
\begin{cases}
u(y) f(\tau(y)) & (y \in \Omega), \\
u(y) \cc{f(\tau(y))} & (y \in \Ch(\mathcal{B}) \setminus \Omega)
\end{cases}
\end{align}
for every $f \in \A$. 
\end{thm}

Before proving this theorem, we establish some preliminary results. 
We recall some facts concerning the Choquet boundaries of uniformly closed function algebras. 

\begin{prop}[{\cite[Propositions~2.2 and 2.3]{Miu}}]\label{PropChoquetStrongBoundary}
Let $X$ be a locally compact Hausdorff space, and let $\A$ be a uniformly closed function algebra on $X$. 
The Choquet boundary of $\A$ is a boundary in the sense that every $f \in \A$ attains its maximum modulus at some point in $\Ch(\A)$. 
Moreover, for every $x \in \Ch(\A)$, every open neighborhood $V$ of $x$ in $X$, and every $\e > 0$, there exists $g \in \A$ such that 
\begin{align*}
g(x) = \sn{g} = 1 \quad \text{and} \quad |g| < \e \text{ on } X \setminus V. 
\end{align*}
\end{prop}

It follows from the Arens--Kelley theorem that the set $\eb{\A}$ is contained in $\set{\lam \d_x \colon \lam \in \T, x \in X}$ (see \cite[Corollary~2.3.6]{FleJam1}). 
By the definition of the Choquet boundary, we see that 
\begin{align*}
\eb{\A} 
= \set{\lam \d_x \colon \lam \in \T, x \in \Ch(\A)}. 
\end{align*}

We now consider the corresponding description when $\A$ is regarded as a real Banach space. 
Let $(\A_\R)^\ast$ denote the dual space of $\A$ regarded as a real Banach space, and let $\ebR{\A}$ denote the set of extreme points of its closed unit ball. 
As is well known, the map $\mathcal{R} \colon \A^\ast \to (\A_\R)^\ast$ defined by $\mathcal{R}(\varphi) = \Re[\varphi]$ for $\varphi \in \A^\ast$ is a surjective real-linear isometry, and its inverse is given by 
\begin{align*}
\mathcal{R}^{-1}(\xi)(f) 
= \xi(f) - i \xi(i f) 
\end{align*}
for $\xi \in (\A_\R)^\ast$ and $f \in \A$ (see \cite[Proposition~5.17]{Rud}). 
Consequently, we obtain $\ebR{\A} = \mathcal{R}(\eb{\A})$. 
For simplicity, we write 
\begin{align*}
\xi_{\lam, x} 
= \mathcal{R}(\lam \d_x) 
= \Re[\lam \d_x]
\end{align*}
for $\lam \in \T$ and $x \in \Ch(\A)$. 
Then $\ebR{\A} = \mathcal{R}(\eb{\A})$ can be rewritten as 
\begin{align}\label{EqRealArensKelley}
\ebR{\A} 
= \set{\xi_{\lam, x} \colon \lam \in \T, x \in \Ch(\A)}. 
\end{align}
The next lemma shows that extreme points associated with distinct evaluation points are separated by a uniform positive distance. 

\begin{lem}\label{LemRealExtremeBoundary}
Let $\A$ be a uniformly closed function algebra on a locally compact Hausdorff space $X$. 
If $x, y \in \Ch(\A)$ and $x \ne y$, then $\|\xi_{\lam, x} - \xi_{\mu, y}\| \ge 1$ for every $\lam, \mu \in \T$. 
\end{lem}

\begin{proof}
Fix $\lam, \mu \in \T$, distinct $x, y \in \Ch(\A)$ and $\e > 0$. 
By Proposition~\ref{PropChoquetStrongBoundary}, we can find $g \in \A$ such that $g(x) = \sn{g} = 1$ and $|g(y)| < \e$. 
Then we have $(\xi_{\lam, x} - \xi_{\mu, y})(\cc{\lam} g) = 1 - \Re[\cc{\lam} \mu g(y)]$, and hence 
\begin{align*}
\|\xi_{\lam, x} - \xi_{\mu, y}\| 
\ge |1 - \Re[\cc{\lam} \mu g(y)]| 
\ge 1 - |g(y)| 
> 1 - \e. 
\end{align*}
Letting $\e \to 0$, we conclude that $\|\xi_{\lam, x} - \xi_{\mu, y}\| \ge 1$, as desired. 
\end{proof}

The preceding separation estimate allows us to determine the form of surjective real-linear isometries sufficiently close to the identity. 
In particular, we show that every such isometry is complex-linear. 

\begin{lem}\label{LemIsomUCFARigidity}
Let $\A$ be a uniformly closed function algebra on a locally compact Hausdorff space $X$. 
If $U \colon \A \to \A$ is a surjective real-linear isometry and $\|U - I\| < 1$, then there exists a continuous function $u \colon \Ch(\A) \to \T$ such that 
\begin{align*}
(U f)(x) = u(x) f(x) 
\end{align*}
for every $f \in \A$ and $x \in \Ch(\A)$. 
In particular, $U$ is complex-linear. 
\end{lem}

\begin{proof}
Let $U^\ast \colon (\A_\R)^\ast \to (\A_\R)^\ast$ be the usual adjoint operator $U^\ast \xi = \xi \circ U$. 
Since $U$ is a surjective real-linear isometry, so is $U^\ast$. 
Thus, it permutes the extreme points of the unit ball of $(\A_\R)^\ast$, that is, $U^\ast(\ebR{\A}) = \ebR{\A}$. 
If $\lam \in \T$ and $x \in \Ch(\A)$, then we have 
\begin{align*}
\|U^\ast(\xi_{\lam, x}) - \xi_{\lam, x}\| 
\le \|U - I\| 
< 1. 
\end{align*}
Lemma~\ref{LemRealExtremeBoundary} implies that there exists $\mu \in \T$ such that $U^\ast(\xi_{\lam, x}) = \xi_{\mu, x}$. 

Fix $x \in \Ch(\A)$. 
We can write $\xi_{\a, x} = U^\ast(\xi_{1, x})$ and $\xi_{\b, x} = U^\ast(\xi_{i, x})$ for some $\a, \b \in \T$. 
Since $U^\ast$ is an isometry, it follows that 
\begin{align*}
|\a + \b| 
& = \|\Re[\a \d_x] + \Re[\b \d_x]\| 
= \|\xi_{\a, x} + \xi_{\b, x}\| 
= \|U^\ast(\xi_{1, x} + \xi_{i, x})\| \\
& = \|\xi_{1, x} + \xi_{i, x}\| 
= \|\Re[\d_x] + \Re[i \d_x]\| 
= |1 + i| 
= \sqrt{2}. 
\end{align*}
Together with $|\a| = |\b| = 1$, this implies that either $\b = i \a$ or $\b = - i \a$. 
Moreover, for every $f \in \A$, we see that 
\begin{align*}
\Re[(U f)(x)] 
= (U^\ast \xi_{1, x})(f) 
= \xi_{\a, x}(f) 
= \Re[\a f(x)]
\end{align*}
and 
\begin{align*}
\Im[(U f)(x)] 
= - \Re[i (U f)(x)] 
= - (U^\ast \xi_{i, x})(f) 
= - \xi_{\b, x}(f) 
= - \Re[\b f(x)]. 
\end{align*}
Depending on whether $\b = i \a$ or $\b = - i \a$, we have $- \Re[\b f(x)] = \Im[\a f(x)]$ or $- \Re[\b f(x)] = - \Im[\a f(x)]$, respectively.
Thus, if $\b = i \a$, then $(U f)(x) = \a f(x)$ for every $f \in \A$, whereas if $\b = - i \a$, then $(U f)(x) = \cc{\a} \cc{f(x)}$ for every $f \in \A$. 
This proves the existence of a function $u \colon \Ch(\A) \to \T$ such that, for every $x \in \Ch(\A)$, either 
\begin{align*}
(U f)(x) = u(x) f(x) \qquad (\forall f \in \A) 
\end{align*}
or 
\begin{align*}
(U f)(x) = u(x) \cc{f(x)} \qquad (\forall f \in \A). 
\end{align*}

We claim that there is no point $x \in \Ch(\A)$ for which the latter identity holds. 
Suppose, to the contrary, that 
\begin{align*}
(U f)(x_0) = u(x_0) \cc{f(x_0)} \qquad (\forall f \in \A) 
\end{align*}
for some $x_0 \in \Ch(\A)$. 
Choose $g \in \A$ with $g(x_0) = \sn{g} = 1$ and $\lam \in \T$ with $\lam^2 = - u(x_0)$. 
Then $f = \lam g$ satisfies $\sn{f} = 1$ and $(U f)(x_0) = u(x_0) \cc{\lam} = - \lam = - f(x_0)$. 
Thus, we obtain 
\begin{align*}
2 
= |- 2 f(x_0)| 
= |(U f)(x_0) - f(x_0)| 
\le \|U - I\| 
< 1, 
\end{align*}
which is a contradiction. 
Therefore, $(U f)(x) = u(x) f(x)$ for every $f \in \A$ and $x \in \Ch(\A)$. 
It follows that $U(if) - iUf$ vanishes on $\Ch(\A)$ for every $f \in \A$, and hence $U(if) = iUf$ for every $f \in \A$. 
Consequently, $U$ is complex-linear. 

It remains to show the continuity of $u$. 
For each $x \in \Ch(\A)$, choose $g \in \A$ with $g(x) \ne 0$. 
In a neighborhood of $x$, the function $u$ is expressed as $u = (U g)/g$, which proves the continuity of $u$ at $x$. 
This completes the proof. 
\end{proof}

Together with Proposition~\ref{PropLocalRigidity}, the preceding lemma allows us to apply Theorem~\ref{ThmMain}. 
To describe the resulting decomposition on the Choquet boundary, we next identify the action of Hermitian projections. 
More generally, the local representation above yields a pointwise description of every Hermitian operator by differentiation. 

\begin{lem}\label{LemHermitianUCFA} 
Let $\A$ be a uniformly closed function algebra on a locally compact Hausdorff space $X$. 
For every Hermitian operator $H$ on $\A$, there exists a bounded continuous real-valued function $h$ on $\Ch(\A)$ such that  
\begin{align*}
(H f)(x) = h(x) f(x) 
\end{align*}
for every $f \in \A$ and $x \in \Ch(\A)$. 
In particular, for every Hermitian projection $P$ on $\A$, there exists a clopen subset $\Omega$ of $\Ch(\A)$ such that 
\begin{align*}
(P f)(x) = \chi_\Omega(x) f(x) 
\end{align*}
for every $f \in \A$ and $x \in \Ch(\A)$. 
\end{lem} 

\begin{proof}
For all sufficiently small real $t$, the operator $e^{i t H}$ is a surjective complex-linear isometry and satisfies $\|e^{i t H} - I\| < 1$. 
By Lemma~\ref{LemIsomUCFARigidity}, there is a function $u_t \colon \Ch(\A) \to \T$ such that 
\begin{align*}
(e^{i t H} f)(x) = u_t(x) f(x) 
\end{align*}
for every $f \in \A$ and $x \in \Ch(\A)$. 
Fix $x \in \Ch(\A)$ and choose $g \in \A$ with $g(x) = \sn{g} = 1$. 
Then $u_t(x) = (e^{i t H} g)(x)$, so differentiation at $t = 0$ yields 
\begin{align*}
i (H f)(x) = i (H g)(x) f(x). 
\end{align*}
Set $h(x) = (H g)(x)$. 
The preceding identity shows that this definition is independent of the choice of $g$ and gives $(H f)(x) = h(x) f(x)$ for every $x \in \Ch(\A)$. 
Since $|h(x)| = |(H g)(x)| \le \|H\| \sn{g} = \|H\|$, we see that $h$ is bounded. 
The continuity of $h$ follows by the same argument as in the preceding lemma, since locally $h = Hg/g$. 
Finally, we show that $h$ is real-valued. 
Since $u_t(x) = (e^{i t H} g)(x)$, we have $u_0(x) = 1$ and $\left.\frac{d}{dt}\right|_{t = 0} u_t(x) = i h(x)$. 
Differentiating $1 = |u_t(x)|^2$ at $t = 0$, we obtain 
\begin{align*}
0 
= \left.\frac{d}{dt}\right|_{t = 0} |u_t(x)|^2 
= \left.\frac{d}{dt}\right|_{t = 0} (u_t(x) \cc{u_t(x)}) 
= i h(x) + \cc{i h(x)} 
= 2 \Re[i h(x)] 
= - 2 \Im[h(x)], 
\end{align*}
which proves that $h$ is real-valued, as desired. 

If $H = P$ is a projection, then $P^2 = P$ implies $h(x)^2 = h(x)$ at every $x \in \Ch(\A)$. 
Thus, $h$ takes values in $\set{0, 1}$, and $\Omega = h^{-1}(\set{1})$ is clopen, which shows that $h = \chi_\Omega$. 
This establishes the lemma. 
\end{proof}

We now apply Theorem~\ref{ThmMain}, using the preceding lemmas to verify its hypothesis and describe the resulting Hermitian projection. 

\begin{proof}[{\bf Proof of Theorem~\ref{ThmIsomUCFA}}]
Let $T \colon \A \to \mathcal{B}$ be a surjective real-linear isometry. 
Every surjective real-linear isometry $U \colon \mathcal{B} \to \mathcal{B}$ with $\|U - I\| < 1$ is complex-linear by Lemma~\ref{LemIsomUCFARigidity}. 
It follows from Proposition~\ref{PropLocalRigidity} that there is no non-zero conjugate-linear skew-Hermitian operator on $\mathcal{B}$. 
Applying Theorem~\ref{ThmMain} with target space $\mathcal{B}$, we obtain a Hermitian projection $P$ on $\mathcal{B}$ such that $P T$ is complex-linear and $(I - P) T$ is conjugate-linear. 
By Lemma~\ref{LemHermitianUCFA}, there is a clopen subset $\Omega$ of $\Ch(\mathcal{B})$ such that 
\begin{align*}
(P g)(y) = \chi_\Omega(y) g(y) 
\end{align*} 
for every $g \in \mathcal{B}$ and $y \in \Ch(\mathcal{B})$. 
If $y \in \Omega$, then the above equality implies that $\d_y \circ T = \d_y \circ P T$, and hence $\d_y \circ T$ is complex-linear. 
Similarly, if $y \in \Ch(\mathcal{B}) \setminus \Omega$, then $\d_y \circ T$ is conjugate-linear. 

Let $T^\ast \colon (\mathcal{B}_\R)^\ast \to (\A_\R)^\ast$ be the adjoint operator. 
Since $T^\ast$ is a surjective real-linear isometry, it follows that $T^\ast(\ebR{\mathcal{B}}) = \ebR{\A}$. 
By \eqref{EqRealArensKelley}, for every $y \in \Ch(\mathcal{B})$, we can find $\lam \in \T$ and $x \in \Ch(\A)$ such that $T^\ast(\xi_{1, y}) = \xi_{\lam, x}$. 
Thus, we have 
\begin{align*}
\Re[(T f)(y)] 
= T^\ast(\xi_{1, y})(f) 
= \xi_{\lam, x}(f) 
= \Re[\lam f(x)] 
\end{align*}
for every $f \in \A$. 
Replacing $f$ with $- i f$, we obtain $\Re[(T(- i f))(y)] = \Im[\lam f(x)]$ for every $f \in \A$. 
If $y \in \Omega$, then the complex-linearity of $\d_y \circ T$ implies that $\Im[(T f)(y)] = \Im[\lam f(x)]$. 
If $y \in \Ch(\mathcal{B}) \setminus \Omega$, then we have $\Im[(T f)(y)] = - \Im[\lam f(x)]$ by the conjugate-linearity of $\d_y \circ T$. 
These equalities show that 
\begin{align*}
(T f)(y) = 
\begin{cases}
\lam f(x) & (y \in \Omega), \\ 
\cc{\lam f(x)} & (y \in \Ch(\mathcal{B}) \setminus \Omega) 
\end{cases}
\end{align*}
for every $f \in \A$. 
By Lemma~\ref{LemRealExtremeBoundary}, $x$ is uniquely determined by $y$. 
By Proposition~\ref{PropChoquetStrongBoundary}, the identity $\xi_{\lam, x} = \Re[\lam \d_x]$ also determines $\lam$ uniquely. 
We define 
\begin{align*}
u(y) 
= 
\begin{cases}
\lam & (y \in \Omega), \\
\cc{\lam} & (y \in \Ch(\mathcal{B}) \setminus \Omega) 
\end{cases}
\quad \text{and} \quad 
\tau(y) = x. 
\end{align*}
This establishes \eqref{EqThmIsomUCFA}. 

We next show that $\tau$ is bijective. 
Applying the same argument to $T^{-1}$, we obtain maps $v \colon \Ch(\A) \to \T$, $\sigma \colon \Ch(\A) \to \Ch(\mathcal{B})$ and a clopen subset $\Omega'$ of $\Ch(\A)$ such that 
\begin{align*}
(T^{-1} h)(x) 
= 
\begin{cases}
v(x) h(\sigma(x)) & (x \in \Omega'), \\
v(x) \cc{h(\sigma(x))} & (x \in \Ch(\A) \setminus \Omega')
\end{cases}
\end{align*}
for every $h \in \mathcal{B}$. 
If there were a point $x_0 \in \Ch(\A)$ such that $\tau(\sigma(x_0)) \ne x_0$, then we could find a function $g \in \A$ such that $g(x_0) = 1$ and $|g(\tau(\sigma(x_0)))| < 1$, and hence 
\begin{align*}
1 
= |g(x_0)| 
= |(T^{-1} T g)(x_0)| 
= |(T g)(\sigma(x_0))| 
= |g(\tau(\sigma(x_0)))| 
< 1, 
\end{align*}
which is a contradiction. 
Thus, we conclude that $\tau(\sigma(x)) = x$ for every $x \in \Ch(\A)$. 
Similarly, we obtain $\sigma(\tau(y)) = y$ for every $y \in \Ch(\mathcal{B})$. 
Therefore, $\tau$ and $\sigma$ are inverse to each other, and hence $\tau$ is bijective. 

The continuity of $u \colon \Ch(\mathcal{B}) \to \T$ and the fact that $\tau \colon \Ch(\mathcal{B}) \to \Ch(\A)$ is a homeomorphism follow exactly as in \cite[p.~787]{Miu}. 
This completes the proof of the theorem.  
\end{proof}


\subsection{Unital $C^\ast$-Algebras}

In this subsection, we apply Theorem~\ref{ThmMain} to surjective real-linear isometries between unital $C^\ast$-algebras. 
Kadison's theorem \cite[Theorem~7]{Kad} states that every surjective complex-linear isometry between unital $C^\ast$-algebras is a surjective complex-linear Jordan $\ast$-isomorphism followed by left multiplication by a unitary element. 
For surjective real-linear isometries, Hatori and Watanabe \cite[Proposition~2.1]{HatWat} obtained a corresponding representation involving a central projection and the involution. 
We give another proof of this representation using Theorem~\ref{ThmMain} and Kadison's theorem. 

The first step is to verify that a unital $C^\ast$-algebra admits no non-zero conjugate-linear skew-Hermitian operator. 

\begin{lem}\label{LemCstSkewHermitian}
Let $\A$ be a non-zero unital $C^\ast$-algebra. 
Then there is no non-zero conjugate-linear skew-Hermitian operator on $\A$. 
In particular, every bounded real-linear skew-Hermitian operator on $\A$ is complex-linear. 
\end{lem}

\begin{proof}
Let $K \colon \A \to \A$ be a conjugate-linear skew-Hermitian operator, and let $u \in \A$ be unitary. 
Since $\|e^{t K} u\| = \|u\| = 1$, we have 
\begin{align*}
(e^{t K} u)^\ast (e^{t K} u) \le \1 
\end{align*}
for every $t \in \R$. 
Define $F \colon \R \to \A$ by $F(t) = (e^{t K} u)^\ast (e^{t K} u)$. 
Then $F(t) \le F(0) = \1$ for every $t \in \R$. 
By the continuity of the involution, differentiation at $t = 0$ gives 
\begin{align*}
F'(0) = K(u)^\ast u + u^\ast K(u). 
\end{align*}
Since $(F(t) - F(0))/t \le 0$ for $t > 0$ and $(F(t) - F(0))/t \ge 0$ for $t < 0$, the norm-closedness of the positive cone implies that $F'(0) = 0$. 
Thus, we obtain 
\begin{align*}
u^\ast K(u) + K(u)^\ast u = 0. 
\end{align*}
The element $e^{\frac{i \pi}{4}} u$ is also unitary. 
Replacing $u$ with $e^{\frac{i \pi}{4}} u$ and using the conjugate-linearity of $K$, we obtain $- i u^\ast K(u) + i K(u)^\ast u = 0$, that is, 
\begin{align*}
- u^\ast K(u) + K(u)^\ast u = 0. 
\end{align*}
Thus, we conclude that $u^\ast K(u) = 0$, and hence $K(u) = 0$. 
Since the unitaries linearly span $\A$ (see \cite[Remark~2.2.2]{Mur}), it follows that $K = 0$, as desired. 
The last assertion follows from Lemma~\ref{LemDecomp}. 
\end{proof}

For a unital $C^\ast$-algebra $\A$ and $h \in \A$, let $L_h \colon \A \to \A$ and $R_h \colon \A \to \A$ denote the operators of left and right multiplication by $h$, respectively. 
If $h$ is self-adjoint, then $L_h$ and $R_h$ are Hermitian, since 
\begin{align*}
e^{i t L_h}(a) = e^{i t h} a 
\quad \text{and} \quad
e^{i t R_h}(a) = a e^{i t h} 
\end{align*}
for every $a \in \A$ and $t \in \R$. 
Using these operators, we show in the next lemma that the projection arising from Theorem~\ref{ThmMain} is multiplication by a central projection. 

\begin{lem}\label{LemCstCentralProjection}
Let $\A$ and $\mathcal{B}$ be non-zero unital $C^\ast$-algebras, and let $T \colon \A \to \mathcal{B}$ be a surjective real-linear isometry. 
Let $P$ be the Hermitian projection on $\mathcal{B}$ such that $P T$ is complex-linear and $(I - P) T$ is conjugate-linear. 
Then there exists a central projection $p \in \mathcal{B}$ such that 
\begin{align*}
P(b) = p b 
\end{align*}
for every $b \in \mathcal{B}$. 
\end{lem}

\begin{proof}
Set $J = T \Theta_\A T^{-1}$. 
By Proposition~\ref{PropProjectionCharacterization} and Lemma~\ref{LemDecomp}, we have 
\begin{align*}
P = T_+ T^{-1} = \frac{1}{2}(I - \Theta_{\mathcal{B}} J). 
\end{align*}
Let $S$ be a bounded skew-Hermitian operator on $\mathcal{B}$. 
By Lemmas~\ref{LemSkewHermitian} and~\ref{LemCstSkewHermitian}, both $S$ and $T^{-1} S T$ are complex-linear, and hence $S \Theta_{\mathcal{B}} = \Theta_{\mathcal{B}} S$ and $(T^{-1} S T) \Theta_\A = \Theta_\A(T^{-1} S T)$. 
Conjugating the second identity by $T$ gives $S J = J S$. 
Hence $S$ commutes with $\Theta_{\mathcal{B}}$ and $J$, and therefore with $P$. 

For every self-adjoint $h \in \mathcal{B}$, $i L_h$ and $i R_h$ are skew-Hermitian, and hence the preceding observation gives $P (i L_h) = (i L_h) P$ and $P (i R_h) = (i R_h) P$. 
By the complex-linearity of $P$, these identities imply $P L_h = L_h P$ and $P R_h = R_h P$. 
For an arbitrary $b \in \mathcal{B}$, write $b = h_1 + i h_2$, where $h_1, h_2 \in \mathcal{B}$ are self-adjoint. 
Since $L_b = L_{h_1} + i L_{h_2}$ and $R_b = R_{h_1} + i R_{h_2}$, the complex-linearity of $P$ shows that $P L_b = L_b P$ and $P R_b = R_b P$ for every $b \in \mathcal{B}$. 
Thus, setting $p = P(\1)$, we have 
\begin{align*}
p b = P(b) = b p 
\end{align*}
for every $b \in \mathcal{B}$. 

Since $P^2 = P$, we also have $p^2 = p$. 
Since the center of $\mathcal{B}$ is a commutative $C^\ast$-algebra, the Gelfand transform of $p$ takes values in $\{0, 1\}$, and hence $p$ is self-adjoint. 
Therefore, $p$ is a central projection in $\mathcal{B}$. 
\end{proof}

For a central projection $p$ in a unital $C^\ast$-algebra $\mathcal{B}$, we have
\begin{align}\label{EqLinftyCentralProjection}
\|b\| = \max \set{\|p b\|, \|(\1 - p) b\|} 
\end{align}
for every $b \in \mathcal{B}$. 
Indeed, setting $M = \max\{\|pb\|,\|(\1 - p)b\|\}$, we obtain 
\begin{align*}
b^\ast b
= (p b)^\ast(p b) + ((\1 - p)b)^\ast((\1 - p)b)
\le M^2 p + M^2 (\1 - p)
= M^2 \1,
\end{align*}
which implies that $\|b\| \le M$, while the reverse inequality follows from $\|p b\|, \|(\1 - p) b\| \le \|b\|$. 

We now combine Theorem~\ref{ThmMain} with Kadison's theorem to obtain the representation of Hatori and Watanabe \cite[Proposition~2.1]{HatWat}. 

\begin{thm}[{\cite[Proposition~2.1]{HatWat}}]\label{ThmIsomCst}
Let $\A$ and $\mathcal{B}$ be non-zero unital $C^\ast$-algebras, and let $T \colon \A \to \mathcal{B}$ be a surjective real-linear isometry. 
Then $u = T(\1)$ is unitary, and there exist a central projection $p \in \mathcal{B}$ and a surjective complex-linear Jordan $\ast$-isomorphism $\Phi \colon \A \to \mathcal{B}$ such that 
\begin{align}\label{EqThmIsomCst}
T(a) = u (p \Phi(a) + (\1 - p) \Phi(a)^\ast) 
\end{align}
for every $a \in \A$. 
Conversely, every map of this form is a surjective real-linear isometry. 
\end{thm}

\begin{proof}
By Lemma~\ref{LemCstSkewHermitian} and Theorem~\ref{ThmMain}, there exists a Hermitian projection $P$ on $\mathcal{B}$ such that $PT$ is complex-linear and $(I - P)T$ is conjugate-linear. 
Lemma~\ref{LemCstCentralProjection} gives a central projection $p \in \mathcal{B}$ such that $P = L_p$. 
Define 
\begin{align*}
C_p(b) = p b + (\1 - p) b^\ast 
\end{align*}
for every $b \in \mathcal{B}$. 
Since $p$ is a central projection, for every $b \in \mathcal{B}$, we have $C_p(b)^\ast = p b^\ast + (\1 - p) b$, and hence 
\begin{align*}
C_p^2(b) 
= p C_p(b) + (\1 - p) C_p(b)^\ast 
= pb + (\1 - p)b 
= b. 
\end{align*}
Moreover, it follows from \eqref{EqLinftyCentralProjection} that 
\begin{align*}
\|C_p(b)\| 
= \max \set{\|p C_p(b)\|, \|(\1 - p) C_p(b)^\ast\|} 
= \max\set{\|p b\|, \|(\1 - p) b\|} 
= \|b\|. 
\end{align*}
Thus, $C_p$ is a surjective real-linear isometry on $\mathcal{B}$ with $C_p^2 = I$. 
Finally, if $v \in \mathcal{B}$ is unitary, then 
\begin{align*}
C_p(v)^\ast C_p(v)
= p v^\ast v + (\1 - p) v v^\ast 
= \1, \quad \text{and} \quad 
C_p(v) C_p(v)^\ast
= p v v^\ast + (\1 - p) v^\ast v 
= \1, 
\end{align*}
which proves that $C_p$ preserves unitaries. 

Since 
\begin{align*}
(C_p T)(a) = (P T)(a) + ((I - P)T)(a)^\ast 
\end{align*}
for every $a \in \A$, the composition $C_pT$ is a surjective complex-linear isometry from $\A$ onto $\mathcal{B}$. 
By Kadison's theorem \cite[Theorem~7]{Kad}, $(C_p T)(\1)$ is unitary, and hence so is $u = T(\1)$. 
Now define $\Phi = C_p L_{u^\ast} T$. 
This is a surjective real-linear isometry satisfying $\Phi(\1) = \1$. 
Since $p$ is central, we have $P L_{u^\ast} = L_{u^\ast} P$, which implies that 
\begin{align*}
\Phi(a)
= u^\ast (P T)(a) + ((I - P)T)(a)^\ast u 
\end{align*}
for every $a \in \A$. 
Thus, $\Phi$ is complex-linear. 
Kadison's theorem \cite[Theorem~7]{Kad} therefore implies that $\Phi$ is a Jordan $\ast$-isomorphism. 
Since $C_p^2 = I$, the identity $\Phi = C_p L_{u^\ast} T$ yields the desired representation $T = L_u C_p \Phi$, which establishes \eqref{EqThmIsomCst}. 

Conversely, by Kadison's theorem \cite[Theorem~5]{Kad}, $\Phi$ is an isometry. 
Thus, every map of the stated form is the composition $L_u C_p \Phi$ of surjective real-linear isometries. 
This completes the proof. 
\end{proof}

\begin{rem}\label{RemProjectionCst}
Let $C$ denote the involution $C(b) = b^\ast$ on $\mathcal{B}$ in Theorem~\ref{ThmIsomCst}. 
The operator $C_p$ appearing in the proof of that theorem is precisely the partial conjugation $P + (I - P) C$, where $P = L_p$. 
Since $C_p^2 = I$, the surjective complex-linear isometry $U = C_p T$ satisfies $T = P U + (I - P) C U$, as in \eqref{EnThmDecomposition1} of Theorem~\ref{ThmDecomposition}. 
However, Theorem~\ref{ThmDecomposition} cannot in general be applied directly with this choice of $C$. 
Indeed, although $C$ is an isometric conjugation, the equivalent conditions of Theorem~\ref{ThmDecomposition} need not hold for the pair $(\mathcal{B}, C)$. 
Suppose that $\mathcal{B}$ contains a non-central projection $q$. 
Then $L_q$ is a Hermitian projection, and we have 
\begin{align*}
(C L_q)(b) = b^\ast q \quad \text{and} \quad
(L_q C)(b) = q b^\ast 
\end{align*}
for every $b \in \mathcal{B}$. 
Thus, $C L_q \ne L_q C$. 
For example, this occurs in $\mathcal{B} = M_2(\C)$ with $q = \operatorname{diag}(1, 0)$. 
By the last assertion of Theorem~\ref{ThmDecomposition}, condition~\eqref{EnThmDecomposition1} of that theorem fails whenever $\mathcal{B}$ contains a non-central projection. 
In other words, there exist a complex Banach space $\Y$ and a surjective real-linear isometry $S \colon \Y \to \mathcal{B}$ which admits no representation of the above form. 

This does not contradict Theorem~\ref{ThmIsomCst}. 
The point is that in Theorem~\ref{ThmDecomposition} the domain $\Y$ ranges over all complex Banach spaces, whereas in Theorem~\ref{ThmIsomCst} the domain $\A$ is itself a unital $C^\ast$-algebra. 
Under this additional assumption, Lemma~\ref{LemCstCentralProjection} shows that the particular Hermitian projection $P$ associated with $T$ by Theorem~\ref{ThmMain} is multiplication by a central projection. 
In particular, $P$ commutes with $C$ and is an $\ell^\infty$-projection. 
These two properties ensure that $P + (I - P) C$ is a surjective isometry. 

The case $\Y = \X = M_2(\C)$ also shows why the domain $\Y$ must be allowed to vary in Corollary~\ref{CorMain} and Theorem~\ref{ThmDecomposition}. 
Since $0$ and $\1$ are the only central projections in $M_2(\C)$, Theorem~\ref{ThmIsomCst} implies that every $T \in \IsomR{M_2(\C)}$ is either complex-linear or conjugate-linear. 
In particular, every such $T$ admits a representation as in \eqref{EnThmDecomposition1} of Theorem~\ref{ThmDecomposition} with $P = I$ or $P = 0$. 
Nevertheless, for $q = \operatorname{diag}(1, 0)$, the operator $L_q$ is a non-trivial Hermitian projection that does not commute with $C$. 
Hence, neither \eqref{EnCorMain2} of Corollary~\ref{CorMain} nor \eqref{EnThmDecomposition2} of Theorem~\ref{ThmDecomposition} holds for $M_2(\C)$. 
\end{rem}


\section{Decompositions via $\ell^p$-Projections}\label{SecProofMainCorollaries}

As Remark~\ref{RemProjectionCst} illustrates, an isometric conjugation $C$ on $\X$ need not commute with every Hermitian projection $P$ on $\X$. 
By Lemma~\ref{LemConjugationCommute}, the commutation relation $C P = P C$ is necessary for $P + (I - P) C$ to be a surjective isometry. 
In this section, we show that this condition is also sufficient when $P$ is an $\ell^p$-projection in the following sense. 

Let $1 \le p \le \infty$, and let $\X$ be a complex Banach space. 
A bounded complex-linear operator $P \in \B{\X}$ is called an \textit{$\ell^p$-projection} on $\X$ if $P^2 = P$ and 
\begin{align*}
\|x\|^p & = \|P x\|^p + \|(I - P) x\|^p && (1 \le p < \infty), \\
\|x\| & = \max \set{\|P x\|, \|(I - P) x\|} && (p = \infty) 
\end{align*}
for every $x \in \X$. 
We denote the set of all $\ell^p$-projections on $\X$ by $\P_p(\X)$. 
This notion connects our decomposition problem with the theory of direct sum decompositions determined by the norm. 

This theory goes back to Cunningham's work on $L$-projections in 1960~\cite{Cun1} and $M$-projections in 1967~\cite{Cun2}, which correspond to $\ell^1$- and $\ell^\infty$-direct sum decompositions, respectively. 
Behrends~\cite{Beh1} and Behrends et al.~\cite{BehEtAl} subsequently developed the theory of $L^p$-structures. 
The Cunningham $p$-algebra $\Cun_p(\X)$, defined below as the closed complex-linear span of $\P_p(\X)$, agrees with the classical Cunningham algebra when $p = 1$. 
The centralizer $Z(\X)$, whose definition is also recalled below, has its origins in Cunningham's work~\cite{Cun2} as well, and its projections are precisely the $M$-projections on $\X$. 
Behrends~\cite{Beh} used the centralizer to study Banach--Stone type theorems for spaces of vector-valued continuous functions. 
For a detailed account of $\ell^p$-projections, Cunningham algebras and centralizers, we refer the reader to \cite{Beh, BehEtAl, HarWerWer}. 

We first prove a version of Theorem~\ref{ThmDecomposition} for complex Banach spaces on which every Hermitian projection is an $\ell^p$-projection (Theorem~\ref{ThmLpDecomposition}). 
We then use Cunningham $p$-algebras and centralizers to give sufficient conditions for this assumption to hold (Corollary~\ref{CorLpDecomposition}). 

We begin by recalling that, whenever $p \ne 2$, every $\ell^p$-projection commutes with all skew-Hermitian operators, and in particular with all Hermitian operators. 
The assertion for skew-Hermitian operators is a consequence of a result of Pay\'{a}-Albert \cite[Lemma~5]{Pay} (see also \cite[Lemma~1.10]{KimLeeMarMer}) applied to the underlying real Banach space of a complex Banach space. 
The assertion for Hermitian operators is due to Partington \cite[Theorem~2]{Par}. 

\begin{lem}\label{LemSkHermCommute}
Let $1 \le p \le \infty$ with $p \ne 2$, let $\X$ be a complex Banach space, and let $P \in \P_p(\X)$.
If $S \in \sHerm{\X}$, then $S P = P S$.
In particular, if $H \in \Herm{\X}$, then $H P = P H$.
\end{lem}

\begin{proof}
The first assertion is the result of Pay\'{a}-Albert cited above.
If $H \in \Herm{\X}$, then $i H \in \sHerm{\X}$, and hence $i H P = P (i H) = i P H$, since $P$ is complex-linear.
Therefore, $H P = P H$.
\end{proof}

We next show that every $\ell^p$-projection is a Hermitian operator. 
Combining this fact with Lemma~\ref{LemSkHermCommute}, we obtain the well-known result that any two $\ell^p$-projections commute whenever $1 \le p \le \infty$ and $p \ne 2$ (see \cite[Theorem~4.2]{Beh1} and compare \cite[Theorem~1.3]{BehEtAl}). 

\begin{lem}\label{LemLpProjCommute}
Let $1 \le p \le \infty$ with $p \ne 2$, and let $\X$ be a complex Banach space. 
Then every $\ell^p$-projection is a Hermitian operator on $\X$. 
In particular, $\ell^p$-projections on $\X$ commute, that is, $P Q = Q P$ for every $P, Q \in \P_p(\X)$. 
\end{lem}

\begin{proof}
Let $P \in \P_p(\X)$. 
Since $P^2 = P$, we have 
\begin{align*}
e^{i t P} 
= I + \sum_{k = 1}^\infty \frac{(i t)^k}{k!} P 
= I + (e^{i t} - 1) P 
= (I - P) + e^{i t} P.  
\end{align*}
If $p < \infty$, then we have $\|e^{i t P} x\|^p = \|(I - P) x\|^p + \|e^{i t} P x\|^p = \|x\|^p$, and hence $e^{i t P} \in \IsomC{\X}$, that is, $P \in \Herm{\X}$. 
If $p = \infty$, then we also have $\|e^{i t P} x\| = \max \set{\|(I - P) x\|, \|e^{i t} P x\|} = \|x\|$, which proves $P \in \Herm{\X}$. 
Thus, $P$ is a Hermitian operator. 
The commutativity of $\P_p(\X)$ now follows from Lemma~\ref{LemSkHermCommute}. 
\end{proof}

The following theorem is the main result of this section. 

\begin{thm}\label{ThmLpDecomposition}
Let $1 \le p \le \infty$ with $p \ne 2$, and let $\X$ be a non-zero complex Banach space on which every Hermitian projection is an $\ell^p$-projection. 
Let $C$ be an isometric conjugation on $\X$. 
Then the following assertions are equivalent: 
\begin{enumerate}
\item\label{EnThmLpDecomposition1} 
For every complex Banach space $\Y$ and every $T \in \IsomR{\Y, \X}$, there exist $P \in \P_p(\X)$ and $U \in \IsomC{\Y, \X}$ such that $T = P U + (I - P) C U$. 

\item\label{EnThmLpDecomposition2} 
There is no non-zero conjugate-linear skew-Hermitian operator on $\X$, and $C P = P C$ for every $P \in \P_p(\X)$. 
\end{enumerate}
\end{thm}

\begin{proof}
By the assumption and Lemma~\ref{LemLpProjCommute}, $\P_p(\X)$ is precisely the set of all Hermitian projections on $\X$. 
Hence, by Theorem~\ref{ThmDecomposition}, it suffices to show that, for every $P \in \P_p(\X)$, the operator $\Phi_P = P + (I - P) C$ belongs to $\IsomR{\X}$ if and only if $C P = P C$. 
The ``only if'' part follows from Lemma~\ref{LemConjugationCommute}. 

Conversely, suppose that $C P = P C$. 
Then $(I - P) C = C (I - P)$ and $\Phi_P^2 = I$. 
In particular, $\Phi_P$ is surjective. 
For every $y \in \X$, we have 
\begin{align*}
\|\Phi_P y\|^p 
& = \|P y\|^p + \|(I - P) C y\|^p 
= \|P y\|^p + \|C (I - P) y\|^p \\
& = \|P y\|^p + \|(I - P) y\|^p 
= \|y\|^p 
\end{align*}
if $1 \le p < \infty$, and 
\begin{align*}
\|\Phi_P y\| 
& = \max\set{\|P y\|, \|(I - P) C y\|} 
= \max\set{\|P y\|, \|C (I - P) y\|} \\
& = \max\set{\|P y\|, \|(I - P) y\|} 
= \|y\| 
\end{align*}
if $p = \infty$. 
Thus, we obtain $\Phi_P \in \IsomR{\X}$. 
\end{proof}

We now turn to sufficient conditions for every Hermitian projection on $\X$ to be an $\ell^p$-projection. 
We record some elementary properties of $\ell^p$-projections that will be used below. 
Here, two projections $P$ and $Q$ are called \textit{orthogonal} if $P Q = Q P = 0$. 

\begin{lem}\label{LemLpProjRefinement}
Let $1 \le p \le \infty$ with $p \ne 2$, and let $\X$ be a non-zero complex Banach space. 
Then the following assertions hold. 
\begin{enumerate}[label=(\roman*),ref=\roman*]
\item\label{EnLemLpProjRefinement1} 
The product of finitely many $\ell^p$-projections on $\X$ is an $\ell^p$-projection. 

\item\label{EnLemLpProjRefinement2} 
The sum of finitely many pairwise orthogonal $\ell^p$-projections on $\X$ is an $\ell^p$-projection. 

\item\label{EnLemLpProjRefinement3} 
Let $Q_1, \dots, Q_n \in \P_p(\X)$.
Then there exist non-zero pairwise orthogonal $\ell^p$-projections $P_1, \dots, P_m$ with sum $I$ such that each $Q_k$ is a sum of some of the $P_j$, possibly the empty sum. 
\end{enumerate}
\end{lem}

\begin{proof}
\eqref{EnLemLpProjRefinement1} 
It suffices to show that $P Q \in \P_p(\X)$ for every $P, Q \in \P_p(\X)$. 
Since $P$ and $Q$ commute by Lemma~\ref{LemLpProjCommute}, $P Q$ is a projection. 
If $p < \infty$, then 
\begin{align*}
\|x\|^p
& = \|P x\|^p + \|(I - P) x\|^p 
= \|P Q x\|^p + \|P (I - Q) x\|^p + \|(I - P) x\|^p \\
& = \|P Q x\|^p + \|(I - P Q) x\|^p 
\end{align*}
for every $x \in \X$, where the last equality follows from $P (I - P Q) = P (I - Q)$ and $(I - P) (I - P Q) = I - P$. 
The case $p = \infty$ follows similarly by replacing sums of $p$-th powers by maxima. 

\eqref{EnLemLpProjRefinement2} 
If $Q_1, \dots, Q_n \in \P_p(\X)$ are pairwise orthogonal, then we have 
\begin{align*}
Q_1 + \cdots + Q_n
= I - \prod_{k = 1}^n (I - Q_k)
\in \P_p(\X)
\end{align*}
by \eqref{EnLemLpProjRefinement1}. 

\eqref{EnLemLpProjRefinement3} 
Let $Q_1, \dots, Q_n \in \P_p(\X)$. 
For each $1 \le k \le n$, set $Q_{k, 0} = I - Q_k$ and $Q_{k, 1} = Q_k$. 
By \eqref{EnLemLpProjRefinement1}, the projections 
\begin{align*}
P_\e = \prod_{k = 1}^n Q_{k, \e_k} 
\qquad (\e = (\e_1, \dots, \e_n) \in \set{0, 1}^n) 
\end{align*}
belong to $\P_p(\X)$. 
They are pairwise orthogonal and satisfy
\begin{align*}
\sum_{\e \in \set{0, 1}^n} P_\e = I, \qquad
Q_k = \sum_{\e_k = 1} P_\e
\end{align*}
for every $1 \le k \le n$. 
Discarding the zero projections yields the desired conclusion. 
\end{proof}

The \textit{Cunningham $p$-algebra} $\Cun_p(\X)$ of $\X$ is defined to be the closed complex-linear span of $\P_p(\X)$: 
\begin{align*}
\Cun_p(\X) = \ccspan{\P_p(\X)}. 
\end{align*}
Its involution is the unique continuous extension of the map $\cdot^\dagger \colon \cspan{\P_p(\X)} \to \cspan{\P_p(\X)}$ defined by 
\begin{align*}
\left(\sum_{j = 1}^{n}\lam_j P_j \right)^\dagger 
= \sum_{j = 1}^{n} \cc{\lam_j} P_j, 
\end{align*}
where $\lam_j \in \C$ and $P_j \in \P_p(\X)$. 
The following lemma shows that this involution is well-defined and that $\Cun_p(\X)$ is a unital commutative $C^\ast$-algebra (compare \cite[Proposition~1.16]{Beh} and \cite[Proposition~2.1]{BehEtAl}). 
For a $C^\ast$-algebra $\A$, we write $\A_\sa$ and $\A_+$ for its self-adjoint part and positive cone, respectively. 

\begin{lem}\label{LemCunninghamCst}
Let $1 \le p \le \infty$ with $p \ne 2$, and let $\X$ be a non-zero complex Banach space. 
Then its Cunningham $p$-algebra $\Cun_p(\X)$ is a unital commutative $C^\ast$-algebra. 
\end{lem}

\begin{proof}
By Lemma~\ref{LemLpProjCommute} and \eqref{EnLemLpProjRefinement1} of Lemma~\ref{LemLpProjRefinement}, the complex-linear span $\A = \cspan{\P_p(\X)}$ is a unital commutative subalgebra of $\B{\X}$. 

Let $A \in \A$. 
By \eqref{EnLemLpProjRefinement3} of Lemma~\ref{LemLpProjRefinement}, we can write 
\begin{align*}
A = \sum_{j = 1}^m \lam_j P_j, 
\end{align*}
where $\lam_j \in \C$ and $P_1, \dots, P_m \in \P_p(\X)$ are non-zero pairwise orthogonal projections satisfying $P_1 + \cdots + P_m = I$. 
We first show that
\begin{align*}
\left\|A \right\|
= \max_{1 \le j \le m} |\lam_j|. 
\end{align*}
If $p < \infty$, then we have 
\begin{align*}
\|A x\|^p 
= \left\|\sum_{j = 1}^m \lam_j P_j x \right\|^p
= \sum_{j = 1}^m |\lam_j|^p \|P_j x\|^p
\le \left(\max_{1 \le j \le m} |\lam_j| \right)^p \|x\|^p
\end{align*}
for every $x \in \X$.
If $p = \infty$, then 
\begin{align*}
\|A x\| 
= \left\|\sum_{j = 1}^m \lam_j P_j x \right\|
= \max_{1 \le j \le m} (|\lam_j| \|P_j x\|) 
\le \left(\max_{1 \le j \le m} |\lam_j| \right) \|x\|. 
\end{align*}
For the reverse inequality, choose a unit vector $x_j \in P_j \X$ for each $1 \le j \le m$. 
Then $A x_j = \lam_j x_j$, and hence $\|A\| \ge |\lam_j|$ for every $1 \le j \le m$. 

Define
\begin{align*}
A^\dagger = \sum_{j = 1}^m \cc{\lam_j} P_j. 
\end{align*}
This definition is independent of the chosen representation. 
Indeed, by \eqref{EnLemLpProjRefinement3} of Lemma~\ref{LemLpProjRefinement}, any two such representations admit a common refinement. 
On each member of this refinement, the two coefficients of $A$ agree, and thus so do their complex conjugates. 

Computing with common refinements shows that
$A \mapsto A^\dagger$ is a conjugate-linear involution satisfying $(A B)^\dagger = B^\dagger A^\dagger$ for every $A, B \in \A$. 
Since 
\begin{align*}
A^\dagger A = \sum_{j = 1}^m |\lam_j|^2 P_j, 
\end{align*}
we obtain $\|A^\dagger A\| = \max_{1 \le j \le m} |\lam_j|^2 = \|A\|^2$. 
In particular, we see that $\|A^\dagger\| = \|A\|$. 
The involution thus extends uniquely and continuously to the norm closure $\Cun_p(\X) = \cc{\A}$. 
By continuity of multiplication and the norm, this extension satisfies the $C^\ast$-identity. 
Therefore, $\Cun_p(\X)$ is a unital commutative $C^\ast$-algebra. 
\end{proof}

Recall that a \textit{projection} on $\X$ is a bounded real-linear operator $P$ satisfying $P^2 = P$. 
On the other hand, an element $p$ of a $C^\ast$-algebra is called a \textit{projection} if it is both idempotent and self-adjoint, that is, if $p^2 = p = p^\ast$. 
This difference in terminology causes no ambiguity when dealing with the Cunningham $p$-algebras $\Cun_p(\X)$ or the centralizer $Z(\X)$ considered later. 
Indeed, since these are commutative $C^\ast$-algebras by Lemmas~\ref{LemCunninghamCst} and~\ref{LemCentralizerCst}, every idempotent element is automatically self-adjoint by Gelfand theory. 

We next establish a simple observation which applies to both Cunningham $p$-algebras and centralizers. 

\begin{lem}\label{LemCstHermitian}
Let $\X$ be a non-zero complex Banach space, and let $\A$ be a subalgebra of $\B{\X}$ that contains $I$ and is a $C^\ast$-algebra with respect to the operator norm and an involution $\dagger$. 
Then $\R I \subset \A_\sa \subset \Herm{\X}$. 
\end{lem}

\begin{proof}
The first inclusion is obvious. 
Let $H \in \A_\sa$. 
Since $(e^{i t H})^\dagger = e^{- i t H}$ for every $t \in \R$, the $C^\ast$-identity yields 
\begin{align*}
\|e^{i t H}\|^2 
= \|(e^{i t H})^\dagger e^{i t H}\| 
= \|I\| 
= 1. 
\end{align*}
Since the same holds for $- t$, we see that $e^{i t H} \in \IsomC{\X}$ for every $t \in \R$. 
Thus, we conclude that $H \in \Herm{\X}$. 
\end{proof}

Applying Lemma~\ref{LemCstHermitian} with $\A = \Cun_p(\X)$, we obtain 
\begin{align*}
\R I \subset \Cun_p(\X)_\sa \subset \Herm{\X} 
\end{align*}
for every $1 \le p \le \infty$ with $p \ne 2$. 

The following lemma shows that the projections in the Cunningham $p$-algebra $\Cun_p(\X)$ are precisely the $\ell^p$-projections on $\X$. 
The corresponding result for real Banach spaces was proved in \cite[Corollary~2.2]{BehEtAl}. 
For completeness, we provide a proof here. 

\begin{lem}\label{LemCunninghamProjection}
Let $1 \le p \le \infty$ with $p \ne 2$, and let $\X$ be a non-zero complex Banach space. 
An operator $P \colon \X \to \X$ is a projection in $\Cun_p(\X)$ if and only if $P \in \P_p(\X)$. 
\end{lem}

\begin{proof}
By the definition of the Cunningham $p$-algebra, every $\ell^p$-projection belongs to $\Cun_p(\X)$ and is self-adjoint. 

Conversely, let $P$ be a projection in $\Cun_p(\X)$. 
By the definition of $\Cun_p(\X)$ and \eqref{EnLemLpProjRefinement3} of Lemma~\ref{LemLpProjRefinement}, there exist non-zero pairwise orthogonal projections $P_1, \dots, P_n \in \P_p(\X)$ with $P_1 + \cdots + P_n = I$ and $\lam_1, \dots, \lam_n \in \C$ such that 
\begin{align*}
\left\|P - \sum_{j = 1}^n \lam_j P_j\right\| < \frac{1}{2}. 
\end{align*}
We set $A = \sum_{j = 1}^n \lam_j P_j$. 
Noting that $\Cun_p(\X)$ is commutative, we have 
\begin{align*}
(P - A) P P_j 
= P^2 P_j - A P_j P 
= P P_j - \lam_j P_j P 
= (1 - \lam_j) P P_j. 
\end{align*}
Similarly, we also have $(P - A) (I - P) P_j = - \lam_j (I - P) P_j$. 
If $|\lam_j| < \frac{1}{2}$, then $|1 - \lam_j| > \frac{1}{2}$, and hence 
\begin{align*}
\frac{1}{2} \|P P_j\| 
\le |1 - \lam_j| \|P P_j\| 
= \|(P - A) P P_j\| 
\le \|P - A\| \|P P_j\|. 
\end{align*}
Since $\|P - A\| < \frac{1}{2}$, we must have $P P_j = 0$. 
If $|\lam_j| \ge \frac{1}{2}$, then we similarly have $\frac{1}{2} \|(I - P) P_j\| \le \|P - A\| \|(I - P) P_j\|$, which forces $P P_j = P_j$. 
It thus follows that
\begin{align*}
P 
= \sum_{j = 1}^n P P_j 
= \sum_{\{j : P P_j = P_j\}} P_j. 
\end{align*}
Thus, we obtain $P \in \P_p(\X)$ by \eqref{EnLemLpProjRefinement2} of Lemma~\ref{LemLpProjRefinement}. 
\end{proof}

We also need the following positivity property of the negative square of a skew-Hermitian operator. 

\begin{lem}\label{LemSkewHermitianPositiveSquare}
Let $\X$ be a non-zero complex Banach space, and let $\A$ be a subalgebra of $\B{\X}$ that contains $I$ and is a $C^\ast$-algebra with respect to the operator norm and an involution. 
If $K \colon \X \to \X$ is a bounded skew-Hermitian operator such that $K^2 \in \A_\sa$, then $- K^2 \in \A_+$. 
\end{lem}

\begin{proof}
For every $t \in \R$, set 
\begin{align*}
A_t 
= \frac{1}{2} (e^{t K} + e^{- t K}) 
= \sum_{n = 0}^\infty \frac{t^{2 n}}{(2 n)!} (K^2)^n. 
\end{align*}
Since $K^2 \in \A_\sa$, the series converges in $\A$ and gives $A_t \in \A_\sa$. 
Moreover, since $K$ is skew-Hermitian, we have $\|A_t\| \le \frac{1}{2} (\|e^{t K}\| + \|e^{- t K}\|) = 1$. 
Thus, $A_t$ is a self-adjoint contraction in $\A$, and hence $I - A_t \in \A_+$. 
For $0 < |t| \le 1$, the series expansion gives 
\begin{align*}
\left\|\frac{2}{t^2} (I - A_t) + K^2\right\| 
\le 2 \sum_{n = 2}^\infty \frac{|t|^{2 n - 2} \|K\|^{2 n}}{(2 n)!} 
\le 2 t^2 \sum_{n = 2}^\infty \frac{\|K\|^{2 n}}{(2 n)!}. 
\end{align*}
Consequently, $\frac{2}{t^2} (I - A_t) \to - K^2$ in operator norm as $t \to 0$. 
Since each term on the left belongs to $\A_+$ and the positive cone of $\A$ is norm closed, we conclude that $- K^2 \in \A_+$. 
\end{proof}

We next turn to the centralizer. 
Recall that $\eb{\X}$ denotes the set of all extreme points of the closed unit ball of $\X^\ast$. 
An operator $M \in \B{\X}$ is called a \textit{multiplier} on $\X$ if there exists a function $a_M \colon \eb{\X} \to \C$, called the \textit{eigenvalue function} of $M$, such that 
\begin{align*}
\varphi \circ M = a_M(\varphi) \varphi 
\end{align*}
for every $\varphi \in \eb{\X}$. 
We denote the set of all multipliers on $\X$ by $\Mult{\X}$. 
The \textit{centralizer} $Z(\X)$ of $\X$ consists of all $M \in \Mult{\X}$ for which there exists $M^\dagger \in \Mult{\X}$ with $a_{M^\dagger} = \cc{a_M}$. 
The following lemma is a reformulation in modern terminology of a result stated by Cunningham \cite[\S 4, pp.~623--624]{Cun2} (see also \cite[Proposition~3.10(b)]{Beh} and \cite[Definition~I.3.7]{HarWerWer}). 

\begin{lem}\label{LemCentralizerCst}
Let $\X$ be a non-zero complex Banach space. 
The correspondence $M \mapsto a_M$ gives a unital isometric $\ast$-isomorphism from $Z(\X)$ onto a closed $\ast$-subalgebra of $\ell^\infty(\eb{\X})$. 
In particular, $Z(\X)$ is a unital commutative $C^\ast$-algebra with involution $M \mapsto M^\dagger$. 
\end{lem}

Note that $M \in Z(\X)$ is self-adjoint if and only if its eigenvalue function $a_M$ is real-valued. 
Applying Lemma~\ref{LemCstHermitian} with $\A = Z(\X)$, we obtain 
\begin{align*}
\R I \subset Z(\X)_\sa \subset \Herm{\X}
\end{align*}
(see also \cite[Lemma~I.3.8]{HarWerWer}). 

The centralizer $Z(\X)$ may be strictly larger than $\Cun_\infty(\X)$, but the two algebras have exactly the same projections. 
Indeed, the following result is the analogue of Lemma~\ref{LemCunninghamProjection} for the centralizer. 

\begin{lem}[{\cite[Proposition~3.15]{Beh}}]\label{LemCentralProjection}
Let $\X$ be a non-zero complex Banach space. 
An operator $P \colon \X \to \X$ is a projection in $Z(\X)$ if and only if $P \in \P_\infty(\X)$. 
\end{lem}

We now obtain the following consequence of Theorem~\ref{ThmLpDecomposition}. 

\begin{cor}\label{CorLpDecomposition}
Let $1 \le p \le \infty$ with $p \ne 2$, let $\X$ be a non-zero complex Banach space, and let $C$ be an isometric conjugation on $\X$. 
Let $\A = \Cun_p(\X)$, or let $p = \infty$ and $\A = Z(\X)$. 
Assume that $\Herm{\X} = \A_\sa$. 
Then $\P_p(\X)$ is precisely the set of all Hermitian projections on $\X$, and the following assertions are equivalent: 
\begin{enumerate}
\item\label{EnCorLpDecomposition1} 
For every complex Banach space $\Y$ and every $T \in \IsomR{\Y, \X}$, there exist $P \in \P_p(\X)$ and $U \in \IsomC{\Y, \X}$ such that $T = P U + (I - P) C U$. 

\item\label{EnCorLpDecomposition2} 
There is no non-zero conjugate-linear skew-Hermitian operator $K$ on $\X$ such that $- K^2 \in \A_+$, and $C P = P C$ for every $P \in \P_p(\X)$. 
\end{enumerate}
Moreover, if these equivalent conditions hold, then the operators $P$ and $U$ in \eqref{EnCorLpDecomposition1} are uniquely determined by $T$. 
\end{cor}

As the proof below shows, the condition $- K^2 \in \A_+$ is satisfied by every conjugate-linear skew-Hermitian operator $K$ on $\X$. 
We include it because it is convenient in applications (see the proof of Theorem~\ref{ThmIsomSpsigma}). 

\begin{proof}
Every Hermitian projection on $\X$ is a projection in $\A$, and hence belongs to $\P_p(\X)$ by Lemmas~\ref{LemCunninghamProjection} and~\ref{LemCentralProjection}. 
The converse inclusion follows from Lemma~\ref{LemLpProjCommute}. 
Thus, Theorem~\ref{ThmLpDecomposition} applies to $\X$ and $C$. 
The uniqueness of $P$ and $U$ follows from Theorem~\ref{ThmDecomposition}. 

It remains to show that every conjugate-linear skew-Hermitian operator $K$ on $\X$ satisfies $- K^2 \in \A_+$. 
By Lemma~\ref{LemConjLinearSkewHermitian}, we have $- K^2 \in \Herm{\X} = \A_\sa$. 
Thus, Lemma~\ref{LemSkewHermitianPositiveSquare} yields $- K^2 \in \A_+$. 
Hence, condition~\eqref{EnCorLpDecomposition2} is equivalent to condition~\eqref{EnThmLpDecomposition2} of Theorem~\ref{ThmLpDecomposition}, which completes the proof. 
\end{proof}


\section{Applications to Function Spaces on the Unit Interval}\label{SecApplicationsDiff}

In this section, we consider the following spaces of complex-valued functions on the unit interval $[0, 1]$: 
\begin{enumerate}[label=(\roman*),ref=\roman*]
\item 
$C^1[0, 1]$, the space of all continuously differentiable functions; 

\item 
$\Lip[0, 1]$, the space of all Lipschitz continuous functions; 

\item 
$\AC[0, 1]$, the space of all absolutely continuous functions. 
\end{enumerate}
We remark that if $f \in \Lip[0, 1]$, then $f$ is differentiable almost everywhere on $[0, 1]$, $f' \in L^\infty[0, 1]$ and $\|f'\|_\infty$ coincides with its Lipschitz constant 
\begin{align*}
\sup_{x \ne y} \frac{|f(x) - f(y)|}{|x - y|}. 
\end{align*}
Note also that if $f \in \AC[0, 1]$, then $f$ is differentiable almost everywhere on $[0, 1]$, $f' \in L^1[0, 1]$ and $\|f'\|_1$ coincides with its total variation 
\begin{align*}
\sup_{0 = x_0 < \cdots < x_n = 1} \sum_{k = 1}^n |f(x_k) - f(x_{k - 1})|. 
\end{align*}
Let $\X \in \set{C^1[0, 1], \Lip[0, 1], \AC[0, 1]}$, and set 
\begin{align*}
\rho_\X(f) = 
\begin{cases}
\|f'\|_\infty & (\X \in \set{C^1[0, 1], \Lip[0, 1]}), \\
\|f'\|_1 & (\X = \AC[0, 1]). 
\end{cases}
\end{align*}
Then $\rho_\X$ is a semi-norm on $\X$. 
We define norms on $\X$ by 
\begin{align*}
\|f\|_\Sigma & = \|f\|_\infty + \rho_\X(f), \\
\|f\|_\sigma & = |f(0)| + \rho_\X(f), \\
\|f\|_M & = \max\set{\|f\|_\infty, \rho_\X(f)}, \\
\|f\|_m & = \max\set{|f(0)|, \rho_\X(f)} 
\end{align*}
for $f \in \X$. 
All these norms are equivalent, and $\X$ is a Banach space with respect to each of them. 
Moreover, equipped with pointwise multiplication, $\X$ is a unital semi-simple commutative Banach algebra with respect to the norm $\|\cdot\|_\Sigma$. 
Although these four norms are equivalent, they give rise to different structures of Hermitian operators and surjective real-linear isometries. 
For the $\Sigma$- and $M$-norms, we shall see that every Hermitian operator is trivial and that every surjective real-linear isometry is either complex-linear or conjugate-linear. 
For the $\sigma$- and $m$-norms, the value of a function at $0$ and its derivative can be treated independently, giving rise to non-trivial Hermitian projections. 
Accordingly, we apply Theorem~\ref{ThmDichotomy} in the first case and Theorem~\ref{ThmDecomposition} in the second.


\subsection{$\Sigma$-Norm and $M$-Norm}

Throughout this subsection, let $\X$ be one of the spaces $C^1[0, 1]$, $\Lip[0, 1]$ and $\AC[0, 1]$, equipped with either $\|\cdot\|_\Sigma$ or $\|\cdot\|_M$. 
We give a unified proof of the representation of surjective real-linear isometries on these spaces by combining the known descriptions of surjective complex-linear isometries with Theorem~\ref{ThmDichotomy}. 

For the $\Sigma$-norm, Rao and Roy \cite[Theorems~2.5, 3.3 and 4.1]{RaoRoy} characterized the surjective complex-linear isometries on $\AC[0, 1]$, $\Lip[0, 1]$ and $C^1[0, 1]$, respectively. 
In each case, every such isometry is a weighted composition operator whose weight is a unimodular constant. 
For $C^1[0, 1]$ and $\Lip[0, 1]$, the composition map is either the identity map or the reflection $x \mapsto 1 - x$. 
For $\AC[0, 1]$, it is a homeomorphism of $[0, 1]$ such that both the map and its inverse are absolutely continuous. 
Although the absolute continuity of the inverse is not explicitly stated in \cite[Theorem~2.5]{RaoRoy}, it follows directly from the surjectivity of the isometry. 
Indeed, if $U f = \lam (f \circ \tau)$, then there exists $g \in \AC[0, 1]$ such that $(U g)(x) = \lam x$ for every $x \in [0, 1]$, whence $g \circ \tau = \id$. 
Since $\tau$ is surjective, we obtain $g = \tau^{-1}$. 
This condition is also necessary for the converse assertion in \cite[Theorem~2.5]{RaoRoy} to hold. 
For the $M$-norm, Jarosz and Pathak \cite[Examples~1 and 2]{JarPat} obtained weighted composition representations for surjective complex-linear isometries on $C^1[0, 1]$ and $\AC[0, 1]$. 
Matsumoto and Watanabe \cite[Corollary~6.4]{MatWat} showed that, for $C^1[0, 1]$, the weight is a unimodular constant and the composition map is either the identity map or the reflection. 
For $\AC[0, 1]$, Hosseini \cite[Corollary~4.4]{Hos} obtained the corresponding representation with a unimodular constant weight and an absolutely continuous homeomorphism having an absolutely continuous inverse. 
Hosseini's result also covers surjective real-linear isometries. 
For $\Lip[0, 1]$, Roy \cite[Theorem~1.7]{Roy} characterized the surjective complex-linear isometries. 
On the unit interval, they likewise have a unimodular constant weight and a composition map equal to either the identity map or the reflection. 
For convenience, we summarize the above results as a proposition. 

\begin{prop}\label{PropIsomDiffSigmaM}
Let $\X \in \set{C^1[0, 1], \Lip[0, 1], \AC[0, 1]}$, and let $\nu \in \set{\Sigma, M}$. 
If $U \colon \X \to \X$ is a surjective complex-linear isometry with respect to $\|\cdot\|_\nu$, then there exist a constant $\lam \in \T$ and a homeomorphism $\tau \colon [0, 1] \to [0, 1]$ such that  
\begin{align*}
(U f)(x) & = \lam f(\tau(x))
&& (f \in \X,\ x \in [0, 1]), 
\end{align*}
where $\tau$ satisfies the following conditions: 
\begin{enumerate}[label=(\roman*),ref=\roman*]
\item 
if $\X \in \set{C^1[0, 1], \Lip[0, 1]}$, then $\tau$ is either the identity map or the reflection $x \mapsto 1 - x$;

\item 
if $\X = \AC[0, 1]$, then $\tau,\tau^{-1} \in \AC[0, 1]$.
\end{enumerate}
Conversely, if $U$, $\lam$ and $\tau$ are given as above, then $U$ is a surjective complex-linear isometry on $\X$ with respect to the norm $\|\cdot\|_\nu$. 
\end{prop}

For comparison, surjective real-linear isometries on $C^1[0, 1]$ with the $\Sigma$-norm have already been characterized by Kawamura, Koshimizu and Miura \cite{KawKosMiu}, whose results cover a more general class of norms that includes $\|\cdot\|_\Sigma$. 
For $\Lip[0, 1]$, the corresponding classifications follow from Hatori and Oi \cite[Theorem~6]{HatOi} for the $\Sigma$-norm, and from Araujo and Dubarbie \cite[Theorem~3.1, Corollary~5.3 and Remark~5.4]{AraDub} for the $M$-norm. 
As noted above, Hosseini \cite[Corollary~4.4]{Hos} treated $\AC[0, 1]$ with the $M$-norm. 
For $C^1[0, 1]$ with the $M$-norm, Kawamura \cite[Theorem~1.1]{Kaw} obtained a representation for surjective real-linear isometries under the additional assumption that constant functions are mapped onto constant functions. 
For this reason, Kawamura's result is not included in Table~\ref{TabDiffSigmaM}. 

Concerning Hermitian operators, Berkson and Sourour \cite[Theorem~3.1]{BerSou} proved that each of the three spaces with the $\Sigma$-norm has only trivial Hermitian operators. 
For $\Lip[0, 1]$ with the $M$-norm, Botelho, Jamison, Jim\'{e}nez-Vargas and Villegas-Vallecillos \cite[Corollary~2.7]{BotJamJimVil} obtained the same conclusion. 

Table~\ref{TabDiffSigmaM} summarizes the references used here. 
The isometry columns concern surjective isometries without additional assumptions. 
The entries marked ``Established below'' indicate results proved in this subsection and do not assert that no earlier proof exists. 

\begin{table}[htbp]
\centering
\caption{References for the $\Sigma$-norm and the $M$-norm}\label{TabDiffSigmaM}
\begingroup
\small
\setlength{\tabcolsep}{3pt}
\renewcommand{\arraystretch}{1.35}
\begin{tabular}{@{}llp{0.23\textwidth}p{0.23\textwidth}p{0.23\textwidth}@{}}
\hline
Norm & Space
& $\C$-linear isometries
& $\R$-linear isometries
& Hermitian operators \\
\hline
$\Sigma$ & $C^1[0, 1]$
& \cite[Theorem~4.1]{RaoRoy}
& \cite[Main Theorem]{KawKosMiu}
& \cite[Theorem~3.1]{BerSou} \\

$\Sigma$ & $\Lip[0, 1]$
& \cite[Theorem~3.3]{RaoRoy}
& \cite[Theorem~6]{HatOi}
& \cite[Theorem~3.1]{BerSou} \\

$\Sigma$ & $\AC[0, 1]$
& \cite[Theorem~2.5]{RaoRoy}
& Established below
& \cite[Theorem~3.1]{BerSou} \\
\hline
$M$ & $C^1[0, 1]$
& \cite[Corollary~6.4]{MatWat}
& Established below
& Established below \\

$M$ & $\Lip[0, 1]$
& \cite[Theorem~1.7]{Roy}
& \raggedright \cite[Theorem~3.1, Corollary~5.3 and Remark~5.4]{AraDub}
& \cite[Corollary~2.7]{BotJamJimVil} \\

$M$ & $\AC[0, 1]$
& \cite[Corollary~4.4]{Hos}
& \cite[Corollary~4.4]{Hos}
& Established below \\
\hline
\end{tabular}
\endgroup
\end{table}

We first determine the Hermitian operators. 
The representation in Proposition~\ref{PropIsomDiffSigmaM} gives a common proof covering all the cases considered here. 

\begin{lem}\label{LemHermDiffSigmaM}
Let $\X \in \set{C^1[0, 1], \Lip[0, 1], \AC[0, 1]}$, and let $\nu \in \set{\Sigma, M}$. 
Then
\begin{align*}
\Herm{\X, \|\cdot\|_\nu} = \R I.
\end{align*}
\end{lem}

\begin{proof}
Let $A \in \Herm{\X, \|\cdot\|_\nu}$, and set $U_t = e^{i t A}$ for $t \in \R$. 
By Proposition~\ref{PropIsomDiffSigmaM}, there exist a constant $\lam_t \in \T$ and a homeomorphism $\tau_t \colon [0, 1] \to [0, 1]$ such that
\begin{align*}
(U_t f)(x) = \lam_t f(\tau_t(x)) 
\end{align*}
for every $f \in \X$ and $x \in [0, 1]$. 
In particular, $U_t \1 = \lam_t \1$. 
Since
\begin{align*}
i A \1 = \lim_{t \to 0} \frac{U_t \1 - \1}{t}
\end{align*}
and $\C \1$ is closed, there exists $a \in \C$ such that $A \1 = a \1$. 
It follows that $U_t \1 = e^{i t a} \1$, and hence $\lam_t = e^{i t a}$. 
Since $|\lam_t| = 1$ for every $t \in \R$, we have $a \in \R$. 

Set $D = A - a I$ and $V_t = e^{i t D}$. 
Since $V_t = e^{i t D} = e^{- i t a} e^{i t A} = \lam_t^{-1} U_t$, we have $(V_t f)(x) = f(\tau_t(x))$, and hence 
\begin{align*}
V_t(f g) = (V_t f)(V_t g)
\end{align*}
for every $f, g \in \X$ and $t \in \R$. 
Differentiating this identity at $t = 0$, we obtain
\begin{align*}
D(f g) = (D f)g + f(D g)
\qquad (f,g \in \X).
\end{align*}
The norms $\|\cdot\|_\Sigma$ and $\|\cdot\|_M$ are equivalent, and $(\X,\|\cdot\|_\Sigma)$ is a unital commutative semi-simple Banach algebra. 
Thus, $D$ is a continuous derivation on this Banach algebra. 
The Singer--Wermer theorem implies that $D = 0$ (see, for example, \cite[\S18, Theorem~16]{BonDun}). 
Consequently, $A = a I$ with $a \in \R$. 
The reverse inclusion is immediate.
\end{proof}

We now apply Theorem~\ref{ThmDichotomy}. 
The remaining point is to exclude isometric quaternionic structures. 
For this purpose, it suffices to examine the action of conjugate-linear isometries on the constant functions. 

\begin{thm}\label{ThmIsomDiffSigmaM}
Let $\X \in \set{C^1[0, 1], \Lip[0, 1], \AC[0, 1]}$, and let $\nu \in \set{\Sigma, M}$. 
If $T \colon \X \to \X$ is a surjective real-linear isometry with respect to $\|\cdot\|_\nu$, then there exist a constant $\lam \in \T$ and a homeomorphism $\tau \colon [0, 1] \to [0, 1]$ such that $T$ has one of the following forms: 
\begin{align}
(T f)(x) & = \lam f(\tau(x))
&& (f \in \X,\ x \in [0, 1]), \label{EqThmIsomDiffSigmaM1} \\
(T f)(x) & = \lam \cc{f(\tau(x))}
&& (f \in \X,\ x \in [0, 1]), \label{EqThmIsomDiffSigmaM2}
\end{align}
where $\tau$ satisfies the following conditions: 
\begin{enumerate}[label=(\roman*),ref=\roman*]
\item 
if $\X \in \set{C^1[0, 1], \Lip[0, 1]}$, then $\tau$ is either the identity map or the reflection $x \mapsto 1 - x$;

\item 
if $\X = \AC[0, 1]$, then $\tau,\tau^{-1} \in \AC[0, 1]$.
\end{enumerate}
Conversely, if $T$, $\lam$ and $\tau$ are given as above, then $T$ is a surjective real-linear isometry on $\X$ with respect to the norm $\|\cdot\|_\nu$. 
\end{thm}

\begin{proof}
We first describe the surjective complex-linear and conjugate-linear isometries separately and then show that these exhaust all surjective real-linear isometries. 
Let $T \in \IsomR{\X, \|\cdot\|_\nu}$. 
If $T$ is complex-linear, then Proposition~\ref{PropIsomDiffSigmaM} shows that $T$ has the form \eqref{EqThmIsomDiffSigmaM1}, with $\lam$ and $\tau$ satisfying the stated conditions. 
On the other hand, assume that $T$ is conjugate-linear. 
We define $C \colon \X \to \X$ by $(C f)(x) = \cc{f(x)}$. 
Then $C$ is an isometric conjugation with respect to either norm. 
Since $T C$ is a surjective complex-linear isometry, there exist $\lam$ and $\tau$ satisfying the stated conditions such that $(T C f)(x) = \lam f(\tau(x))$ for every $f \in \X$ and $x \in [0, 1]$. 
Replacing $f$ with $C f$, we obtain \eqref{EqThmIsomDiffSigmaM2}. 
Conversely, a map of the form \eqref{EqThmIsomDiffSigmaM1} is a surjective complex-linear isometry by the known classification. 
A map of the form \eqref{EqThmIsomDiffSigmaM2} is the composition of such an isometry with $C$, and is therefore a surjective conjugate-linear isometry. 

It remains to show that every surjective real-linear isometry on $(\X, \|\cdot\|_\nu)$ is either complex-linear or conjugate-linear. 
Since $\Herm{\X, \|\cdot\|_\nu} = \R I$ by Lemma~\ref{LemHermDiffSigmaM}, Theorem~\ref{ThmDichotomy} reduces this to showing that $(\X, \|\cdot\|_\nu)$ admits no isometric quaternionic structure. 
Suppose, to the contrary, that there exists an isometric quaternionic structure $K$ on $(\X, \|\cdot\|_\nu)$. 
By Lemma~\ref{LemEulerFormula}, $K$ is a surjective conjugate-linear isometry. 
The description obtained above therefore gives 
\begin{align*}
(K f)(x) = \lam \cc{f(\tau(x))} \qquad (f \in \X, \ x \in [0, 1]), 
\end{align*}
where $\lam \in \T$ and $\tau \colon [0, 1] \to [0, 1]$ is a homeomorphism. 
In particular, $K \1 = \lam \1$. 
Thus we obtain 
\begin{align*}
K^2 \1
= K(\lam \1)
= \cc{\lam} K \1
= \1, 
\end{align*}
which contradicts $K^2 = - I$. 
Therefore, we conclude that every surjective real-linear isometry on $(\X, \|\cdot\|_\nu)$ is either complex-linear or conjugate-linear. 
This completes the proof. 
\end{proof}


\subsection{$\sigma$-Norm and $m$-Norm}

Throughout this subsection, let $\X$ be one of the spaces $C^1[0, 1]$, $\Lip[0, 1]$ and $\AC[0, 1]$, equipped with either $\|\cdot\|_\sigma$ or $\|\cdot\|_m$. 
We set 
\begin{align*}
\Dif_\X =
\begin{cases}
C[0, 1] & (\X = C^1[0, 1]),\\
L^\infty[0, 1] & (\X = \Lip[0, 1]),\\
L^1[0, 1] & (\X = \AC[0, 1]),
\end{cases}
\end{align*}
where each space is equipped with its usual norm. 
For $\X = \Lip[0, 1]$ or $\AC[0, 1]$, pointwise assertions involving derivatives or elements of $L^\infty[0, 1]$ are understood to hold almost everywhere. 
As in the preceding subsection, we give a unified treatment of the structure of Hermitian operators and surjective real-linear isometries on these spaces. 

For the $\sigma$-norm, Koshimizu characterized the surjective complex-linear isometries on $C^1[0, 1]$ and $\Lip[0, 1]$ in \cite[Theorems~1.1 and 1.2]{Kos1}, respectively, and on $\AC[0, 1]$ in \cite[Theorem~1.1]{Kos2}. 
For the $m$-norm, the corresponding classifications were obtained by Koshimizu in \cite[Theorems~1.1 and 1.2]{Kos} for $C^1[0, 1]$ and $\Lip[0, 1]$, respectively, and in \cite[Theorem~1.1]{Kos2} for $\AC[0, 1]$. 
These results are summarized as follows. 

\begin{prop}\label{PropIsomDiffsigmam}
Let $\X \in \set{C^1[0, 1], \Lip[0, 1], \AC[0, 1]}$, and let $\nu \in \set{\sigma, m}$. 
If $U \colon \X \to \X$ is a surjective complex-linear isometry with respect to $\|\cdot\|_\nu$, then there exist a constant $\lam \in \T$ and a surjective complex-linear isometry $V \colon \Dif_\X \to \Dif_\X$ such that 
\begin{align*}
(U f)(x) 
= \lam f(0) + \int_0^x (V f')(t) \, dt 
\end{align*}
for every $f \in \X$ and $x \in [0, 1]$. 
Conversely, if $U$, $\lam$ and $V$ are given as above, then $U$ is a surjective complex-linear isometry on $\X$ with respect to the norm $\|\cdot\|_\nu$. 
\end{prop}

For surjective real-linear isometries on these spaces, the $\sigma$-norm has already been treated on $C^1[0, 1]$ by Kawamura, Koshimizu and Miura \cite{KawKosMiu}, and on $\Lip[0, 1]$ in \cite[Corollary~1.2]{HirMiu}. 
For $(\AC[0, 1], \|\cdot\|_\sigma)$, the map $f \mapsto (f(0), f')$ gives an isometric complex-linear identification
\begin{align*}
(\AC[0, 1], \|\cdot\|_\sigma)
\cong
L^1(\set{\ast} \sqcup [0, 1], \mu_\ast + m_{[0, 1]}), 
\end{align*}
where $m_{[0, 1]}$ is Lebesgue measure on $[0, 1]$ and $\mu_\ast$ is the unit point mass at $\ast$. 
We apply \cite[Theorem~8.3.10]{FleJam2} with $p = 1$ and with $\C$ regarded as a two-dimensional real Hilbert space. 
This real Hilbert space $\C$ is strictly convex and hence admits no non-trivial $\ell^1$-decomposition. 
The induced isomorphism of the measure algebra fixes its unique atom, represented by $\set{\ast}$, so the initial-value coordinate and the derivative coordinate are preserved separately. 

For the $m$-norm, use $f \mapsto (f(0), f')$ on $C^1[0, 1]$ and $f \mapsto (f(0), \Gamma(f'))$ on $\Lip[0, 1]$, where $\Gamma$ denotes the Gelfand transform of $L^\infty[0, 1]$. 
This gives the complex-linear isometric identifications 
\begin{align*}
(C^1[0, 1], \|\cdot\|_m)
&\cong
C(\set{\ast} \sqcup [0, 1]),\\
(\Lip[0, 1], \|\cdot\|_m)
&\cong
C(\set{\ast} \sqcup \mathfrak{M}), 
\end{align*}
where $\sqcup$ denotes the topological disjoint union and $\mathfrak{M}$ is the maximal ideal space of $L^\infty[0, 1]$. 
In both compact spaces, $\ast$ is the unique isolated point. 
Indeed, an isolated point of $\mathfrak{M}$ would give a minimal non-zero projection in $L^\infty[0, 1]$, contradicting the nonatomicity of Lebesgue measure. 
Thus, the homeomorphisms in \cite[Theorem~1.1]{Miu} or \cite[Theorem~1.1]{KosMiuTakTak} fix $\ast$, so the two coordinates are preserved separately. 

Table~\ref{TabDiffsigmam} summarizes the references and arguments used here. 
The isometry columns concern surjective isometries without additional assumptions. 
The entries marked ``Follows from known results'' are consequences of the results cited above through the corresponding isometric identifications. 
The entries marked ``Established below'' indicate results proved in this subsection. 

\begin{table}[htbp]
\centering
\caption{References for the $\sigma$-norm and the $m$-norm}\label{TabDiffsigmam}
\begingroup
\small
\setlength{\tabcolsep}{3pt}
\renewcommand{\arraystretch}{1.35}
\begin{tabular}{@{}llp{0.23\textwidth}p{0.27\textwidth}p{0.23\textwidth}@{}}
\hline
Norm & Space 
& $\C$-linear isometries 
& $\R$-linear isometries 
& Hermitian operators \\
\hline
$\sigma$ & $C^1[0, 1]$ 
& \cite[Theorem~1.1]{Kos1} 
& \cite[Main Theorem]{KawKosMiu} 
& Established below \\

$\sigma$ & $\Lip[0, 1]$ 
& \cite[Theorem~1.2]{Kos1} 
& \cite[Corollary~1.2]{HirMiu} 
& Established below \\

$\sigma$ & $\AC[0, 1]$ 
& \cite[Theorem~1.1]{Kos2} 
& Follows from known results 
& Established below \\
\hline
$m$ & $C^1[0, 1]$ 
& \cite[Theorem~1.1]{Kos} 
& Follows from known results 
& Established below \\

$m$ & $\Lip[0, 1]$
& \cite[Theorem~1.2]{Kos} 
& Follows from known results 
& Established below \\

$m$ & $\AC[0, 1]$
& \cite[Theorem~1.1]{Kos2}
& Established below 
& Established below \\
\hline
\end{tabular}
\endgroup
\end{table}

We first characterize the Hermitian operators and Hermitian projections for both norms. 
To this end, we recall the following well-known characterization of Hermitian operators on spaces of continuous functions. 
This is the scalar-valued case of a result of Fleming and Jamison \cite[Theorem~4]{FleJam0} and also follows readily from Lemma~\ref{LemHermitianUCFA}. 

\begin{prop}\label{PropFlemingJamison}
Let $K$ be a non-empty compact Hausdorff space. 
A bounded complex-linear operator $H \colon C(K) \to C(K)$ is Hermitian if and only if there exists a real-valued $h \in C(K)$ such that $H u = h u$ for every $u \in C(K)$. 
\end{prop}

\begin{proof}
Since $\Ch(C(K)) = K$, the necessity follows immediately from Lemma~\ref{LemHermitianUCFA}. 
Conversely, if $H u = h u$ for every $u \in C(K)$, where $h \in C(K)$ is real-valued, then 
\begin{align*}
e^{i t H} u = e^{i t h} u 
\end{align*}
for every $t \in \R$ and $u \in C(K)$. 
Since $|e^{i t h}| = \1$, it follows that $e^{i t H}$ is a surjective complex-linear isometry for every $t \in \R$. 
Hence $H$ is Hermitian. 
\end{proof}

To describe the Hermitian operators on $\Dif_\X$, we set
\begin{align*}
\A_\X =
\begin{cases}
C[0, 1] & (\X = C^1[0, 1]),\\
L^\infty[0, 1] & (\X \in \set{\Lip[0, 1], \AC[0, 1]}).
\end{cases}
\end{align*}

\begin{lem}\label{LemHermDifX}
Let $\X \in \set{C^1[0, 1], \Lip[0, 1], \AC[0, 1]}$. 
A bounded complex-linear operator $H$ on $\Dif_\X$ is Hermitian if and only if there exists a real-valued $h \in \A_\X$ such that 
\begin{align*}
H u = h u 
\end{align*}
for every $u \in \Dif_\X$. 
\end{lem}

\begin{proof}
Let $H \in \Herm{\Dif_\X}$. 
If $\X = C^1[0, 1]$, that is, $\Dif_\X = C[0, 1]$, the assertion follows immediately from Proposition~\ref{PropFlemingJamison}. 

If $\X = \Lip[0, 1]$, then $\Dif_\X = L^\infty[0, 1]$. 
In this case, $\hat{H} = \Gamma H \Gamma^{-1} \colon C(\mathfrak{M}) \to C(\mathfrak{M})$ is a Hermitian operator on $C(\mathfrak{M})$, where $\mathfrak{M}$ is the maximal ideal space of the unital commutative $C^\ast$-algebra $L^\infty[0, 1]$ and $\Gamma \colon L^\infty[0, 1] \to C(\mathfrak{M})$ is its Gelfand transform. 
By Proposition~\ref{PropFlemingJamison}, there exists a real-valued function $h_0 \in C(\mathfrak{M})$ such that $\hat{H} v = h_0 v$ for every $v \in C(\mathfrak{M})$. 
Since the Gelfand transform of a commutative $C^\ast$-algebra is a $\ast$-isomorphism, $h = \Gamma^{-1}(h_0) \in L^\infty[0, 1]$ is real-valued, and 
\begin{align*}
H u
= \Gamma^{-1} \hat{H} \Gamma u
= \Gamma^{-1} (h_0 \Gamma(u))
= h u
\end{align*}
for every $u \in L^\infty[0, 1]$. 
This proves the assertion in this case. 

Finally, suppose that $\X = \AC[0, 1]$, that is, $\Dif_\X = L^1[0, 1]$. 
We identify the dual space $L^1[0, 1]^\ast$ with $L^\infty[0, 1]$ through the standard pairing 
\begin{align*}
\ip{u, v}
= \int_0^1 u(s) v(s) \, ds \qquad (u \in L^1[0, 1], \, v \in L^\infty[0, 1]). 
\end{align*}
Since $H$ is Hermitian, we have $e^{i t H^\ast} = (e^{i t H})^\ast \in \IsomC{L^1[0, 1]^\ast} = \IsomC{L^\infty[0, 1]}$ for every $t \in \R$, and hence the adjoint operator $H^\ast \colon L^\infty[0, 1] \to L^\infty[0, 1]$ is also Hermitian. 
By the preceding case, there exists a real-valued function $h \in L^\infty[0, 1]$ such that $H^\ast v = h v$ for every $v \in L^\infty[0, 1]$. 
Consequently, we have
\begin{align*}
\ip{H u, v}
= \ip{u, H^\ast v}
= \int_0^1 u(s) h(s) v(s) \, ds
= \ip{h u, v} 
\end{align*}
for every $u \in L^1[0, 1]$ and $v \in L^\infty[0, 1]$. 
This proves $H u = h u$ in the remaining case.

Conversely, if $H u = h u$ for a real-valued $h \in \A_\X$, then $e^{i t H} u = e^{i t h} u$ for every $u \in \Dif_\X$ and every $t \in \R$.
Since $|e^{i t h}| = \1$, multiplication by $e^{i t h}$ is an isometry with inverse given by multiplication by $e^{- i t h}$.
Thus, $H$ is Hermitian.
This establishes the lemma. 
\end{proof}

The following proposition is a special case of a result of Berkson and Sourour \cite[Theorem~2.1]{BerSou}. 

\begin{prop}\label{PropBerksonSourour}
Let $1 \le p \le \infty$ with $p \ne 2$, and let $\X$ and $\Y$ be complex Banach spaces. 
A bounded complex-linear operator $H$ on $\X \oplus_p \Y$ is Hermitian if and only if there exist $H_1 \in \Herm{\X}$ and $H_2 \in \Herm{\Y}$ such that 
\begin{align*}
H(x, y) = (H_1 x, H_2 y) 
\end{align*}
for every $x \in \X$ and $y \in \Y$. 
\end{prop}

\begin{proof}
Assume first that $H$ is Hermitian. 
Let $P$ be the projection on $\X \oplus_p \Y$ defined by $P(x, y) = (x, 0)$. 
Since $P \in \P_p(\X \oplus_p \Y)$, Lemma~\ref{LemSkHermCommute} gives $P H = H P$. 
Thus, both $\X \oplus \{0\}$ and $\{0\} \oplus \Y$ are invariant under $H$, and hence there exist $H_1 \in \B{\X}$ and $H_2 \in \B{\Y}$ such that $H(x, y) = (H_1 x, H_2 y)$ for every $x \in \X$ and $y \in \Y$. 
That $H_1$ and $H_2$ are Hermitian follows immediately from the identity 
\begin{align*}
e^{i t H}(x, y) = (e^{i t H_1} x, e^{i t H_2} y) 
\end{align*}
for every $t \in \R$, $x \in \X$ and $y \in \Y$. 
The converse follows from the same identity. 
\end{proof}

Using this result, we can reduce the characterization of Hermitian operators on $\X$ to that of Hermitian operators on $\Dif_\X$. 
We define $W \colon \X \to \C \oplus \Dif_\X$ by 
\begin{align*}
W f = (f(0), f') 
\end{align*}
for every $f \in \X$. 
Then $W$ is a complex-linear bijection whose inverse is given by 
\begin{align*}
W^{-1}(c, u)(x) = c + \int_0^x u(t) dt 
\end{align*}
for every $c \in \C$, $u \in \Dif_\X$ and $x \in [0, 1]$. 
Moreover, this map gives isometric complex-linear identifications 
\begin{align*}
(\X, \|\cdot\|_\sigma)
\cong \C \oplus_1 \Dif_\X 
\quad \text{and} \quad 
(\X, \|\cdot\|_m) 
\cong \C \oplus_\infty \Dif_\X. 
\end{align*}

\begin{lem}\label{LemHermDiffsigmam}
Let $\X \in \set{C^1[0, 1], \Lip[0, 1], \AC[0, 1]}$, and let $\nu \in \set{\sigma, m}$. 
A bounded complex-linear operator $H$ on $\X$ is Hermitian with respect to $\|\cdot\|_\nu$ if and only if there exist $a \in \R$ and a real-valued $h \in \A_\X$ such that 
\begin{align*}
(H f)(x)
= a f(0) + \int_0^x h(t) f'(t) \, dt 
\end{align*}
for every $f \in \X$ and $x \in [0, 1]$. 
Consequently, the Hermitian projections on $\X$ are precisely the operators 
\begin{align*}
(P_{\e,\chi}f)(x)
= \e f(0) + \int_0^x \chi(t) f'(t) \, dt, 
\end{align*}
where $\e \in \set{0, 1}$ and $\chi \in \A_\X$ satisfies $\chi^2 = \chi$. 
\end{lem}

\begin{proof}
Set $p = 1$ if $\nu = \sigma$ and $p = \infty$ if $\nu = m$. 
Then $W$ is a surjective complex-linear isometry from $(\X, \|\cdot\|_\nu)$ onto $\C \oplus_p \Dif_\X$. 

Let $H$ be a Hermitian operator on $(\X, \|\cdot\|_\nu)$. 
Then the complex-linearity of $W$ gives $e^{i t W H W^{-1}} = W e^{i t H} W^{-1} \in \IsomC{\C \oplus_p \Dif_\X}$ for every $t \in \R$, and hence $W H W^{-1}$ is a Hermitian operator on $\C \oplus_p \Dif_\X$. 
By Proposition~\ref{PropBerksonSourour}, there exist $H_0 \in \Herm{\C}$ and $H' \in \Herm{\Dif_\X}$ such that 
\begin{align*}
W H W^{-1}(c, u) = (H_0(c), H' u) 
\end{align*}
for every $c \in \C$ and $u \in \Dif_\X$. 
By a direct calculation or Proposition~\ref{PropFlemingJamison}, there exists a real number $a \in \R$ such that $H_0(c) = a c$ for every $c \in \C$. 
By Lemma~\ref{LemHermDifX}, there exists a real-valued function $h \in \A_\X$ such that $H' u = h u$ for every $u \in \Dif_\X$. 
Consequently, we obtain 
\begin{align*}
W H W^{-1}(c, u) = (a c, h u)
\end{align*}
for every $c \in \C$ and $u \in \Dif_\X$. 
Applying $W^{-1}$ gives $H f = H W^{- 1}(f(0), f') = W^{-1}(a f(0), h f')$, and hence 
\begin{align*}
(H f)(x) 
= a f(0) + \int_0^x h(t) f'(t) \, dt 
\end{align*}
for every $f \in \X$ and $x \in [0, 1]$. 

Conversely, suppose that $H$ has the stated form with $a \in \R$ and real-valued $h \in \A_\X$. 
Then 
\begin{align*}
W e^{i t H} W^{-1}(c, u) = (e^{i t a} c,e^{i t h} u) 
\end{align*}
for every $t \in \R$. 
Since both coordinate maps are surjective isometries, their direct sum is a surjective isometry for both the $\ell^1$-sum norm and the $\ell^\infty$-sum norm. 
Thus, $H$ is Hermitian with respect to both $\|\cdot\|_\sigma$ and $\|\cdot\|_m$. 

Finally, the representation $W H W^{-1}(c, u) = (a c, h u)$ shows that $H^2 = H$ if and only if $a^2 = a$ and $h^2 = h$. 
Hence every Hermitian projection has the asserted form. 
Conversely, an idempotent $\chi \in \A_\X$ takes values in $\set{0, 1}$, and hence the preceding characterization shows that every $P_{\e,\chi}$ in the statement is a Hermitian projection. 
The proof is complete. 
\end{proof}

We next verify the first part of \eqref{EnThmDecomposition2} of Theorem~\ref{ThmDecomposition} by showing that these spaces admit no non-zero conjugate-linear skew-Hermitian operators. 

\begin{lem}\label{LemNoConjugateSkewDiffsigmam}
Let $\X \in \set{C^1[0, 1], \Lip[0, 1], \AC[0, 1]}$, and let $\nu \in \set{\sigma, m}$. 
Then there is no non-zero conjugate-linear skew-Hermitian operator on $(\X, \|\cdot\|_\nu)$. 
\end{lem}

\begin{proof}
Let $K$ be a conjugate-linear skew-Hermitian operator on $(\X, \|\cdot\|_\nu)$. 
Define $P \colon \X \to \X$ by $P f = f(0) \1$ for every $f \in \X$. 
Since $P$ is an $\ell^1$-projection with respect to $\|\cdot\|_\sigma$ and an $\ell^\infty$-projection with respect to $\|\cdot\|_m$, Lemma~\ref{LemSkHermCommute} yields $K P = P K$. 
Hence the restrictions $K|_{P \X}$ and $K|_{(I - P) \X}$ are conjugate-linear skew-Hermitian operators on $P \X$ and $(I - P) \X$, respectively. 
Since these spaces are complex-linearly isometric to $\C$ and $\Dif_\X$, respectively, it suffices to show that neither $\C$ nor $\Dif_\X$ admits a non-zero conjugate-linear skew-Hermitian operator. 

Since $\C$, $C[0, 1]$ and $L^\infty[0, 1]$ are non-zero unital commutative $C^\ast$-algebras, the assertion for these spaces follows either from Lemma~\ref{LemIsomUCFARigidity} together with Proposition~\ref{PropLocalRigidity} or directly from Lemma~\ref{LemCstSkewHermitian}. 
It remains to consider the case $\X = \AC[0, 1]$, that is, $\Dif_\X = L^1[0, 1]$. 
Let $S$ be a conjugate-linear skew-Hermitian operator on $L^1[0, 1]$. 
We identify the real dual space $((L^1[0, 1])_\R)^\ast$ of $L^1[0, 1]$ with $L^\infty[0, 1]$ through the pairing 
\begin{align*}
\ip{u, v}_{\R} 
= \Re\left[\int_0^1 u(t) v(t) \, dt\right] 
\end{align*}
for every $u \in L^1[0, 1]$ and $v \in L^\infty[0, 1]$. 
Let $S^\ast \colon ((L^1[0, 1])_\R)^\ast \to ((L^1[0, 1])_\R)^\ast$ denote the adjoint operator of $S$. 
Since $S$ is conjugate-linear, we have 
\begin{align*}
\ip{u, S^\ast(i v)}_{\R} 
&= \ip{S u, i v}_{\R} 
= \ip{i S u, v}_{\R} 
= - \ip{S(i u), v}_{\R} \\
& = - \ip{i u, S^\ast v}_{\R} 
= \ip{u, - i S^\ast v}_{\R} 
\end{align*}
for every $u \in L^1[0, 1]$ and $v \in L^\infty[0, 1]$, which implies that $S^\ast(i v) = - i S^\ast v$ for every $v \in L^\infty[0, 1]$. 
Thus, $S^\ast$ is conjugate-linear.
Moreover, since $e^{t S^\ast} = (e^{t S})^\ast$ is a surjective real-linear isometry for every $t \in \R$, $S^\ast$ is skew-Hermitian. 
The preceding case yields $S^\ast = 0$, and hence $S = 0$. 
The proof is complete. 
\end{proof}

To complete the verification of condition~\eqref{EnThmDecomposition2} of Theorem~\ref{ThmDecomposition}, we consider the pointwise conjugation on $\X$. 

\begin{lem}\label{LemConjugationDiffsigmam}
Let $\X \in \set{C^1[0, 1], \Lip[0, 1], \AC[0, 1]}$, and let $\nu \in \set{\sigma, m}$.
Define $C \colon \X \to \X$ by
\begin{align*}
(C f)(x) = \cc{f(x)}
\end{align*}
for every $f \in \X$ and $x \in [0, 1]$.
Then $C$ is an isometric conjugation on $(\X, \|\cdot\|_\nu)$.
Moreover, for every Hermitian projection $P$ on $(\X, \|\cdot\|_\nu)$, $P + (I - P) C \in \IsomR{\X, \|\cdot\|_\nu}$. 
\end{lem}

\begin{proof}
Since $(C f)' = \cc{f'}$ for every $f \in \X$, it is clear that $C$ is an isometric conjugation for both norms. 
Let $P$ be a Hermitian projection on $(\X, \|\cdot\|_\nu)$. 
By Lemma~\ref{LemHermDiffsigmam}, there exist $\e \in \set{0, 1}$ and $\chi \in \A_\X$ satisfying $\chi^2 = \chi$ such that 
\begin{align*}
(P f)(x) 
= (P_{\e, \chi} f)(x) 
= \e f(0) + \int_0^x \chi(t) f'(t) \, dt 
\end{align*}
for every $f \in \X$ and $x \in [0, 1]$. 
Since both $\e$ and $\chi$ are real, we have $C P = P C$. 

Set $\Phi_P = P + (I - P) C$. 
Then we have
\begin{align*}
(\Phi_P f)(0) = \e f(0) + (1 - \e) \cc{f(0)} \quad \text{and} \quad 
(\Phi_P f)' = \chi f' + (\1 - \chi) \cc{f'}
\end{align*}
for every $f \in \X$. 
Since $\e \in \set{0, 1}$ and $\chi^2 = \chi$, it follows that
\begin{align*}
|(\Phi_P f)(0)| = |f(0)| \quad \text{and} \quad
|(\Phi_P f)'| = |f'|, 
\end{align*}
which shows that $\|\Phi_P f\|_\nu = \|f\|_\nu$.
Moreover, since $C P = P C$ and $C^2 = I$, we obtain 
\begin{align*}
\Phi_P^2 = P + (I - P) C^2 = I. 
\end{align*}
Therefore, $\Phi_P$ is a surjective real-linear isometry on $(\X, \|\cdot\|_\nu)$. 
\end{proof}

By Lemmas~\ref{LemNoConjugateSkewDiffsigmam} and \ref{LemConjugationDiffsigmam}, we can apply Theorem~\ref{ThmDecomposition} to the function space $(\X, \|\cdot\|_\nu)$. 

\begin{thm}\label{ThmIsomDiffSigmam}
Let $\X \in \set{C^1[0, 1], \Lip[0, 1], \AC[0, 1]}$, and let $\nu \in \set{\sigma, m}$. 
If $T \colon \X \to \X$ is a surjective real-linear isometry with respect to $\|\cdot\|_\nu$, then there exist a constant $\lam \in \T$, $\e \in \set{0, 1}$, $\chi \in \A_\X$ with $\chi^2 = \chi$ and a surjective complex-linear isometry $V$ on $\Dif_\X$ such that $T$ has the following form: 
\begin{align}\label{EqThmIsomDiffsigmam}
(T f)(x) 
= \e \lam f(0) + (1 - \e) \cc{\lam f(0)} 
+ \int_0^x \left[\chi(t) (V f')(t) + (1 - \chi(t)) \cc{(V f')(t)} \right]\,dt
\end{align}
for every $f \in \X$ and $x \in [0, 1]$.

Conversely, if $T$, $\lam$, $\e$, $\chi$ and $V$ are given as above, then $T$ is a surjective real-linear isometry on $\X$ with respect to the norm $\|\cdot\|_\nu$. 
\end{thm}

\begin{proof}
Let $T \colon \X \to \X$ be a surjective real-linear isometry with respect to the norm $\|\cdot\|_\nu$. 
By Lemmas~\ref{LemNoConjugateSkewDiffsigmam}, \ref{LemConjugationDiffsigmam} and Theorem~\ref{ThmDecomposition}, there exist a Hermitian projection $P$ and a surjective complex-linear isometry $U$ such that 
\begin{align*}
T = P U + (I - P) C U. 
\end{align*}
By Lemma~\ref{LemHermDiffsigmam}, $P = P_{\e, \chi}$ for some $\e \in \set{0, 1}$ and $\chi \in \A_\X$ satisfying $\chi^2 = \chi$. 
Proposition~\ref{PropIsomDiffsigmam} guarantees the existence of $\lam \in \T$ and a surjective complex-linear isometry $V \colon \Dif_\X \to \Dif_\X$ such that 
\begin{align*}
(U f)(x) 
= \lam f(0) + \int_0^x (V f')(t) \, dt 
\end{align*}
for every $f \in \X$ and $x \in [0, 1]$. 
Thus, we obtain 
\begin{align*}
(P U f)(x) 
& = \e \lam f(0) + \int_0^x \chi(t) (V f')(t) \, dt 
\quad \text{and} \\
((I - P) C U f)(x) 
& = (1 - \e) \cc{\lam f(0)} + \int_0^x (1 - \chi(t)) \cc{(V f')(t)} \, dt 
\end{align*}
for every $f \in \X$ and $x \in [0, 1]$. 
Therefore, the representation \eqref{EqThmIsomDiffsigmam} is established. 

Conversely, suppose that $T$ has the displayed form. 
Let $U$ be the surjective complex-linear isometry associated with $\lam$ and $V$ in Proposition~\ref{PropIsomDiffsigmam}, and put $P = P_{\e, \chi}$. 
Then $P$ is a Hermitian projection by Lemma~\ref{LemHermDiffsigmam}, and the preceding calculation gives $T = (P + (I - P) C) U$. 
By Lemma~\ref{LemConjugationDiffsigmam}, $P + (I - P) C$ is a surjective real-linear isometry, and hence so is $T$ for both norms. 
The proof is complete. 
\end{proof}

\begin{rem}
When $\X = C^1[0, 1]$, we have $\A_\X = C[0, 1]$, so $\chi$ appearing in \eqref{EqThmIsomDiffsigmam} is either the constant function $0$ or $\1$. 
On the other hand, when $\X = \Lip[0, 1]$ or $\AC[0, 1]$, we have $\A_\X = L^\infty[0, 1]$, and hence $\chi$ agrees almost everywhere with the characteristic function of some Lebesgue measurable set $E \subset [0, 1]$. 
Thus, in all three spaces, the choice between complex-linearity and conjugate-linearity can be made independently on the constant and derivative components. 
For $C^1[0, 1]$, this choice is uniform on the derivative component, whereas for $\Lip[0, 1]$ and $\AC[0, 1]$, it may vary measurably with the point of $[0, 1]$. 
\end{rem}

We conclude this section by comparing the above results with those in Section~\ref{SecProofMainCorollaries}. 
Some of the cases considered here are also covered by Corollary~\ref{CorLpDecomposition}. 
For example, $(C^1[0, 1], \|\cdot\|_m)$ is isometrically isomorphic to $C(\set{\ast} \sqcup [0, 1])$, and its Hermitian operators are precisely the self-adjoint elements of its centralizer. 
Thus, Corollary~\ref{CorLpDecomposition} applies with $p = \infty$ and $\A = Z(\X)$. 
Here, $\Cun_\infty(\X)$ is only two-dimensional, and hence the centralizer cannot be replaced by the Cunningham $\infty$-algebra. 
On the other hand, $(\Lip[0, 1], \|\cdot\|_\sigma)$ and $(\AC[0, 1], \|\cdot\|_m)$ admit Hermitian projections that are not $\ell^p$-projections for any $p$. 
For example, the projection $P_{0, \chi}$ in Lemma~\ref{LemHermDiffsigmam} has this property whenever $\chi \ne 0, \1$. 
For this reason, we have applied Theorem~\ref{ThmDecomposition} directly.


\section{Applications to Spaces of Holomorphic Functions on the Unit Disk}\label{SecApplicationsHol}

Let $\D$ be the open unit disk $\set{z \in \C \colon |z| < 1}$, and let $\Hol$ be the set of all functions holomorphic in $\D$. 
In this section, we present applications of our main results to some spaces of holomorphic functions on $\D$. 
As in the preceding section, the structure of Hermitian operators plays a central role in our applications. 
For Hardy and Bergman spaces, we apply Theorem~\ref{ThmDichotomy} by ruling out isometric quaternionic structures through the fixed-point property of involutive anti-analytic automorphisms of the unit disk. 
For the Novinger--Oberlin spaces, we shall encounter a distinction between two equivalent norms analogous to that observed in Section~\ref{SecApplicationsDiff}. 

Before considering individual function spaces, we establish two elementary lemmas that will be used to rule out isometric quaternionic structures. 
The first concerns fixed points of involutive anti-analytic automorphisms of $\D$. 
The second uses this fixed-point property to show that certain conjugate-linear weighted composition operators cannot have square $- I$. 

\begin{lem}\label{LemAntiAutomorphism}
Let $\rho \colon \D \to \D$ be an anti-analytic automorphism, that is, $\tau = \cc{\rho}$ is an analytic automorphism. 
If $\rho^2 = \id$, then $\rho$ has a fixed point in $\D$. 
\end{lem}

\begin{proof}
If $\rho(0) = 0$, then the lemma is obvious. 
Assume that $\rho(0) \ne 0$. 
Let $\rho(0) = r e^{i \theta}$ with $r \in (0, 1)$ and $\theta \in \R$. 
Define $\tilde{\rho} \colon \D \to \D$ by $\tilde{\rho}(z) = e^{- i \theta} \rho(e^{i \theta} z)$ for every $z \in \D$. 
Then $\tilde{\rho}$ is an anti-analytic automorphism with $\tilde{\rho}^2 = \id$ and $\tilde{\rho}(0) = r$. 
Since $\tilde{\rho}^2 = \id$, we have $\tilde{\rho}(r) = 0$. 
Applying \cite[Theorem~12.6]{Rud} to the analytic automorphism $\cc{\tilde{\rho}}$, we obtain 
\begin{align*}
\tilde{\rho}(z) 
= \frac{r - \cc{z}}{1 - r \cc{z}} 
\end{align*}
for every $z \in \D$. 
The function $x \mapsto \tilde{\rho}(x) - x$ is continuous and real-valued on $[0, r]$, and its values at $0$ and $r$ have opposite signs. 
Hence there exists $x_0 \in (0, r)$ such that $\tilde{\rho}(x_0) = x_0$. 
Thus, $z_0 = x_0 e^{i \theta} \in \D$ is a fixed point of $\rho$, as desired. 
\end{proof}

We now apply this fixed-point property to conjugate-linear weighted composition operators. 

\begin{lem}\label{LemNoQuaternionWeightedComposition}
Let $\X$ be a complex vector space of complex-valued functions on $\D$ containing the constant function $\1$ and the coordinate function $\z(z) = z$. 
Assume that an operator $K \colon \X \to \X$ has the form 
\begin{align*}
(K f)(z) = h(z) \cc{f(\rho(z))} \qquad (f \in \X, z \in \D), 
\end{align*}
where $h \colon \D \to \C$ is a function and $\rho \colon \D \to \D$ is an anti-analytic automorphism. 
Then $K^2 \ne - I$. 
\end{lem}

\begin{proof}
Suppose, to the contrary, that $K^2 = - I$. 
Then 
\begin{align*}
- f(z) 
= (K^2 f)(z) 
= h(z) \cc{h(\rho(z))} f(\rho^2(z)) 
\end{align*}
for every $f \in \X$ and $z \in \D$. 
Taking $f = \1$, we obtain 
\begin{align}\label{EqNoQuaternionWeight}
h(z) \cc{h(\rho(z))} = -1 \qquad (z \in \D). 
\end{align}
Taking $f = \z$ and using \eqref{EqNoQuaternionWeight}, we then obtain $\rho^2(z) = z$ for every $z \in \D$. 
Thus, $\rho^2 = \id$. 
By Lemma~\ref{LemAntiAutomorphism}, there exists $z_0 \in \D$ such that $\rho(z_0) = z_0$. 
Evaluating \eqref{EqNoQuaternionWeight} at $z_0$, we obtain 
\begin{align*}
-1 = h(z_0) \cc{h(\rho(z_0))} = |h(z_0)|^2 \ge 0, 
\end{align*}
which is a contradiction. 
\end{proof}


\subsection{Hardy Spaces} 

For $1 \le p < \infty$, we set 
\begin{align*}
\|f\|_{H^p} = \sup_{0 < r < 1} \left(\frac{1}{2\pi} \int_0^{2\pi} |f(r e^{i \theta})|^p  d\theta \right)^{1/p} 
\end{align*}
for $f \in \Hol$. 
The Hardy space $H^p(\D)$ consists of all $f \in \Hol$ such that $\|f\|_{H^p} < \infty$ and is a complex Banach space with respect to this norm. 
Berkson and Porta \cite[Theorem~2.8]{BerPor} showed that $\Herm{H^p(\D)} = \R I$ whenever $p \ne 2$. 
Moreover, de Leeuw, Rudin and Wermer \cite[Theorem~1]{DeLRudWer} determined the general form of surjective complex-linear isometries on $H^1(\D)$. 
Subsequently, Forelli \cite[Theorem~1]{For} extended this result to complex-linear isometries of $H^p(\D)$ into itself for $0 < p < \infty$ with $p \ne 2$. 
The surjective case is also covered by Forelli \cite[Theorem~2]{For}. 
Combining these results with Theorem~\ref{ThmDichotomy}, we determine the general form of surjective real-linear isometries on $H^p(\D)$ for $1 \le p < \infty$ with $p \ne 2$. 

In what follows, fractional powers of the derivative of an analytic automorphism $\tau$ of $\D$ are defined using a holomorphic logarithm of $\tau'$, which exists because $\D$ is simply connected and $\tau'$ has no zeros. 
Changing the branch of the logarithm multiplies each such power by a unimodular constant, which can be absorbed into the coefficient of the corresponding term in the formulas below. 

\begin{thm}\label{ThmIsomHp}
Let $1 \le p < \infty$ with $p \ne 2$. 
If $T \colon H^p(\D) \to H^p(\D)$ is a surjective real-linear isometry, then there exist a constant $\lam \in \T$ and an analytic automorphism $\tau \colon \D \to \D$ such that $T$ has one of the following forms: 
\begin{align}
(T f)(z) & = \lam (\tau'(z))^\frac{1}{p} f(\tau(z)) & (\forall f \in H^p(\D), \ \forall z \in \D), \label{EqThmIsomHp1} \\
(T f)(z) & = \lam (\tau'(z))^\frac{1}{p} \cc{f(\cc{\tau(z)})} & (\forall f \in H^p(\D), \ \forall z \in \D). \label{EqThmIsomHp2} 
\end{align}
Conversely, if $T$, $\lam$ and $\tau$ are given as above, then $T$ is a surjective real-linear isometry on $H^p(\D)$. 
\end{thm}

\begin{proof}
Let $T \in \IsomR{H^p(\D)}$. 
If $T$ is complex-linear, then \cite[Theorem~2]{For} guarantees the existence of a constant $\lam \in \T$ and an analytic automorphism $\tau \colon \D \to \D$ such that \eqref{EqThmIsomHp1} holds. 
Conversely, every map of the form \eqref{EqThmIsomHp1} is a surjective complex-linear isometry on $H^p(\D)$. 
On the other hand, assume that $T$ is conjugate-linear. 
We define $C \colon H^p(\D) \to H^p(\D)$ by $(C f)(z) = \cc{f(\cc{z})}$. 
Then $C$ is an isometric conjugation on $H^p(\D)$. 
Since $T C$ is a surjective complex-linear isometry, there exist a constant $\lam \in \T$ and an analytic automorphism $\tau \colon \D \to \D$ such that $(T C f)(z) = \lam (\tau'(z))^\frac{1}{p} f(\tau(z))$ for every $f \in H^p(\D)$ and $z \in \D$. 
Replacing $f$ with $C f$, we obtain \eqref{EqThmIsomHp2}. 
Conversely, it is straightforward to verify that every map of the form \eqref{EqThmIsomHp2} is a surjective conjugate-linear isometry on $H^p(\D)$. 

It remains to show that every surjective real-linear isometry on $H^p(\D)$ is either complex-linear or conjugate-linear. 
Since $\Herm{H^p(\D)} = \R I$ by \cite[Theorem~2.8]{BerPor}, Theorem~\ref{ThmDichotomy} reduces this to showing that $H^p(\D)$ admits no isometric quaternionic structure. 
Suppose, to the contrary, that $K$ is such a structure. 
By Lemma~\ref{LemEulerFormula}, $K$ is a surjective conjugate-linear isometry. 
The description obtained above therefore gives 
\begin{align*}
(K f)(z) = h(z) \cc{f(\rho(z))} \qquad (f \in H^p(\D),\ z \in \D), 
\end{align*}
where $h(z) = \lam (\tau'(z))^\frac{1}{p}$ and $\rho(z) = \cc{\tau(z)}$ for some unimodular constant $\lam$ and analytic automorphism $\tau$ of $\D$. 
Since $\rho$ is an anti-analytic automorphism and $H^p(\D)$ contains $\1$ and the coordinate function, Lemma~\ref{LemNoQuaternionWeightedComposition} contradicts $K^2 = - I$. 
This completes the proof. 
\end{proof}

Let $H^\infty(\D)$ denote the complex algebra of all bounded holomorphic functions on $\D$. 
Endowed with the supremum norm
\begin{align*}
\|f\|_\infty = \sup_{z \in \D} |f(z)| \qquad (f \in H^\infty(\D)), 
\end{align*}
it is a complex Banach algebra. 
Note that the result of Berkson and Porta \cite[Theorem~2.8]{BerPor} also covers the case $p = \infty$, yielding $\Herm{H^\infty(\D)} = \R I$. 
Moreover, de Leeuw, Rudin and Wermer \cite[Theorem~2]{DeLRudWer} characterized the general form of surjective complex-linear isometries on $H^\infty(\D)$ (see also Nagasawa \cite[Theorem~4]{Nag}). 
Therefore, the same argument as above yields the following result. 

\begin{thm}\label{ThmIsomHinfty}
If $T \colon H^\infty(\D) \to H^\infty(\D)$ is a surjective real-linear isometry, then there exist a constant $\lam \in \T$ and an analytic automorphism $\tau \colon \D \to \D$ such that $T$ has one of the following forms: 
\begin{align*}
(T f)(z) & = \lam f(\tau(z)) & (\forall f \in H^\infty(\D), \forall z \in \D), \\
(T f)(z) & = \lam \cc{f(\cc{\tau(z)})} & (\forall f \in H^\infty(\D), \forall z \in \D). 
\end{align*}
Conversely, if $T$, $\lam$ and $\tau$ are given as above, then $T$ is a surjective real-linear isometry on $H^\infty(\D)$. 
\end{thm}

\begin{proof}
Define the isometric conjugation $C$ on $H^\infty(\D)$ by $(C f)(z) = \cc{f(\cc{z})}$. 
By \cite[Theorem~2]{DeLRudWer}, every surjective complex-linear isometry has the form $f \mapsto \lam f \circ \tau$, where $\lam \in \T$ and $\tau$ is an analytic automorphism of $\D$. 
Composing with $C$, we obtain the stated form of every surjective conjugate-linear isometry. 
If $K$ were an isometric quaternionic structure on $H^\infty(\D)$, then Lemma~\ref{LemEulerFormula} would make $K$ a surjective conjugate-linear isometry. 
Its representation above would therefore contradict Lemma~\ref{LemNoQuaternionWeightedComposition}. 
Since $\Herm{H^\infty(\D)} = \R I$ by \cite[Theorem~2.8]{BerPor}, Theorem~\ref{ThmDichotomy} now shows that every surjective real-linear isometry is either complex-linear or conjugate-linear. 
Conversely, both displayed forms define surjective real-linear isometries, since composition with an analytic automorphism, multiplication by a unimodular constant and $C$ are all surjective real-linear isometries. 
\end{proof}


\subsection{Bergman Spaces} 

Another important complex Banach space of holomorphic functions is the Bergman space. 
Let $dA$ denote the normalized area measure on $\D$, that is, $dA(z) = \pi^{-1} dx dy$. 
For $1 \le p < \infty$, we set 
\begin{align*}
\|f\|_p = \left(\int_\D |f(z)|^p dA(z) \right)^{1/p} 
\end{align*}
for $f \in \Hol$. 
The Bergman space $L_a^p(\D)$ consists of all $f \in \Hol$ with $\|f\|_p < \infty$. 
Hornor and Jamison \cite[Corollary~5.4]{HorJam} showed that $\Herm{L_a^p(\D)} = \R I$ for $1 \le p < \infty$ with $p \ne 2$. 
Kolaski \cite[Theorem~4]{Kol} determined the general form of surjective complex-linear isometries in a more general setting that includes weighted Bergman spaces and spaces of holomorphic functions of several complex variables. 
Using these results, we obtain the following theorem. 

\begin{thm}\label{ThmIsomLap}
Let $1 \le p < \infty$ with $p \ne 2$. 
If $T \colon L_a^p(\D) \to L_a^p(\D)$ is a surjective real-linear isometry, then there exist a constant $\lam \in \T$ and an analytic automorphism $\tau \colon \D \to \D$ such that $T$ has one of the following forms: 
\begin{align*}
(T f)(z) & = \lam (\tau'(z))^\frac{2}{p} f(\tau(z)) & (\forall f \in L_a^p(\D), \forall z \in \D), \\
(T f)(z) & = \lam (\tau'(z))^\frac{2}{p} \cc{f(\cc{\tau(z)})} & (\forall f \in L_a^p(\D), \forall z \in \D). 
\end{align*}
Conversely, if $T$, $\lam$ and $\tau$ are given as above, then $T$ is a surjective real-linear isometry on $L_a^p(\D)$. 
\end{thm}

\begin{proof}
The map $(C f)(z) = \cc{f(\cc{z})}$ is an isometric conjugation on $L_a^p(\D)$. 
By Kolaski's theorem \cite[Theorem~4]{Kol}, composing a surjective conjugate-linear isometry with $C$ shows that it has the second displayed form. 
Since $L_a^p(\D)$ contains $\1$ and the coordinate function, Lemmas~\ref{LemEulerFormula} and \ref{LemNoQuaternionWeightedComposition} therefore exclude isometric quaternionic structures. 
Together with $\Herm{L_a^p(\D)} = \R I$ \cite[Corollary~5.4]{HorJam}, Theorem~\ref{ThmDichotomy} yields the asserted classification. 
The converse follows from the change-of-variables formula for normalized area measure and the fact that $C$ is an isometric conjugation. 
\end{proof}


\subsection{Novinger--Oberlin Spaces} 

Finally, we consider the Novinger--Oberlin spaces $S^p(\D)$ as another interesting class of spaces of holomorphic functions. 
For $1 \le p < \infty$, the Novinger--Oberlin space $S^p(\D)$ is defined by
\begin{align*}
S^p(\D) = \set{f \in \Hol \colon f' \in H^p(\D)}. 
\end{align*}
Since $H^p(\D) \subset H^1(\D)$ and the primitive of an $H^1$ function extends continuously to $\DD$ (see \cite[Theorem~3.11]{Dur}), the supremum norm of $f \in S^p(\D)$ is finite. 
Thus, we may consider, for instance, the following norms on $S^p(\D)$: 
\begin{align*}
\|f\|_\Sigma & = \|f\|_\infty + \|f'\|_{H^p}, \\
\|f\|_\sigma & = |f(0)| + \|f'\|_{H^p}. 
\end{align*}
These norms are equivalent, and $S^p(\D)$ is a complex Banach space with respect to each of them. 
Novinger and Oberlin \cite[Theorem~3.1]{NovObe} characterized the surjective complex-linear isometries on $(S^p(\D), \|\cdot\|_\Sigma)$ for all $1 \le p < \infty$. 
Under the additional assumption that $p \ne 2$, they also obtained an explicit representation of the surjective complex-linear isometries on $(S^p(\D), \|\cdot\|_\sigma)$ \cite[Theorem~2.3]{NovObe}. 

Surjective isometries on related spaces of holomorphic functions have also been studied without assuming linearity. 
Let $A(\DD)$ denote the disk algebra. 
Miura and Niwa \cite{MiuNiw1, MiuNiw2, MiuNiw3} characterized the surjective isometries on the spaces 
\begin{align*}
S_A(\D) = \set{f \in \Hol \colon f' \in A(\DD)} \quad \text{and} \quad 
S^\infty(\D) = \set{f \in \Hol \colon f' \in H^\infty(\D)}
\end{align*}
equipped with various norms, including the analogues of $\|\cdot\|_\Sigma$ and $\|\cdot\|_\sigma$. 

In this subsection, we combine our main results with the results of Novinger and Oberlin to characterize the surjective real-linear isometries on $S^p(\D)$ equipped with $\|\cdot\|_\Sigma$ for $1 \le p < \infty$ and with $\|\cdot\|_\sigma$ for $1 \le p < \infty$, $p \ne 2$. 
We begin with the case of the norm $\|\cdot\|_\Sigma$. 

\begin{lem}\label{LemHermitianSpSigma}
Let $1 \le p < \infty$. 
Then $\Herm{S^p(\D), \|\cdot\|_\Sigma} = \R I$. 
\end{lem}

\begin{proof}
Let $A \in \Herm{S^p(\D), \|\cdot\|_\Sigma}$. 
Then $e^{i t A} \in \IsomC{S^p(\D), \|\cdot\|_\Sigma}$ for every $t \in \R$. 
By the result of Novinger and Oberlin \cite[Theorem~3.1]{NovObe}, for every $t \in \R$, there exist a constant $\lam_t \in \T$ and an analytic automorphism $\tau_t \colon \D \to \D$ such that 
\begin{align*}
e^{i t A} f = \lam_t f \circ \tau_t
\end{align*}
for every $f \in S^p(\D)$. 
In particular, $e^{i t A} \1 = \lam_t \1$. 
Since 
\begin{align*}
i A \1 = \lim_{t \to 0} \frac{e^{i t A} \1 - \1}{t}
\end{align*}
and $\C \1$ is closed, there exists $a \in \C$ such that $A \1 = a \1$. 
It follows that $e^{i t A} \1 = e^{i t a} \1$, and hence $\lam_t = e^{i t a}$. 
Since $|\lam_t| = 1$ for every $t \in \R$, we have $a \in \R$. 

Set $B = A - a I$ and $U_t = e^{i t B}$ for $t \in \R$. 
Since $U_t = e^{- i t a} e^{i t A} = \lam_t^{-1} e^{i t A}$, we have 
\begin{align}\label{EqHermSp}
U_t f = f \circ \tau_t
\end{align}
for every $f \in S^p(\D)$. 
Let $\z \in S^p(\D)$ be the coordinate function $\z(z) = z$. 
By \eqref{EqHermSp}, $\tau_t = U_t \z$, and hence $\tau_0 = \z$. 
Since $U_t = e^{i t B}$ and each point evaluation is bounded, we obtain 
\begin{align*}
\left.\frac{d}{d t}\right|_{t = 0} (U_t f)(z) 
= i (B f)(z) 
\end{align*}
for all $f \in S^p(\D)$ and $z \in \D$. 
Taking $f = \z$ and using $\tau_t = U_t \z$, we obtain 
\begin{align*}
\left.\frac{d}{d t}\right|_{t = 0} \tau_t(z) 
= i (B \z)(z). 
\end{align*}
For simplicity, we set $b = B \z$. 
By the chain rule, we see that 
\begin{align*}
\left.\frac{d}{d t}\right|_{t = 0} f(\tau_t(z)) 
= f'(\tau_0(z)) \left.\frac{d}{d t}\right|_{t = 0} \tau_t(z) 
= i f'(z) b(z). 
\end{align*}
Thus, differentiating both sides of \eqref{EqHermSp}, we obtain $(B f)(z) = f'(z) b(z)$. 

For each integer $n \ge 2$, taking $f = \z^n$ in $(B f)(z) = f'(z) b(z)$ and differentiating with respect to $z$, we obtain 
\begin{align*}
(B \z^n)'(z) 
= n b'(z) z^{n-1} + n (n-1) b(z) z^{n-2}.
\end{align*}
Since multiplication by any non-negative integer power of $z$ is an isometry on $H^p(\D)$, it follows from $\|\z^n\|_\Sigma = 1 + n$ that 
\begin{align*}
n (n-1) \|b\|_{H^p} - n \|b'\|_{H^p} 
\le \|(B \z^n)'\|_{H^p} 
\le \|B \z^n\|_\Sigma 
\le \|B\| \|\z^n\|_\Sigma 
= \|B\| (n + 1) 
\end{align*}
for $n \ge 2$. 
Dividing both sides by $n (n - 1)$ and letting $n \to \infty$, we obtain $b = 0$.
Therefore, we obtain $(B f)(z) = f'(z) b(z) = 0$ for every $f \in S^p(\D)$ and $z \in \D$, which yields $A = a I$. 
Consequently, we conclude that $\Herm{S^p(\D), \|\cdot\|_\Sigma} = \R I$. 
\end{proof}

By Lemma~\ref{LemHermitianSpSigma}, Theorem~\ref{ThmDichotomy} is applicable to $(S^p(\D), \|\cdot\|_\Sigma)$. 
To establish the dichotomy, it remains to show that this space admits no isometric quaternionic structure. 
Using \cite[Theorem~3.1]{NovObe} and arguing as in the proof of Theorem~\ref{ThmIsomDiffSigmaM}, we obtain the following theorem. 

\begin{thm}\label{ThmIsomSpSigma}
Let $1 \le p < \infty$. 
If $T \colon S^p(\D) \to S^p(\D)$ is a surjective real-linear isometry with respect to the norm $\|\cdot\|_\Sigma$, then there exist a constant $\lam \in \T$ and an analytic automorphism $\tau \colon \D \to \D$, which is a rotation if $p > 1$, such that $T$ has one of the following forms: 
\begin{align*}
(T f)(z) & = \lam f(\tau(z)) & (\forall f \in S^p(\D), \forall z \in \D), \\
(T f)(z) & = \lam \cc{f(\cc{\tau(z)})} & (\forall f \in S^p(\D), \forall z \in \D). 
\end{align*}
Conversely, if $T$, $\lam$ and $\tau$ are given as above, then $T$ is a surjective real-linear isometry on $S^p(\D)$ with respect to the norm $\|\cdot\|_\Sigma$. 
\end{thm}

\begin{proof}
The map $(C f)(z) = \cc{f(\cc{z})}$ is an isometric conjugation on $(S^p(\D), \|\cdot\|_\Sigma)$. 
By \cite[Theorem~3.1]{NovObe}, every surjective complex-linear isometry has the first displayed form. 
Composing with $C$ gives the second displayed form for every surjective conjugate-linear isometry. 
In particular, every such conjugate-linear isometry $K$ satisfies $K \1 = \lam \1$ for some $\lam \in \T$, and hence $K^2 \1 = |\lam|^2 \1 = \1$. 
By Lemma~\ref{LemEulerFormula}, this rules out isometric quaternionic structures. 
Lemma~\ref{LemHermitianSpSigma} and Theorem~\ref{ThmDichotomy} now yield the asserted classification. 
The converse follows from \cite[Theorem~3.1]{NovObe} and the fact that $C$ is an isometric conjugation. 
\end{proof}

In contrast, Theorem~\ref{ThmDichotomy} is not applicable to $(S^p(\D), \|\cdot\|_\sigma)$ for any $1 \le p < \infty$. 
However, when $p \ne 2$, we can apply Corollary~\ref{CorLpDecomposition} with exponent $1$ and $\A = \Cun_1(S^p(\D), \|\cdot\|_\sigma)$. 
To see this, define a map $P \colon S^p(\D) \to S^p(\D)$ by
\begin{align*}
P f = f(0) \1
\end{align*}
for $f \in S^p(\D)$. 
Since $(P f)' = 0$, $(I - P) f = f - f(0) \1$ and $((I - P) f)' = f'$, we have 
\begin{align}\label{EqProjSp}
\|P f\|_\sigma = |f(0)| \quad \text{and} \quad 
\|(I - P) f\|_\sigma = \|f'\|_{H^p},  
\end{align}
which yields $\|f\|_\sigma = \|P f\|_\sigma + \|(I - P) f\|_\sigma$ for every $f \in S^p(\D)$. 
In particular, $P$ is a non-trivial $\ell^1$-projection on $(S^p(\D), \|\cdot\|_\sigma)$. 
By Lemma~\ref{LemLpProjCommute}, $P$ is Hermitian, and hence $\Herm{S^p(\D), \|\cdot\|_\sigma} \ne \R I$ for every $1 \le p < \infty$. 

The closed subspace 
\begin{align*}
(I - P) S^p(\D) = \set{f \in S^p(\D) \colon f(0) = 0} 
\end{align*}
is isometrically isomorphic to $H^p(\D)$. 
Indeed, \eqref{EqProjSp} shows that the map $D \colon (I - P) S^p(\D) \to H^p(\D)$ defined by 
\begin{align}\label{EqSpD}
D g = g' 
\end{align}
for $g \in (I - P) S^p(\D)$ is a surjective complex-linear isometry, whose inverse is given by 
\begin{align*}
D^{-1}(u)(z) = \int_0^z u(w) dw 
\end{align*}
for every $u \in H^p(\D)$ and $z \in \D$. 
We define $W \colon S^p(\D) \to \C \oplus_1 H^p(\D)$ by 
\begin{align}\label{EqSpW}
W f 
= ((P f)(0), D (I - P) f) 
= (f(0), f') 
\end{align}
for every $f \in S^p(\D)$. 
Since $\|W f\| = |f(0)| + \|f'\|_{H^p} = \|f\|_\sigma$, it is a surjective complex-linear isometry from $S^p(\D)$ onto $\C \oplus_1 H^p(\D)$, whose inverse is given by 
\begin{align*}
W^{-1}(c, u)(z) 
= c + \int_0^z u(w) dw
\end{align*}
for every $(c, u) \in \C \oplus_1 H^p(\D)$. 

\begin{lem}\label{LemHermitianSpsigma}
Let $1 \le p < \infty$ with $p \ne 2$. 
Then 
\begin{align*}
\Herm{S^p(\D), \|\cdot\|_\sigma} 
= \Cun_1(S^p(\D), \|\cdot\|_\sigma)_\sa 
= \set{a P + b (I - P) \colon a, b \in \R}. 
\end{align*}
In particular, $\P_1(S^p(\D), \|\cdot\|_\sigma) = \set{0, P, I - P, I}$. 
\end{lem}

\begin{proof}
Let $A \in \Herm{S^p(\D), \|\cdot\|_\sigma}$, and let $W \colon S^p(\D) \to \C \oplus_1 H^p(\D)$ be the surjective complex-linear isometry defined by \eqref{EqSpW}. 
Since $e^{i t W A W^{-1}} = W e^{i t A} W^{-1} \in \IsomC{\C \oplus_1 H^p(\D)}$ for every $t \in \R$, it follows that $W A W^{-1} \in \Herm{\C \oplus_1 H^p(\D)}$. 
By Proposition~\ref{PropBerksonSourour}, there exist $a \in \R$ and $B \in \Herm{H^p(\D)}$ such that $(W A W^{-1})(c, u) = (a c, B u)$ for every $(c, u) \in \C \oplus_1 H^p(\D)$. 
Since $p \ne 2$, \cite[Theorem~2.8]{BerPor} gives $B = b I$ for some $b \in \R$. 
Thus, we obtain 
\begin{align*}
(A f)(z) 
= W^{-1} (a f(0), b f') (z) 
= a f(0) + b (f(z) - f(0)) 
\end{align*}
for every $f \in S^p(\D)$ and $z \in \D$, that is, $A f = a f(0) \1 + b (f - f(0) \1) = (a P + b (I - P)) f$. 
This proves that $\Herm{S^p(\D), \|\cdot\|_\sigma} \subset \set{a P + b (I - P) \colon a, b \in \R}$. 

Since $P, I - P \in \P_1(S^p(\D), \|\cdot\|_\sigma)$, we have $a P + b (I - P) \in \Cun_1(S^p(\D), \|\cdot\|_\sigma)$ for every $a, b \in \R$, and hence 
\begin{align*}
\Herm{S^p(\D), \|\cdot\|_\sigma} \subset \set{a P + b (I - P) \colon a, b \in \R} \subset \Cun_1(S^p(\D), \|\cdot\|_\sigma)_\sa. 
\end{align*}
By Lemmas~\ref{LemCunninghamCst} and~\ref{LemCstHermitian}, we have $\Cun_1(S^p(\D), \|\cdot\|_\sigma)_\sa \subset \Herm{S^p(\D), \|\cdot\|_\sigma}$.  

Finally, since every projection in $\Cun_1(S^p(\D), \|\cdot\|_\sigma)$ is self-adjoint, it is of the form $a P + b (I - P)$ for some $a, b \in \R$. 
Since $P$ and $I - P$ are non-zero complementary projections, the identity $(a P + b (I - P))^2 = a^2 P + b^2 (I - P)$ shows that $a P + b (I - P)$ is a projection if and only if $a, b \in \set{0, 1}$. 
It thus follows from Lemma~\ref{LemCunninghamProjection} that $\P_1(S^p(\D), \|\cdot\|_\sigma) = \set{0, P, I - P, I}$, which completes the proof. 
\end{proof}

As an application of Corollary~\ref{CorLpDecomposition}, we now characterize the surjective real-linear isometries on $(S^p(\D), \|\cdot\|_\sigma)$. 

\begin{thm}\label{ThmIsomSpsigma}
Let $1 \le p < \infty$ with $p \ne 2$. 
If $T \colon S^p(\D) \to S^p(\D)$ is a surjective real-linear isometry with respect to the norm $\|\cdot\|_\sigma$, then there exist constants $\lam, \mu \in \T$ and an analytic automorphism $\tau \colon \D \to \D$ such that $T$ has one of the following forms: 
\begin{align}
(T f) (z) & = \lam f(0) + \mu \int_0^z (\tau'(w))^\frac{1}{p} f'(\tau(w)) dw & (\forall f \in S^p(\D), \forall z \in \D), \label{EqThmIsomSpsigma1} \\
(T f) (z) & = \lam f(0) + \mu \int_0^z (\tau'(w))^\frac{1}{p} \cc{f'(\cc{\tau(w)})} dw & (\forall f \in S^p(\D), \forall z \in \D), \label{EqThmIsomSpsigma2} \\
(T f) (z) & = \lam \cc{f(0)} + \mu \int_0^z (\tau'(w))^\frac{1}{p} f'(\tau(w)) dw & (\forall f \in S^p(\D), \forall z \in \D), \label{EqThmIsomSpsigma3} \\
(T f) (z) & = \lam \cc{f(0)} + \mu \int_0^z (\tau'(w))^\frac{1}{p} \cc{f'(\cc{\tau(w)})} dw & (\forall f \in S^p(\D), \forall z \in \D). \label{EqThmIsomSpsigma4} 
\end{align}
Conversely, if $T$, $\lam, \mu$ and $\tau$ are given as above, then $T$ is a surjective real-linear isometry on $S^p(\D)$ with respect to the norm $\|\cdot\|_\sigma$. 
\end{thm}

\begin{proof}
Define $C \colon S^p(\D) \to S^p(\D)$ by 
\begin{align*}
(C f)(z) = \cc{f(\cc{z})} 
\end{align*}
for every $f \in S^p(\D)$ and $z \in \D$. 
Since $(C f)'(z) = \cc{f'(\cc{z})}$, we have $\|C f\|_\sigma = \|f\|_\sigma$, and clearly $C^2 = I$. 
Thus, $C$ is an isometric conjugation. 
Moreover, $C P f = \cc{f(0)} \1 = P C f$ for every $f \in S^p(\D)$, so $C P = P C$. 
By Lemma~\ref{LemHermitianSpsigma}, we have 
\begin{align*}
\Herm{S^p(\D), \|\cdot\|_\sigma} 
= \Cun_1(S^p(\D), \|\cdot\|_\sigma)_\sa 
\end{align*}
and $\P_1(S^p(\D), \|\cdot\|_\sigma) = \set{0, P, I - P, I}$. 
Hence $C$ commutes with every $\ell^1$-projection on $(S^p(\D), \|\cdot\|_\sigma)$. 

To apply Corollary~\ref{CorLpDecomposition} with exponent $1$, it remains to exclude non-zero conjugate-linear skew-Hermitian operators $K$ such that $- K^2 \in \Cun_1(S^p(\D), \|\cdot\|_\sigma)_+$. 
Let $K$ be a conjugate-linear skew-Hermitian operator such that $- K^2 \in \Cun_1(S^p(\D), \|\cdot\|_\sigma)_+$; we show that $K = 0$. 
By Lemma~\ref{LemHermitianSpsigma}, $P$ and $I - P$ are non-zero orthogonal projections spanning the self-adjoint part of the Cunningham $1$-algebra over $\R$. 
Since $- K^2$ is positive, its coefficients with respect to these projections are non-negative. 
Thus, there exist $a, b \ge 0$ such that 
\begin{align*}
- K^2 = a P + b (I - P). 
\end{align*}
We show that $a = b = 0$. 
Since $P$ is an $\ell^1$-projection, Lemma~\ref{LemSkHermCommute} gives $K P = P K$. 
Thus, $K \1 = c \1$ for some $c \in \C$, and $- a \1 = K^2 \1 = |c|^2 \1$.
As $a \ge 0$, we obtain $a = 0$. 
The identity $K P = P K$ also shows that $(I - P) S^p(\D)$ is invariant under $K$ and $e^{t K}$ for every $t \in \R$. 
If $b > 0$, then $b^{- \frac{1}{2}} K|_{(I - P) S^p(\D)}$ is an isometric quaternionic structure on $(I - P) S^p(\D)$. 
Transporting this structure via the surjective complex-linear isometry $D$ in \eqref{EqSpD}, we obtain an isometric quaternionic structure on $H^p(\D)$. 
This is impossible by Theorem~\ref{ThmDichotomy}, since $\Herm{H^p(\D)} = \R I$ and every surjective real-linear isometry on $H^p(\D)$ is either complex-linear or conjugate-linear by Theorem~\ref{ThmIsomHp}. 
Thus, we obtain $b = 0$, and hence $K^2 = 0$.
It follows from Lemma~\ref{LemSkewHermitianSquare} that $K = 0$. 

We have now verified all the assumptions of Corollary~\ref{CorLpDecomposition} with exponent $1$. 
Let $T$ be a surjective real-linear isometry on $(S^p(\D), \|\cdot\|_\sigma)$. 
By Corollary~\ref{CorLpDecomposition} and Remark~\ref{RemDecomposition}, there exist $Q \in \set{0, P, I - P, I}$ and $U \in \IsomC{S^p(\D), \|\cdot\|_\sigma}$ such that 
\begin{align*}
T = Q U + (I - Q) U C. 
\end{align*}
By \cite[Theorem~2.3]{NovObe}, there exist $\lam, \mu \in \T$ and an analytic automorphism $\tau$ of $\D$ such that 
\begin{align*}
(U f)(z) = \lam f(0) + \mu \int_0^z (\tau'(w))^\frac{1}{p} f'(\tau(w)) dw 
\end{align*}
for every $f \in S^p(\D)$ and $z \in \D$. 
Substituting $Q = I, P, I - P, 0$ into the above representation of $T$ yields \eqref{EqThmIsomSpsigma1}, \eqref{EqThmIsomSpsigma2}, \eqref{EqThmIsomSpsigma3} and \eqref{EqThmIsomSpsigma4}, respectively. 
Conversely, under the identification $W f = (f(0), f')$ of $(S^p(\D), \|\cdot\|_\sigma)$ with $\C \oplus_1 H^p(\D)$, each displayed map acts independently on the two summands. 
On the first summand, both $a \mapsto \lam a$ and $a \mapsto \lam \cc{a}$ are surjective real-linear isometries since $|\lam| = 1$. 
On the second summand, both possible maps are surjective real-linear isometries by Theorem~\ref{ThmIsomHp}. 
Hence each displayed map is a surjective real-linear isometry on $(S^p(\D), \|\cdot\|_\sigma)$. 
\end{proof}

Theorems~\ref{ThmIsomSpSigma} and~\ref{ThmIsomSpsigma} illustrate the dependence of the structure of surjective real-linear isometries on the choice of norm. 
For $1 \le p < \infty$ with $p \ne 2$, every surjective real-linear isometry on $S^p(\D)$ equipped with $\|\cdot\|_\Sigma$ is either complex-linear or conjugate-linear. 
With respect to the equivalent norm $\|\cdot\|_\sigma$, however, the constant and derivative components may be independently complex-linear or conjugate-linear. 
The same distinction was observed for the function spaces considered in Section~\ref{SecApplicationsDiff}. 
In both settings, the structure of Hermitian projections determines how the complex-linear and conjugate-linear parts of a surjective real-linear isometry can be separated.


\section*{Declaration on the use of AI}

The author used ChatGPT (OpenAI) and Claude (Anthropic) in the course of this research and in the preparation of the manuscript. 
An initial proof of Theorem~\ref{ThmIsomHp} generated by ChatGPT 6.0 Astra included arguments establishing Theorem~\ref{ThmDichotomy} and Lemma~\ref{LemAntiAutomorphism}. 
The author subsequently extended the scope of these results by considering centralizers and Cunningham $p$-algebras, leading to Corollary~\ref{CorLpDecomposition} and ultimately to Theorem~\ref{ThmMain}. 
ChatGPT 6.3 Astra pointed out that condition~\eqref{EnThmDecomposition2} of Theorem~\ref{ThmDecomposition} is also necessary. 
Several results in Section~\ref{SecGeometricCharacterization} arose from the author's generalization of arguments suggested by ChatGPT 6.2 Astra during the revision of the proofs. 
In addition, ChatGPT 6.1 Sol and ChatGPT 6.2 Astra were used for literature searches, drafting and revising portions of the manuscript, and checking mathematical notation. 
Claude Opus 5.6 was used to revise the text, reconsider the organization of the paper and check the mathematical arguments. 
The author has independently verified the mathematical arguments and references and takes full responsibility for the content of this paper.


\end{document}